\documentclass[letterpaper]{article}

\usepackage{PRIMEarxiv}

\usepackage[utf8]{inputenc}
\usepackage[T1]{fontenc}
\usepackage{url}
\usepackage{graphicx}
\usepackage{booktabs}
\usepackage{nicefrac}
\usepackage{microtype}
\usepackage{fancyhdr}
\usepackage{xcolor}

\graphicspath{{media/}}
\usepackage{amsmath}
\usepackage{amssymb}
\usepackage{amsfonts}
\usepackage{amsthm}
\usepackage{mathtools}
\usepackage{bm}
\usepackage{multirow}

\usepackage{algorithm}
\usepackage{algorithmic}

\usepackage{caption}
\usepackage{newfloat}
\usepackage{listings}

\DeclareCaptionStyle{ruled}{
    labelfont=normalfont,
    labelsep=colon,
    strut=off
}

\floatstyle{ruled}
\newfloat{listing}{tb}{lst}{}
\floatname{listing}{Listing}

\usepackage{soul}
\usepackage{pdfpages}

\usepackage{natbib}
\usepackage{hyperref}

\DeclareMathOperator*{\argmin}{argmin}

\newtheorem{theorem}{Theorem}
\newtheorem{lemma}{Lemma}
\newtheorem{corollary}{Corollary}
\newtheorem{assumption}{Assumption}
\newtheorem{remark}{Remark}

\newtheorem{proposition}{Proposition}

\newcommand{\vx}{\boldsymbol{x}}
\newcommand{\vy}{\boldsymbol{y}}
\newcommand{\vc}{\boldsymbol{c}}
\newcommand{\vv}{\boldsymbol{v}}

\newcommand{\vlambda}{\boldsymbol{\lambda}}
\newcommand{\vr}{\boldsymbol{r}}
\newcommand{\vd}{\boldsymbol{d}}
\newcommand{\vs}{\boldsymbol{s}}
\newcommand{\vz}{\boldsymbol{z}}

\newcommand{\mA}{\mathbf{A}}
\newcommand{\mB}{\mathbf{B}}
\newcommand{\mD}{\mathbf{D}}

\newcommand{\R}{\mathbb{R}}
\newcommand{\norm}[1]{\left\lVert #1 \right\rVert}

\newcommand{\T}{^{\top}}

\newcommand{\rmin}{\rho_{\min}}
\newcommand{\rmax}{\rho_{\max}}
\newcommand{\Umin}{u_{\min}}
\newcommand{\Umax}{u_{\max}}

\newcommand{\Reg}{\mathrm{Regret}}
\newcommand{\Proj}{\Pi_{\mathcal{U}}}

\title{
    Online Penalty Parameter Adaptation for ADMM:\\
    From Convex Theory to Nonconvex AI Workloads
    \thanks{This work was supported by the NSF CAREER Award
    CCF-2144985 and the AFOSR Young Investigator Program
    Award FA9550-22-1-0192.}
}

\author{
    Selina Y. Xiao \\
    \texttt{xiaoyuto@usc.edu}
    \And
    Meisam Razaviyayn \\
    \texttt{razaviya@usc.edu}
}

\date{}

\begin{document}

    \maketitle

\begin{abstract}
The practical performance of the Alternating Direction Method of Multipliers (ADMM) is highly sensitive to its penalty parameter $\rho$, particularly in stochastic and nonconvex machine learning settings. Although various tuning mechanisms exist, most rely on ad-hoc heuristics that lack theoretical foundations and formal connections. To bridge this gap, we introduce a unified online convex optimization framework for dynamically adapting the log-penalty $u = \log \rho$. Under this framework, existing principles (such as residual balancing and spectral-radius approximation) are reinterpreted as convex online loss functions. Parameter updates are then driven by (clipped) online gradient descent over the chosen loss. This perspective allows us to unify, extend, and rigorously analyze these heuristics.
Our analysis is loss-agnostic across a broad class of convex losses. We establish an $\mathcal{O}(\sqrt K)$ regret bound against the best fixed log-penalty on the realized frozen losses. For exact convex two-block ADMM with bounded iterates, a fixed-reference Lyapunov analysis further guarantees an $\mathcal{O}(K^{-1/2})$ best-iterate decay of the squared residual pair. Empirically, \textit{Absolute-target} updates perform best on most convex and quantization problems, whereas damped spectral-radius updates excel in federated learning. On 3-bit language-model quantization, our framework achieves both the lowest WikiText-2 perplexity and the smallest perplexity span over a $1000\times$ initialization range: $1.33$, compared to $7.70$ for a normalized square-root update and $26.13$ for the default schedule.
\end{abstract}

\section{Introduction}
\label{sec:intro}
The alternating direction method of multipliers (ADMM) \cite{boyd2011distributed, glowinski1975approximation, gabay1976dual} is a popular algorithm in large-scale optimization. ADMM decomposes a linearly constrained problem into smaller subproblems and coordinates their solutions through the Augmented-Lagrangian penalty parameter $\rho$. This decomposing/splitting structure supports various applications including optimal control, covariance estimation, and decentralized resource allocation \cite{boyd2011distributed}. While the original ADMM was developed for convex optimization, it has later been used and analyzed in nonconvex settings as well \cite{hong2016convergence}. Recent nonconvex uses include distributed/federated training \cite{zhou2026pisa}, inverse imaging \cite{barber2024nonconvex,shoushtari2024prior}, sparse representation
and phase retrieval \cite{yuan2025nonconvex}, and post-training quantization \cite{huang2021admmq,lucas2026admmq}. For a fixed penalty parameter $\rho$, ADMM has a mature convergence theory \cite{eckstein1992douglas,boyd2011distributed}. While the asymptotic convergence rate is independent of the choice of $\rho$, practical performance can vary significantly for different choices of $\rho$ and problem scaling
\cite{ghadimi2015optimal,mccann2024robust}. As a result, $\rho$ is often heavily tuned by trial and error or a grid search every time the problem or the scale changes. Such a dependence motivated researchers to develop adaptive methods where the $\rho$ parameter is automatically tuned during the algorithm's iterations. 

Adaptive penalty-selection rules arise from several distinct principles. A large class of adaptive ADMM methods is based on classical residual balancing, where $\rho$ is updated so that primal and dual residuals are balanced \cite{he2000alternating,boyd2011distributed,wohlberg2017admm, stellato2020osqp}.
Another branch of adaptive ADMM methods, spectral-radius-approximation, uses local primal and multiplier changes to estimate how quickly the local ADMM iteration contracts towards a fixed point \cite{xu2017adaptive,xu2017consensus, mccann2024robust,lozenski2026multiparameter}.
Some rules are heuristic, while others admit convergence guarantees under specific conditions, such as summability, eventual freezing, or additional convexity \cite{he2000alternating,xu2017consensus,lorenz2019nonstationary, tang2024selfadaptive}. Although these methods can be effective, each typically defines its own feedback and update rule. That is, the existing theory is primarily method-specific and does not provide a general criterion for selecting among these feedback principles across exact, stochastic, and nonconvex settings. In this work, we connect these different rules and provide general guidelines and analysis.

Our approach relies on the online convex optimization (OCO) framework. OCO studies sequential decisions through regret against a comparator
\cite{zinkevich2003online,hazan2016introduction}. In our problem, the penalty parameter selection during the iterates of ADMM is the sequential decision to be made. Our framework yields loss-agnostic regret over an admissible family of convex losses and convergence analysis. Our methodology unifies the two previously mentioned branches of adaptive ADMM methods theoretically. 
We are also inspired by the online scaled gradient methods (OSGM) \cite{gao2025osgm}, which use a similar framework for gradient descent problems. While we adopt this
philosophy, their theoretical guarantee does not directly transfer. We therefore develop separate guarantees tailored to adaptive ADMM.

\paragraph{Contributions.}
\begin{itemize}
    \item \textit{Unified online penalty adaptation.}
    We formulate residual-balancing and spectral-radius-based penalty
    signals as convex losses over the log-penalty and combine them with
    a common projected and clipped online gradient update. For any
    admissible loss, the update guarantees $\mathcal O(\sqrt K)$ static
    regret.

    \item \textit{Path-based convergence theory.}
    For exact convex two-block ADMM with bounded iterates, we prove
    $\mathcal O(K^{-1/2})$ best-iterate decay of the squared residuals
    for any bounded log-penalty path with sublinear motion, without
    requiring summable penalty changes or eventual freezing.

    \item \textit{Practical guidance across regimes.}
    We use a common online framework to study penalty-loss and step-size
    choices across settings ranging from exact convex ADMM to federated, and nonconvex large-language-model quantization applications. The resulting
    comparisons identify how problem structure and feedback reliability affect the choice of residual loss and hyperparameters.
\end{itemize}

\section{Preliminaries and Notation}
\label{sec:notation-preliminaries}
Let us first establish some notations and preliminaries. We use bold lowercase letters to denote vectors, bold uppercase letters to denote matrices, and unbolded letters to denote scalars. Thus, $\vx,\vy,\vlambda$ are vectors, $\mA,\mB$ are matrices, and $\rho,u,\eta_k$, $G$, $V_0$ are scalars. We write $\|\cdot\|$ for the Euclidean norm,
$\langle\cdot,\cdot\rangle$ for the Euclidean inner product, and
$\Pi_{\mathcal C}$ for Euclidean projection onto a closed convex set $\mathcal C$.

We consider the linearly constrained two-block problem
\begin{equation}
\label{eq:problem}
\min_{\vx\in\R^n,\,\vy\in\R^m} f(\vx)+g(\vy)
\quad\mathrm{s.t.}\quad \mA\vx+\mB\vy=\vc,
\end{equation}
where $\mA\in\R^{p\times n}$, $\mB\in\R^{p\times m}$, and
$\vc\in\R^p$. For solving this problem, ADMM algorithm relies on the Augmented Lagrangian function:
\begin{equation}
\label{eq:aug-lagrangian}
\begin{aligned}
\mathcal L_\rho(\vx,\vy,\vlambda)
={}&f(\vx)+g(\vy)
+\langle\vlambda,\mA\vx+\mB\vy-\vc\rangle\\
&+\tfrac{\rho}{2}\|\mA\vx+\mB\vy-\vc\|^2 .
\end{aligned}
\end{equation}

Using this Augmented Lagrangian function, at iteration $k$, ADMM updates the primal and dual variables as:
\begin{align}
\vx_{k+1}&\in\argmin_{\vx}
  \mathcal L_{\rho}(\vx,\vy_k,\vlambda_k),\label{eq:admm-x}\\
\vy_{k+1}&\in\argmin_{\vy}
  \mathcal L_{\rho}(\vx_{k+1},\vy,\vlambda_k),\label{eq:admm-y}\\
\vlambda_{k+1}&=\vlambda_k+\rho
  (\mA\vx_{k+1}+\mB\vy_{k+1}-\vc).\label{eq:admm-lambda}
\end{align}
For the adaptive choice that the penalty parameter $\rho$ changes with iterations, we  use $\rho = \rho_k$ in equations \eqref{eq:admm-x}-\eqref{eq:admm-lambda} above.  We also define the residuals:
\begin{equation}
\label{eq:residuals-compact}
\begin{aligned}
\vr_{k+1}&=\mA\vx_{k+1}+\mB\vy_{k+1}-\vc,\\
\vd_{k+1}&=\mB(\vy_{k+1}-\vy_k),\\
\end{aligned}
\end{equation}
The three quantities play different roles in our analysis.  

\paragraph{Review of online convex optimization.}
Our methodology is based on online convex optimization (OCO) framework, which formalizes a sequential decision-making procedure \cite{zinkevich2003online,hazan2016introduction}.
At time $k$ in the OCO framework, a learner chooses a decision variable $u_k\in\mathcal U$. After identifying the decision, he observes
$\ell_k:\mathcal U\to\R$, and suffers $\ell_k(u_k)$. To evaluate the performance of the learner, the performance against a fixed decision $\bar u$ is measured by static regret:
\begin{equation}
\label{eq:static-regret}
\Reg_K(\bar u)=
\sum_{k=0}^{K-1}\big[\ell_k(u_k)-\ell_k(\bar u)\big].
\end{equation}
A popular algorithm for controlling regret is projected online (sub-)gradient descent (P-OGD), with update rule 
\begin{equation} \label{eq:pogd-update}
    u_{k+1} = \Pi_{\mathcal{U}}(u_k - \eta_k g_k)\; \; \text{with}\;\; g_k \in \partial \ell_k(u_k)
\end{equation}
and stepsize
$\eta_k=\eta_0/\sqrt{k+1}$. This algorithm is known to have $\mathcal O(\sqrt K)$ static regret for  a convex compact decision set $\mathcal U$ and convex losses $\ell_k(\cdot)$ with $G$-bounded subgradients 
\cite{zinkevich2003online,hazan2016introduction}.

\section{Adaptive $\rho$ as Online Learning}
\label{sec:adaptive-penalty}

To utilize OCO framework for ADMM parameter tuning, we first notice that the penalty $\rho$ must remain positive; moreover, the tuned parameter range may differ significantly across problem instances \cite{he2000alternating,stellato2020osqp,mccann2024robust}. To meet both these requirements, we perform the change of variable $u=\log\rho$, mapping $[\rmin,\rmax]$ to the convex interval
$\mathcal U=[\log\rmin,\log\rmax]$ (with $0< \rho_{\min}<\rho_{\max} < \infty$) and tune $u$ via OCO. At round $k$, the decision $u_k=\log\rho_k$ dictates the penalty parameter. Then, we form the observation
$
\boldsymbol{\xi}_k=(\vr_{k+1},\vd_{k+1}),
$
which determines our loss function $\ell_k(\cdot)$. Then we use this loss to update our decision to $u_{k+1}$. %
In particular, we  utilize P-OGD in \eqref{eq:pogd-update} to update the penalty parameter $u_k$ (and consequently update $\rho_k$).

Putting all together, our penalty parameter tuning is summarized below in Algorithm~\ref{alg:generic-online-rho}:
\par\smallskip
\noindent\begin{minipage}{\columnwidth}
\refstepcounter{algorithm}\label{alg:generic-online-rho}
\hrule
\smallskip
\noindent\textbf{Algorithm \thealgorithm: ADMM with Generic Online Parameter Adaptation}
\smallskip
\hrule
\small
\textbf{Input:} initial $(\vx^0,\vy^0,\vlambda^0,u^0)$, interval
$\mathcal U$, stepsize $\eta_k$, and an admissible loss rule
$\mathcal R:\boldsymbol{\xi}_k\mapsto\ell_k$.

\begin{tabular}{@{}r@{\ }p{0.87\linewidth}@{}}
1: & For $k=0,1,\ldots$, \\
2: & $\;\;$ Set $\rho_k=\exp(u_k)$.\\
3: & $\;\;$  Compute $\vx_{k+1}$ and $\vy_{k+1}$ by
     \eqref{eq:admm-x}--\eqref{eq:admm-y} and using $\rho = \rho_k$.\\
4: & $\;\;$  Update $\vlambda_{k+1}$ by~\eqref{eq:admm-lambda}.\\
5: & $\;\;$  Obtain feedback  $\boldsymbol{\xi}_k$ (e.g., optimality gaps).\\
6: & $\;\;$  Construct $\ell_k(\cdot)$ based on ~$\boldsymbol{\xi}_k$, and choose
     $g_k\in\partial\ell_k(u_k)$.\\
7: & $\;\;$  Set $u_{k+1}=\Proj(u_k-\eta_k g_k)$; update
     $\rho_{k+1}=e^{u_{k+1}}$.\\
\end{tabular}
\hrule
\end{minipage}
\par\smallskip

\paragraph{The choice of the online loss.}
As discussed earlier, the P-OGD framework is developed for convex loss functions with bounded subgradients. Hence, we restrict our loss choice to:
\begin{equation}
\label{eq:loss-family}
\begin{aligned} \mathfrak L = \bigl\{ \ell :  & \; \mathcal U\to\mathbb R  \text{ s.t. } \ell\ \text{is convex, and}\\ & |g|\le G,\ \forall g\in\partial\ell(u), \forall u\in\mathcal U \bigr\}. \end{aligned} \end{equation} 
We call a  loss $\ell_k(\cdot)$ admissible if $\ell_k \in \mathfrak L$.
This admissibility condition specifies which losses are compatible
with P-OGD, but not how ADMM feedback should be encoded.
Assume by a certain mechanism, we identify $a_k$ as a reasonable ``target"  hyperparameter choice at step $k$. Then one can choose $\ell_k(u)$ to be function measuring the gap between $u$ and $a_k$, i.e., 
\[
\ell_k(u) = \textrm{dist}(u,a_k).
\]
As an example, we can choose the Huber loss
\begin{equation}
\label{eq:frozen-loss}
\ell_k^H(u)=H_G(u-a_k),
\end{equation}
with
$
H_G(t)=
\begin{cases}
\tfrac12t^2,&|t|\le G,\\
G|t|-\tfrac12G^2,
&|t|>G,
\end{cases}
$
. This choice, which is used in our experiments,   measures the gap between $u$ and the target variable $a_k$, and belongs to the admissible class $\mathcal{L}$.
Therefore it remains to choose our target hyperparameter~$a_k$.
We next introduce two choices for the target variable $a_k$ derived from established adaptive-penalty principles.

\paragraph{Choice~1: Residual-balancing target.}
Classical residual balancing adjusts the penalty so that primal and dual
progress occur on comparable scales
\cite{he2000alternating,boyd2011distributed,wohlberg2017admm}.
Taking inspiration from this principle, we defined the absolute target
$
\rho_{k,\mathrm{abs}}^\star
=
\frac{\|\vr_{k+1}\|_\epsilon}
     {\|\vd_{k+1}\|_\epsilon},
$ or equivalently
\[
a_k^{\mathrm{abs}}
=
\log \rho_{k,\mathrm{abs}}^\star
=
\log\|\vr_{k+1}\|_\epsilon
-
\log\|\vd_{k+1}\|_\epsilon.
\]
where, for a vector~$\mathbf{z}$, we define $\|\mathbf{z}\|_\epsilon \triangleq \max\left\{\|\mathbf{z}\|_2, \epsilon \right\}$.The reason for using $\|\mathbf{z}\|_\epsilon$ instead of regular norm is to avoid numerical instabilities close to zero.

\paragraph{Choice~2: Spectral-radius-approximation target.}
Spectral-radius approximation (SRA) instead proposes the penalty estimate that acts as a relative correction to $\rho_k$
\cite{mccann2024robust}, and we thus adapt to our online admissible loss family
\[
a_k^{\mathrm{SRA}}
=
\log\|\rho_k \vr_{k+1}\|_\epsilon
-
\log\|\vd_{k+1}\|_\epsilon.
\]

\begin{remark}
    The update derived from Choice~1 can be viewed as a smooth version of the update rule derived from  Choice~2. To observe this, assume that $u$ is close to target $a$ (i.e. we are in the quadratic region of the Huber loss).  Then  P-OGD update, under Choice~1, becomes 
    \begin{align}
u_{k+1}
&=u_k-\eta_k\nabla \ell_k^H(u_k)
\notag\\
&=u_k-\eta_k\left(u_k-a_k^{\mathrm{abs}}\right)
\notag\\
&=(1-\eta_k)u_k+\eta_k a_k^{\mathrm{abs}}.
\end{align}
On the other hand, under Choice~2, the update rule becomes
\begin{align}
u_{k+1}
&=u_k-\eta_k\nabla \ell_k^H(u_k)
\notag\\
&=u_k-\eta_k\left(u_k-a_k^{\mathrm{SRA}}\right)
\notag\\
&=(1-\eta_k)u_k+\eta_k a_k^{\mathrm{SRA}}
\notag\\
&=(1-\eta_k)u_k
+\eta_k\left(
\log\|\rho_k\vr_{k+1}\|
-\log\|\vd_{k+1}\|
\right)
\notag\\
&=(1-\eta_k)u_k
+\eta_k\left(
u_k+\log\|\vr_{k+1}\|
-\log\|\vd_{k+1}\|
\right)
\notag\\
&=(1-\eta_k)u_k
+\eta_k\left(u_k+a_k^{\mathrm{abs}}\right)
\notag\\
&=u_k+\eta_k a_k^{\mathrm{abs}}.
\end{align}

One can observe that Choice~1 is a momentum version of Choice~2, which smoothifies the online gradient signal. 
\end{remark}

\paragraph{Connection to existing literature.} 
When clipping and projection are inactive, setting $\eta_{k}=1/2$ in the Absolute-target update yields a geometric square-root structure similar to the adaptive proposal in OSQP \cite{stellato2020osqp}, while $\eta_{k}=1$ in the online SRA update recovers direct-SRA \cite{mccann2024robust}. Thus, $\eta_{k}\in(0,1)$ provides a damped log-space correction. More broadly, multiplicative rules such as classical residual
balancing \cite{boyd2011distributed} and the geometric schedule
$\rho_{k+1}=\gamma\rho_k$ become additive corrections in
log-penalty space.

\section{Theoretical Analysis}
\label{sec:theory}
Here we study the theoretical properties of our proposed framework. 
We defer the  presentation of detailed statements, exact  constants, and proofs to the appendix.  We begin with stating the  assumptions used in our theoretical analysis.

\begin{assumption}[Convex ADMM regularity]
\label{ass:reg}
The functions $f$ and $g$ in \eqref{eq:problem} are closed, proper, and convex, and the
unaugmented Lagrangian admits a primal--dual saddle point
$(\vx^\star,\vy^\star,\vlambda^\star)$.
\end{assumption}

\begin{assumption}[Bounded realized iterates]
\label{ass:bdd}
For constants $M_\lambda,M_y<\infty$,
$\|\vlambda_k-\vlambda^\star\|^2\le M_\lambda$ and
$\|\mB(\vy_k-\vy^\star)\|^2\le M_y$ for every $k$.
\end{assumption}

\begin{assumption}[Admissible online learner]
\label{ass:ogd}
The losses satisfy $\ell_k\in\mathfrak L$.
\end{assumption}

Assumptions~\ref{ass:reg}  is standard in convex ADMM setting.  Assumption~\ref{ass:bdd} guarantees that our dual iterates and the mapping of the primal variable  in the range of $\mathbf{B}$ remains bounded.  We verify this assumption numerically in the experiments section for various problems.
Finally, Assumption~\ref{ass:ogd}  is from the P-OGD conditions introduced in the Preliminary section.

After stating the assumptions, we turn to the convergence analysis of ADMM. Standard ADMM convergence proofs typically use a Lyapunov function of the form
\[
V_k(\rho)=
\rho^{-1}\|\vlambda_k-\vlambda^\star\|^2
+\rho\|\mB(\vy_k-\vy^\star)\|^2.
\]

The analysis usually shows that this quantity decreases across iterations by an amount related to the ADMM residuals, allowing the decreases to telescope into a convergence bound.

The main challenge in our setting is that the penalty parameter $\rho_k$ varies across iterations. Using $\rho_k$ directly in $V_k(\rho)$ would make the metric itself iteration-dependent, making $V_k(\rho)$ less reliable as a measure of convergence progress. We therefore fix an arbitrary reference penalty $\bar\rho\in[\rmin,\rmax]$ and define
\begin{equation}
\label{eq:lyap}
V_k \triangleq V_k(\bar\rho)
\end{equation}
This fixed reference metric allows the effect of the varying penalty $\rho_k$ to be handled separately. $V_0$ denotes \eqref{eq:lyap} evaluated at the initial iterate.

The following result bounds the ADMM residuals for any penalty sequence that remains in $[\rho_{\min},\rho_{\max}]$ by using the fixed-reference Lyapunov function \eqref{eq:lyap}.

\begin{theorem}[Residual decay for a moving penalty]
\label{thm:residual}
Let $P_K:=\sum_{k=0}^{K-2}|u_{k+1}-u_k|$. Under Assumptions
\ref{ass:reg} and~\ref{ass:bdd}, for any $K\ge2$ and any
$\bar\rho\in[\rho_{\min},\rho_{\max}]$,
\begin{equation}
\label{eq:resbound}
\min_{0\le k<K}\big(\|\vr_{k+1}\|^2+\|\vd_{k+1}\|^2\big)
\le \frac{V_0+C_0+C_1P_K}{\rmin(K-1)},
\end{equation}
where $C_0=2M_\lambda/\rmin+2M_y\rmax$ and
$C_1=M_\lambda/\rmin+M_y\rmax$.
\end{theorem}
Theorem~\ref{thm:residual} bounds the best residual attained within the first $K$ iterations by the initial Lyapunov value and the total variation of the penalty sequence. Thus, a varying penalty does not prevent convergence as long as its cumulative movement $P_K$ grows sufficiently slowly relative to $K$.

For the P-OGD update in Algorithm~\ref{alg:generic-online-rho}, the path length $P_K$ can be bounded explicitly using the bounded subgradients and the chosen stepsize sequence. Substituting this bound into Theorem~\ref{thm:residual} gives the following corollary.
\begin{corollary}[Online-loss family]
\label{cor:online-family}
Under Assumptions~\ref{ass:reg}--\ref{ass:ogd},
$P_K\le2\eta_0G\sqrt K$. Combining this path bound with Theorem~\ref{thm:residual} gives
\[
\min_{k<K}\big(\|\vr_{k+1}\|^2+\|\vd_{k+1}\|^2\big)
=\mathcal O(K^{-1/2}).
\]
\end{corollary}
This gives a best-iterate rate of $\mathcal O(K^{-1/2})$ for the squared residual pair. Notably, the result does not require the penalty updates to be summable or to eventually stop changing.

The admissible-loss conditions thus play two roles. Bounded subgradients control the penalty path in Corollary~\ref{cor:online-family}, while convexity together with bounded subgradients provides the standard P-OGD regret guarantee below.

\begin{theorem}[Static regret on the realized loss sequence]
\label{thm:ogd}
Let $D=\operatorname{diam}(\mathcal U)$ and choose $\eta_k=\eta_0/\sqrt{k+1}$ for some
$\eta_0>0$. Under Assumption
\ref{ass:ogd} and using the static regret definition in ~\eqref{eq:static-regret}, for every $\bar u\in\mathcal U$,
\begin{equation}
\label{eq:ogdreg}
\Reg^{\mathrm{OGD}}_K(\bar u)
\le\left(\frac{D^2}{2\eta_0}+\eta_0G^2\right)\sqrt K .
\end{equation}
Thus, the average regret vanishes:
\[
\frac{1}{K}\Reg^{\mathrm{OGD}}_K(\bar u)
=
\mathcal O(K^{-1/2}).
\]
\end{theorem}

Theorem~\ref{thm:ogd} shows that the cumulative loss of the online penalty sequence differs from that of the best fixed log-penalty in hindsight by at most $\mathcal O(\sqrt K)$. Consequently, the regret vanishes on a per-iteration basis as $K$ grows.

The static regret in Theorem~\ref{thm:ogd} compares the adaptive sequence against a fixed $\bar u$ on the losses generated by the realized trajectory. However, using $\bar u$ throughout would generally change the subsequent ADMM iterates and hence the loss sequence itself. To account for the effect of changing the trajectory, we also consider a counterfactual ADMM trajectory that uses $\rho=e^{\bar u}$ at every iteration. In the supplement, we formalize counterfactual
comparison under a uniform incremental input-to-state stability (ISS)
assumption \cite{angeli2002incremental,tran2016incremental}. Under this
additional condition, Theorem~\ref{thm:traj} bounds the counterfactual
regret by $\mathcal O(\sqrt K)$ plus a comparator-tracking term. Since the additional stability condition is restrictive, we defer the full result to the supplement. The residual-decay and static-regret guarantees above do not require it.

To place the residual result in the context of existing adaptive-ADMM analyses, prior work typically controls penalty variation through method-specific conditions. ACADMM assumes summable relative
changes and proves residual convergence with an ergodic $\mathcal O(1/K)$ variational-inequality bound \cite{xu2017consensus}. Nonstationary
Douglas--Rachford splitting and ADMM require convergent stepsizes with summable increments \cite{lorenz2019nonstationary}. Stronger rates are
available under semi-strong convexity
\cite{tang2024selfadaptive}. In comparison, Theorem~\ref{thm:residual} permits potentially nonsummable sublinear log-penalty motion under bounded realized iterates, without requiring strong convexity, and provides best-iterate residual decay.

The theoretical guarantees also clarify the scope of the application experiments that follow. The two AI applications do not satisfy the exact convex ADMM assumptions required by Theorem~\ref{thm:residual}, due to discrete, stochastic, or inexact
updates. The online-learning guarantees remain applicable. For the Huber loss used in the experiments, once a target $a_k$ is realized, $H_G(u-a_k)$ is convex in $u$ with subgradients bounded by $G$,
regardless of how that target was generated. Consequently, the
P-OGD path-length bound and static-regret guarantee on the realized
loss sequence continue to apply, whereas the residual-decay guarantee
does not. We therefore use these workloads as empirical tests of
whether bounded online penalty adaptation remains robust to penalty
initialization outside the convex exact-ADMM setting.

\section{Experiments}
\label{sec:experiments}

We evaluate the proposed framework across three settings. We first study
controlled convex benchmarks. This setting includes fixed convex problems that directly satisfy the assumptions of Theorem~\ref{thm:residual}, as well as dynamic convex problems in which the problem data change between episodes. The latter retain exact convex ADMM updates within each episode but fall outside the fixed-problem scope of Theorem~\ref{thm:residual}. We use the dynamic convex problems to test finite-budget tracking under controlled nonstationarity.

We then consider two application workloads beyond the exact convex setting: ADMM-Q, an ADMM-based layerwise post-training quantization method \cite{lucas2026admmq}, and second-moment inexact stochastic ADMM (SISA), a federated-learning method with inexact local updates \cite{zhou2026pisa}. ADMM-Q involves nonconvex and discrete updates, while SISA involves stochastic and inexact updates. These two workloads test whether online penalty adaptation remains robust to penalty initialization beyond the exact convex setting.

Across the three settings, we compare our method against fixed-penalty baselines and several adaptive penalty methods. ADMM-Q and SISA baseline also have their own tailored adaptive penalty methods, and we also include those in our baselines. The general adaptive baselines include the residual-balancing heuristic of \citet{boyd2011distributed}, spectral-radius approximation (SRA) \cite{mccann2024robust}, the Operator Splitting Quadratic Program (OSQP) solver \cite{stellato2020osqp}, and spectral adaptive ADMM (AADMM) \cite{xu2017adaptive}. We compare these methods with the proposed Absolute-target OGD and Online SRA. For a fair comparison, competing adaptive methods with tunable hyperparameters are calibrated using the same procedure as our methods. Complete configurations, problem settings, calibration grids, uncertainty estimates, and implementation details are provided in the supplement.

\subsection{Exact-Convex Robustness}
\label{sec:response-transfer}

We first evaluate the proposed methods on controlled convex problems. We
separate fixed convex problems, which directly align with the setting of
Theorem~\ref{thm:residual}, from time-varying dynamic convex sequences used to test finite-budget tracking beyond the fixed-problem theorem. Across both settings, every method is evaluated from
$\rho_0\in\{10^{-3},1,10^{3}\}$ on held-out seeds.

Because the usual dual residual
$\vs_{k+1}=\rho_k\mA^\top\vd_{k+1}$
contains the current penalty explicitly, residual-based scores can change directly when $\rho_k$ changes. We therefore use penalty-independent
performance measures below.

\paragraph{Static benchmarks within the theorem scope.}
We first consider three fixed convex problem families chosen to expose
different features of ADMM. Smooth quadratics test conditioning and sensitivity to the penalty, Lasso introduces a canonical nonsmooth proximal split, and
box-constrained quadratic programs (QPs) add explicit projection constraints
\cite{ghadimi2015optimal,tibshirani1996lasso,stellato2020osqp}.
The objective and constraints remain fixed throughout each run, and the ADMM
subproblems are solved exactly. We measure performance by the final relative solution error after $200$ iterations, taking the median over held-out seeds.

\paragraph{Static robustness to penalty initialization.}
The static columns of Table~\ref{tab:convex-main} report the worst final
solution error over the initialization grid and, in parentheses, its span
across that grid in decades. A fixed penalty spans $14.8$, $12.0$, and $3.3$
decades on the smooth, Lasso, and box-QP families, respectively, showing that
its attained accuracy can depend strongly on $\rho_0$.

Adaptive rules remove most of this sensitivity. On the smooth and Lasso
problems, Direct SRA, Online SRA, and Absolute-target OGD are nearly
insensitive to initialization and attain essentially the same final accuracy.
These two families therefore primarily serve as robustness checks. The box QP
is more discriminating. Direct SRA and Online SRA retain both high accuracy
and negligible initialization sensitivity, whereas normalized OSQP spans
$2.3$ decades and Absolute-target OGD remains initialization-robust but
attains a higher final error. Thus, removing sensitivity to $\rho_0$ does not
by itself determine which target is preferable for every problem structure.

\paragraph{Dynamic convex tracking beyond the fixed-problem theorem.}
We next test whether the initialization robustness observed on fixed problems
persists when the optimization problem changes over time. The five dynamic
families are model predictive control (MPC), Huber regression, Lasso paths,
portfolio optimization, and support vector machine (SVM) QPs
\cite{garcia1989mpc,huber1964robust,tibshirani1996lasso,
stellato2020osqp,cortes1995support}. Each episode is itself a convex QP solved with exact ADMM updates, but the problem data and corresponding solution may change between episodes. 

For each of the five problem families, we generate four types of
episode-to-episode variation: no change, gradual drift, abrupt changes, and random perturbations. This gives $5\times4=20$ scenarios and lets us compare tracking behavior as the problem evolves in qualitatively different ways. The ADMM state and
penalty are carried between episodes, with only $25$ iterations after each
change, so the experiment measures finite-budget tracking rather than
convergence from a fresh initialization. For each episode, we compute a
high-accuracy reference solution of the corresponding convex QP. The
per-iterate merit is the larger of the relative objective error and relative
constraint error with respect to this reference, and we report the mean
$\log_{10}$ merit across iterations. Exact problem generators, change
magnitudes, episode schedules, and metric definitions are provided in the
supplement.

\paragraph{Dynamic robustness and target choice.}
The dynamic column of Table~\ref{tab:convex-main} shows that adaptation also
substantially reduces sensitivity to the initial penalty under changing
problem conditions. All adaptive methods reduce the initialization span from
$2.6$ decades for fixed $\rho$ to at most $.40$ decades.

Unlike the smooth and Lasso static problems, however, the dynamic suite more
clearly separates the adaptive rules in attained performance. Absolute-target
OGD achieves the best worst-initialization merit, $-3.79$, compared with
$-3.48$ for Direct SRA and $-3.24$ for OSQP, and wins $13$ of the $20$
dynamic scenarios, compared with $2$ for Direct SRA. In paired comparisons
on identical scenarios, it outperforms each baseline on at least four of the
five dynamic families (supplement).

The contrast with the box QP also illustrates the role of the unified
framework. Absolute-target OGD and Online SRA use the same P-OGD response
mechanism but encode the ADMM feedback through different targets. The dynamic
suite favors the anchored target, whereas the box QP favors the relative
target. The framework therefore makes the feedback representation an explicit
design choice without changing the underlying online update or its
admissible-loss analysis.

\begin{table}[tbp]
\centering
\small
\renewcommand{\arraystretch}{1.20}
\setlength{\tabcolsep}{4pt}
\caption{Convex benchmark performance and initialization
robustness (lower is better, except wins).}
\label{tab:convex-main}
\begin{tabular*}{\linewidth}{@{\extracolsep{\fill}}lrrrrr@{}}
\toprule
& \multicolumn{3}{c}{Static: final solution error}
& \multicolumn{2}{c}{Dynamic: 20 scenarios} \\
\cmidrule(lr){2-4}\cmidrule(l){5-6}
Method & Smooth QP & Lasso & Box QP
       & Mean log-merit & Wins \\
\midrule
Fixed $\rho$
& $-.15\ (14.8)$ & $-.08\ (12.0)$ & $-.03\ (3.3)$ & $-.72\ (2.6)$ & $0$\\
\midrule
Direct SRA
& $-14.95\ (.0)$ & $-12.04\ (.0)$
& $-10.93\ (.0)$ & $-3.48\ (.23)$ & $2$\\
Norm.\ OSQP
& $-14.31\ (.1)$ & $-11.98\ (.1)$ & $-8.65\ (2.3)$ & $-3.24\ (.25)$ & $3$ \\
Online SRA
& $-14.95\ (\mathbf{.0})$ & $\mathbf{-12.04}\ (\mathbf{.0})$
& $\mathbf{-10.93}\ (\mathbf{.0})$ & $-3.50\ (.4)$ & $2$\\
Abs.-target OGD
& $\mathbf{-14.96}\ (.1)$ & $-12.04\ (.0)$
& $-7.89\ (.1)$ & $\mathbf{-3.79}\ (.25)$ & $\mathbf{13}$\\
\bottomrule
\end{tabular*}
\vspace{3pt}

\begin{minipage}{\linewidth}
\footnotesize
\emph{Note.} Each entry gives the worst score over
$\rho_0\in\{10^{-3},1,10^3\}$; parentheses give the
max--min span in decades. Static results use final
relative solution error after 200 iterations.
Dynamic merit averages over five families, four
change regimes, and 20 seeds. Wins count the
20 dynamic scenarios. Adaptive methods are
calibrated on separate seeds; both online losses
use $(\eta_0,G)=(.5,16)$.
\end{minipage}
\end{table}

\paragraph{Transfer of tuning across convex problems.}
We next compare how well a single tuning choice can be reused across problems with different scales. A raw penalty value that is well tuned for one problem may be poorly scaled for another, potentially requiring problem-specific retuning. In contrast, the online hyperparameters govern how the penalty responds to feedback rather than fixing its absolute value.

Across the three static families and $20$ dynamic scenarios, even the best
single fixed value of $\rho$ has a worst-case gap of $9.31$ decades from the corresponding per-scenario oracle. In contrast, one fixed setting
$(\eta_0,G)=(.5,16)$ for Absolute-target OGD remains within $.30$ decades of the per-scenario oracle on $22$ of the $23$ scenarios. The appropriate
numerical value of $\rho$ can therefore vary substantially across problem
instances, whereas the online hyperparameters govern how the penalty responds to observed feedback rather than prescribing its absolute scale.

\paragraph{Calibration beyond the controlled convex setting.}
The controlled convex study shows that response parameters can be reused
across a broad set of convex problems, but we do not assume that the same
numerical response should transfer unchanged to stochastic, inexact, or
discrete updates. We therefore calibrate each online loss once on a small
representative application slice. Absolute-target OGD is calibrated on a W3
quantization pilot, yielding $(\eta_0,G)=(.1,10)$, while Online SRA is
calibrated on one SISA MNIST partition at a single seed, yielding $(.2,5)$.
These configurations are then held fixed across all remaining datasets,
partitions, precisions, model sizes, seeds, and initial penalties
(supplement).

\subsection{Post-Training LLM Quantization}
\label{sec:exp-admmq}
For ADMM-Q \cite{lucas2026admmq} we quantize Qwen3-1.7B-Base
\cite{yang2025qwen3} weights to three and four bits (W3, W4) with $300$ ADMM
iterations per layer, three seeds, and $\rho_0\in\{.01,.1,1,10\}$, evaluating
perplexity on WikiText-2 \cite{merity2017pointer} and C4-new
\cite{raffel2020c4}. For reference on the perplexity scale, \citet{lucas2026admmq} report
W3 WikiText-2 perplexity $9.40$ dense, $24.48$ for GPTQ
\cite{frantar2022gptq}, $34.55$ for AWQ \cite{lin2024awq}, and $16.39$ for
tuned ADMM-Q on this model. At their best initialization, the tested ADMM-Q penalty geometric rule remains competitive with the reported ADMM-Q results and outperforms the cited non-ADMM baselines. The full grid is in the supplement.

\paragraph{Initialization robustness across precisions.}
Table~\ref{tab:admmq-main} reports the best seed-averaged perplexity and the
max--min span across the initialization grid, with their sum giving the
worst-case value. At W4, several methods attain similar
best-over-initialization perplexity, but their sensitivity to $\rho_0$ differs.
On WikiText-2, Absolute-target OGD has a span of only $.22$ while retaining
essentially the same best perplexity as the geometric schedule
($10.98$ versus $10.97$).

Lowering the precision to W3 separates the methods more clearly.
On WikiText-2, Absolute-target OGD attains both the lowest
best-over-initialization perplexity, $16.69$, and the lowest worst-case
value, $18.02$, compared with $24.78$ for the next-best worst case.
The same robustness advantage is even more pronounced on C4-new.
Absolute-target OGD attains $36.19$ at its best initialization, only $.18$
above the best value of $36.01$ from normalized OSQP, but its span is just
$2.34$, compared with $16.46$ for OSQP. Its resulting worst-case perplexity
is therefore $38.53$, versus $52.47$ for the next-best method. 

\begin{table}[tbp]
\centering
\small
\renewcommand{\arraystretch}{1.22}
\setlength{\tabcolsep}{4pt}
\caption{ADMM-Q on Qwen3-1.7B-Base:
best perplexity / initialization span
(lower is better).}
\label{tab:admmq-main}
\begin{tabular*}{\linewidth}{@{\extracolsep{\fill}}lrrrr@{}}
\toprule
& \multicolumn{2}{c}{W3 (3-bit)}
& \multicolumn{2}{c}{W4 (4-bit)} \\
\cmidrule(lr){2-3}\cmidrule(l){4-5}
Method & WT-2 & C4-new & WT-2 & C4-new \\
\midrule
Geom.\ $(\gamma{=}1.1)$
& $16.74/26.13$ & $36.64/41.04$ & $\mathbf{10.97}/2.12$ & $\mathbf{18.48}/3.04$\\
Fixed $\rho$
& $17.09/39.56$ & $36.11/103.0$ & $11.09/3.62$ & $18.89/5.88$\\
\midrule
Boyd $(10,2)$
& $17.35/22.84$ & $36.40/66.85$ & $11.13/2.07$ & $18.93/2.74$\\
Spec.\ AADMM
& $20.44/46.82$ & $42.06/131.0$ & $11.50/3.20$ & $19.43/4.63$\\
SRA $(5,10)$
& $18.91/49.98$ & $38.66/124.8$ & $11.30/3.08$ & $19.17/4.46$\\
Norm.\ OSQP $(25,5)$
& $17.08/7.70$ & $\mathbf{36.01}/16.46$ & $11.13/1.04$ & $18.95/1.34$\\
\midrule
Online SRA $(.2,5)$
& $17.79/42.20$ & $37.01/105.6$ & $11.18/3.55$ & $19.03/5.20$\\
Abs.-target OGD $(.1,10)$
& $\mathbf{16.69}/\mathbf{1.33}$ & $36.19/\mathbf{2.34}$
& $10.98/\mathbf{0.22}$ & $18.54/\mathbf{0.58}$\\
\bottomrule
\end{tabular*}
\vspace{3pt}

\begin{minipage}{\linewidth}
\footnotesize
\emph{Note.} Each cell shows the minimum seed-averaged
perplexity across $\rho_0\in\{.01,.1,1,10\}$,
followed by the max--min span. Three seeds per
initialization. Worst-case perplexity equals
best plus span. WT-2 denotes WikiText-2.
\end{minipage}
\end{table}

\begin{figure}[tbp]
\centering
\includegraphics[width=0.75\linewidth]
{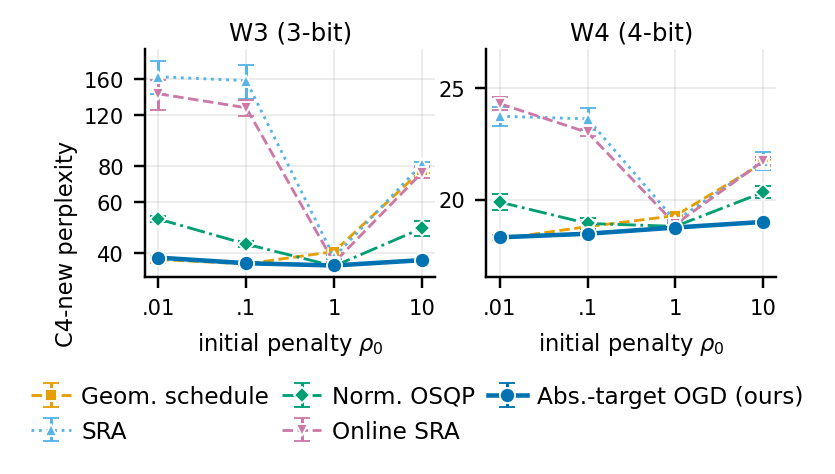}
\caption{\footnotesize ADMM-Q initialization sensitivity on
Qwen3-1.7B-Base using C4-new perplexity, shown as mean $\pm$ sample
standard deviation over three seeds; lower is better. The panels use
independent vertical scales because the variation across initializations is
substantially larger at W3 than at W4.}
\label{fig:admmq-robustness}
\end{figure}

\paragraph{Dependence on raw penalty initialization.}
While Table~\ref{tab:admmq-main} quantifies the overall sensitivity to
initialization, Figure~\ref{fig:admmq-robustness} shows how that sensitivity is distributed across the tested $\rho_0$ range on C4-new. The spectral-radius rules perform poorly at the small end of the grid and recover near
$\rho_0=1$, whereas the geometric schedule performs well at small
initializations but deteriorates at the large end. Thus, even after each method's update parameters are fixed, strong performance can remain concentrated in a favorable region of the raw penalty initialization. Absolute-target OGD instead maintains comparable perplexity across all four tested initializations at both W3 and W4, indicating a substantially broader range of robust initializations.

\normalsize 
\normalsize

\paragraph{Feasibility tradeoff under bounded penalties.}
The robustness above is measured in perplexity, but ADMM-Q also relies on
enforcing the splitting constraint $W=D$. Since our safeguard keeps $\rho$
bounded while the geometric schedule can drive it very large, we therefore
check whether the improved robustness comes with weaker terminal feasibility.
The median $|W-D|$ over layers is $17.8$ for Absolute-target OGD, compared
with $.006$ for the geometric schedule, which drives $\rho$ to approximately
$10^{12}$. Thus, the geometric schedule achieves much tighter terminal
feasibility. However, ADMM-Q returns the quantized variable $D$, which is also used for perplexity evaluation, so the larger terminal $W-D$ gap does not
directly affect the reported model quality. The result therefore reveals a
tradeoff between bounded penalty adaptation and tight enforcement of the
splitting constraint.

\paragraph{Robustness across model scales.}
The robustness observed on Qwen3-1.7B also persists at larger model scales.
Using the same fixed absolute-target OGD configuration specified above,
the supplement evaluates Qwen3-4B and Qwen3-8B under W3 and W4 quantization,
on both corpora and across all tested initial penalties. Absolute-target OGD
attains the smallest initialization span across the tested model sizes and
precisions. For example, at W3 on WikiText-2, its spans are $.59$ and $.63$
for the 4B and 8B models, compared with $14.8$ and $5.3$ for Boyd residual
balancing and $20.8$ and $9.1$ for the geometric schedule.

\subsection{Federated Learning with SISA}
\label{sec:exp-sisa}
For SISA, we replace only its penalty-selection rule
\cite{zhou2026pisa}. Experiments use MNIST, Fashion-MNIST, and CIFAR-10
\cite{lecun1998mnist,xiao2017fashion,krizhevsky2009cifar}. Each experiment
uses ten clients, 500 communication rounds, three label-skewed client
partitions, three seeds, and $ \rho_0\in\{100,1000,10000\}.$ The online methods use the fixed configurations specified previously, with no additional tuning on the remaining SISA datasets, partitions, seeds, or initial penalties.

\paragraph{Relative-target adaptation in SISA.} The preferred online loss reverses relative to quantization. Online SRA
matches direct SRA on MNIST after rounding and improves its mean accuracy on
Fashion-MNIST and CIFAR-10. Absolute-target OGD improves substantially over
the prescribed SISA update, Boyd residual balancing, and spectral AADMM, but
trails the SRA, Online SRA, and OSQP on all three datasets. The results suggest that preserving the current penalty scale and applying a gradual relative correction is better matched to SISA's consensus coupling and inexact, second-moment-preconditioned local updates.

The SISA study suggests the complementary advantage of the unified
framework. Absolute-target OGD is the broad default in the convex suite and the robust choice in quantization, whereas Online SRA is substantially
stronger in this federated setting. The same bounded update mechanism can therefore accommodate different residual semantics without requiring a separate theoretical treatment for each loss.

\begin{table}[tbp]
\centering
\small
\renewcommand{\arraystretch}{1.22}
\setlength{\tabcolsep}{4pt}
\caption{SISA final-round classification accuracy
across initializations and client partitions
(higher mean is better).}
\label{tab:sisa-main}
\begin{tabular*}{\linewidth}{@{\extracolsep{\fill}}lrrr@{}}
\toprule
Method & MNIST & Fashion-MNIST & CIFAR-10 \\
\midrule
SISA
& $.390(.402)/.881$
& $.289(.255)/.679$
& $.160(.090)/.235$\\
Fixed $\sigma$
& $.388(.398)/.877$
& $.291(.267)/.700$
& $.166(.097)/.247$\\
\midrule
Boyd $(10,2)$
& $.099(.005)/.024$
& $.104(.010)/.037$
& $.100(.000)/.000$\\
Spec.\ AADMM $(2,.2)$
& $.599(.341)/.781$
& $.448(.244)/.547$
& $.169(.060)/.191$\\
OSQP $(25,5)$
& $.935(.038)/.194$
& $.715(.022)/.083$
& $.274(.034)/.170$\\
SRA $(5,10)$
& $\mathbf{.945}(.012)/.058$
& $.696(.040)/.216$
& $.295(.036)/.174$\\
\midrule
Abs.-target OGD $(.1,10)$
& $.792(.076)/.310$
& $.594(.058)/.209$
& $.207(.048)/.160$\\
Online SRA $(.2,5)$
& $\mathbf{.945}(.024)/.121$
& $\mathbf{.720}(.022)/.092$
& $\mathbf{.306}(.039)/.153$\\
\bottomrule
\end{tabular*}
\vspace{3pt}

\begin{minipage}{\linewidth}
\footnotesize
\emph{Note.} Each cell reports mean (sample standard
deviation) / pooled max--min range across three
client partitions, three initial penalties, and
three seeds ($n=27$ per dataset). The pooled range
includes all sources of variation, not just
initialization sensitivity. Parenthesized values
beside method names are hyperparameters.
\end{minipage}
\end{table}

\normalsize

\paragraph{Robustness to the prescribed penalty initialization.}
The large dispersion of the prescribed SISA rule reflects sensitivity to
$\sigma_0$ rather than seed noise. At its recommended initialization
$\sigma_0=10^3$, SISA reaches accuracies of $.946$, $.607$, and $.280$ on
MNIST, Fashion-MNIST, and CIFAR-10, reproducing the intended operating regime.
At $\sigma_0=10^2$ and $10^4$, however, its accuracy falls to
$.098$--$.152$ and $.101$--$.126$, respectively. Thus, the pooled mean and
standard deviation in Table~\ref{tab:sisa-main} combine one effective
initialization with two largely collapsed ones.

This robustness does not require sacrificing performance at the favorable
initialization. At $\sigma_0=10^3$, direct SRA matches the prescribed SISA
rule on MNIST ($.946$) and exceeds it on Fashion-MNIST and CIFAR-10
($.696$ and $.295$). The advantage of adaptive penalty selection is therefore
not obtained simply by accepting lower peak accuracy; it reduces dependence on
identifying the prescribed penalty scale in advance.

\paragraph{Multiple penalties.}
We also evaluate multiparameter SRA (MpSRA) \cite{lozenski2026multiparameter}
and an Online MpSRA extension for grouped constraints. Because grouped penalties
do not materially change the conclusions in SISA or ADMM-Q, these results are reported in the supplement.

\paragraph{Implication for the adaptation pipeline.}
Across the experiments, no single feedback representation dominates.
The absolute target is favored in dynamic convex tracking and ADMM-Q,
whereas the relative SRA target is favored on the box QP and in SISA.
This variation highlights the purpose of the proposed pipeline:
ADMM feedback is first encoded through an admissible online loss, while a
common P-OGD step controls the response to that feedback. Thus, changing the
penalty signal does not require designing a new adaptation mechanism or a new online-learning analysis. The experiments therefore support treating the feedback representation as a modular component of adaptive penalty selection.

\section{Conclusion and Limitations}
\label{sec:conclusion}

We formulate adaptive ADMM penalty selection as online convex optimization in
the log-penalty, providing a common framework in which different ADMM feedback
signals can be encoded through the online loss while sharing the same bounded
P-OGD response. This perspective yields sublinear regret for the online update
and a path-based convergence guarantee for fixed, exact convex two-block ADMM.
Empirically, online adaptation substantially reduces sensitivity to the initial
penalty across the controlled convex benchmarks, LLM quantization, and
federated learning. The preferred feedback representation varies across problem
settings, suggesting that penalty adaptation benefits from treating the
feedback signal as a modular design choice rather than prescribing a single
update rule for all problems. The online hyperparameters also transfer more
reliably across problem scales than a single raw penalty value.

The residual convergence analysis is limited to fixed, exact convex ADMM with
bounded realized iterates, and therefore does not cover the time-varying convex
sequences, ADMM-Q, or SISA. In addition, the feedback representation and its
response hyperparameters are still selected through calibration rather than
automatically. Extending the analysis to time-varying, grouped, inexact, and
nonconvex ADMM, and developing principled procedures for selecting the online
loss and its response parameters, remain important directions for future work.

\bibliographystyle{unsrtnat}
\bibliography{aaai2027}

\clearpage
\appendix

\section*{Supplementary Material}
This supplement is organized as follows.  Appendix~\ref{app:extended-related}
gives extended related work; Appendix~\ref{app:methods} derives both
residual-loss families and states the scalar and vector pseudocode; and
Appendix~\ref{app:protocols} gives the per-application formulations and
protocols.  Appendix~\ref{app:comprehensive-results} reports the complete
benchmark grids for the exact-convex suite, SISA, and ADMM-Q.
Appendix~\ref{app:vector-penalties} isolates where vector penalties help and
where they do not.  Appendix~\ref{app:aggressiveness} covers response
sensitivity, scale equivariance, baselines at their published defaults, and the
selection rule.  Appendix~\ref{app:reproducibility} is the reproducibility
record.  Appendix~\ref{app:proofs} contains the proofs, and
Appendix~\ref{app:theory-diagnostics} reports the numerical diagnostics that
test the assumptions those proofs make.

Cross-references of the form ``$n$ (main)'' point into the main paper; every
other number resolves within this document.  Negative results and scope
limitations are retained so that the empirical taxonomy can be evaluated
without relying only on headline cases.

\section{Extended Context and Relation to Prior Work}
\label{app:extended-related}

This section restores context removed from the seven-page main paper.  It is
also intended to make the novelty boundary explicit: the residual signals,
direct SRA/MpSRA resets, and OSQP square-root update are prior work; our
contribution is a common bounded online-response layer, its path-based
analysis, and the empirical comparison of admissible losses.

\paragraph{Residual and curvature adaptation.}
Classical residual balancing multiplies or divides the penalty when the primal
and dual residuals differ by a prescribed factor
\cite{he2000alternating,boyd2011distributed}; its behavior under rescaling
motivated the relative normalization of \citet{wohlberg2017admm}.  OSQP
normalizes infinity-norm residuals and proposes a square-root correction,
subject to an update interval and a refactorization deadband
\cite{stellato2020osqp}.  Spectral AADMM estimates local curvature using
safeguarded Barzilai--Borwein secants \cite{xu2017adaptive}, and ACADMM
specializes that construction to consensus problems with node-specific
penalties \cite{xu2017consensus}.  SRA replaces curvature estimates by a
curvature-free spectral-radius approximation and periodically resets one
penalty \cite{mccann2024robust}; MpSRA applies the same principle to known
constraint groups \cite{lozenski2026multiparameter}.  RLQP instead learns
scalar or constraint-wise OSQP policies from a training distribution
\cite{ichnowski2021rlqp}; it is a data-trained policy rather than a
training-free online update.

\paragraph{Variable-penalty guarantees.}
Analyses of adaptive ADMM commonly bound accumulated relative penalty changes,
assume summable variation, or eventually freeze the penalty
\cite{he2000alternating,xu2017relaxed,xu2017consensus,
lorenz2019nonstationary}.  These conditions make the product of changing
metrics controllable.  \citet{tang2024selfadaptive} provide an important
exception: on a semi-strongly convex class they allow non-summable adaptive
updates and obtain stronger rates than ours.  Our result occupies a different
generality--rate point.  It assumes convex two-block ADMM, exact subproblem
solves, bounded penalties, and bounded realized iterates; in return it permits
any bounded log-penalty path of sublinear length without strong convexity, but
only proves best-iterate residual decay.

The application theories impose different conditions and are not consequences
of our convex result.  Nonconvex ADMM convergence can require a
problem-dependent lower penalty bound \cite{wang2019global}.  The ADMM-Q
preprint instead assumes $\sum_k1/\rho_k<\infty$, which is compatible with its
geometrically increasing schedule and forces an unbounded penalty
\cite{lucas2026admmq,meng2024alps}.  Our bounded update does not satisfy
that condition, and we therefore treat ADMM-Q and SISA as empirical transfer
studies rather than theorem-instantiating experiments.

\paragraph{Online adaptation.}
Online convex optimization evaluates sequential decisions through regret
against a comparator \cite{zinkevich2003online,hazan2016introduction}.  Our
direct methodological precedent is OSGM \cite{gao2025osgm}, which treats a
gradient-method scaling parameter as an online decision and separates a
feedback loss from its response dynamics.  Hypergradient descent is another
precedent for adapting optimizer parameters through observed progress
\cite{baydin2018hypergradient}.  Neither result proves anything about an ADMM
penalty: the decision here changes the augmented Lagrangian and hence the next
residual observation.  This is why the main paper distinguishes standard
frozen-loss regret from the separate path-based ADMM argument and from the
conditional counterfactual-trajectory theorem.

\section{Loss Derivations and Penalty-Update Pseudocode}
\label{app:methods}
\label{app:loss-derivations}

\subsection{Completed-iteration convention}

Consider
\[
\min_{x,y}\ f(x)+g(y)
\qquad\mathrm{s.t.}\qquad Ax+By=c
\]
with an unscaled multiplier $\lambda$. Every adaptation rule first completes the
two primal updates and the multiplier update using the same $\rho^k$, and only
then chooses $\rho^{k+1}$.  Define
\[
\begin{aligned}
r^{k+1}&=Ax^{k+1}+By^{k+1}-c,\\
d^{k+1}&=B(y^{k+1}-y^k),\\
\Delta\lambda^{k+1}
 &=\lambda^{k+1}-\lambda^k=\rho^k r^{k+1}.
\end{aligned}
\]
The penalty update therefore observes one internally consistent completed
iteration.  SISA and ADMM-Q store unscaled multipliers, so they do not rescale
the multiplier when $\rho$ changes.  A separate implementation storing the
scaled dual $v=\lambda/\rho$ must apply
$v\leftarrow(\rho_{\rm old}/\rho_{\rm new})v$ to preserve $\lambda$.

\subsection{From residual balancing to an absolute-target loss}

The usual dual residual contains the current penalty:
$s^{k+1}=\rho^k A^\top d^{k+1}$, up to the sign convention.  Abstracting from
$A^\top$ and balancing the constraint-space quantities suggests
\[
 \|r^{k+1}\|\approx \rho\,\|d^{k+1}\|,
 \qquad
 \rho_{\rm abs}^{k+1}
   =\frac{\|r^{k+1}\|}{\|d^{k+1}\|}.
\]
Thus, in $u=\log\rho$, the completed iteration supplies the absolute target
\[
a_k^{\rm abs}
 =\log\|r^{k+1}\|_\epsilon-\log\|d^{k+1}\|_\epsilon.
\]
We do not claim this balance principle as new; it is the continuous target
suggested by residual balancing
\cite{he2000alternating,boyd2011distributed,wohlberg2017admm}.  We turn it into
the bounded convex loss
\[
\begin{aligned}
\ell_k^{\rm abs}(u)&=H_G(u-a_k^{\rm abs}),\\
\nabla\ell_k^{\rm abs}(u)
 &=\operatorname{clip}(u-a_k^{\rm abs};\pm G).
\end{aligned}
\]
where $H_G$ is the Huber function.  With
$\eta_k=\eta_0/\sqrt{k+1}$ and temporarily omitting projection and clipping,
\[
\boxed{\quad
\rho^{k+1}
 =(\rho^k)^{1-\eta_k}
  \left(\frac{\|r^{k+1}\|}{\|d^{k+1}\|}\right)^{\eta_k}.
\quad}
\]
The restoring factor $(\rho^k)^{1-\eta_k}$ makes this a relaxation toward an
absolute scale.  At $\eta_k=1/2$ it has the same geometric-interpolation shape
as the OSQP square-root update. It is not the shipped OSQP penalty rule: OSQP
uses normalized QP residuals, infinity norms, periodic proposals, and a
deadband applied to the proposed-to-current penalty ratio
\cite{stellato2020osqp}.

\subsection{From SRA/MpSRA to a relative-correction loss}

On a nondegenerate SRA update, the direct target is
\[
\rho_{\rm SRA}^{k+1}
 =\frac{\|\Delta\lambda^{k+1}\|}{\|d^{k+1}\|}
 =\rho^k\frac{\|r^{k+1}\|}{\|d^{k+1}\|}.
\]
Freezing the completed-iteration observation gives the log target
\[
\begin{aligned}
a_k^{\rm SRA}
 &=\log\|\Delta\lambda^{k+1}\|_\epsilon
   -\log\|d^{k+1}\|_\epsilon\\
 &=u^k+\log\|r^{k+1}\|_\epsilon-\log\|d^{k+1}\|_\epsilon
 \quad(\text{away from }\epsilon).
\end{aligned}
\]
The Online-SRA loss is $\ell_k^{\rm SRA}(u)=H_G(u-a_k^{\rm SRA})$.
In its quadratic region,
\[
\boxed{\quad
\rho^{k+1}
 =\rho^k
  \left(\frac{\|r^{k+1}\|}{\|d^{k+1}\|}\right)^{\eta_k}.
\quad}
\]
Here $\eta_k$ is a gain on a multiplicative correction rather than a
relaxation toward an absolute scale.  A unit step recovers the direct
nondegenerate SRA reset; the published scalar SRA additionally resets only
every $T$ iterations and uses finite multiplicative safeguards for zero
numerators or denominators \cite{mccann2024robust}.  Coordinatewise targets
recover the MpSRA signal \cite{lozenski2026multiparameter}.

\subsection{One scalar/vector update family}

Let known groups be indexed by $i=1,\ldots,q$, with $q=1$ in the scalar case.
For grouped penalties,
$R^k=\operatorname{diag}(\rho_1^kI,\ldots,\rho_q^kI)$ and
$u_i^k=\log\rho_i^k$.  The four online methods differ only in aggregation and
target:
\[
\begin{array}{lll}
\text{Scalar OGD:}
 &p_k=\|r^{k+1}\|,&q_k=\|d^{k+1}\|,\\
\text{Vector OGD:}
 &p_{k,i}=\|r_i^{k+1}\|,&q_{k,i}=\|d_i^{k+1}\|,\\
\text{Online SRA:}
 &p_k=\|\Delta\lambda^{k+1}\|,&q_k=\|d^{k+1}\|,\\
\text{Online MpSRA:}
 &p_{k,i}=\|\Delta\lambda_i^{k+1}\|,&q_{k,i}=\|d_i^{k+1}\|.
\end{array}
\]
For every scalar or coordinate, set
\[
\begin{aligned}
a_{k,i}&=\log\|p_{k,i}\|_\epsilon-\log\|q_{k,i}\|_\epsilon,\\
g_{k,i}&=\operatorname{clip}(u_i^k-a_{k,i};\pm G),\\
u_i^{k+1}&=\Pi_{\mathcal U_i}\!\left(u_i^k-\eta_k g_{k,i}\right).
\end{aligned}
\]
Here $\|v\|_\epsilon=\max\{\|v\|,\epsilon\}$ with $\epsilon=10^{-12}$.  For the
online losses the resulting target is clipped to $\mathcal U_i$ and the
subgradient to $\pm G$, so a vanishing numerator or denominator saturates the
target at an endpoint without producing an unbounded update; when both vanish
the penalty is held.  The direct SRA/MpSRA baselines reset the penalty outright
rather than taking a bounded step, so they instead use the published bounded
multiplicative safeguard $\tau_{SRA}=10$: a $0/0$ observation holds the
penalty, a zero numerator divides it by $\tau_{SRA}$, and a zero denominator
multiplies it by $\tau_{SRA}$, applied before projection and identically on the
exact-convex suite, ADMM-Q, and SISA.

\paragraph{Unified pseudocode for the four online methods.}
\begin{enumerate}
\item Initialize $u_i^0=\log\rho_i^0$ and choose
      $\mathcal U_i=[\log\rho_{\min,i},\log\rho_{\max,i}]$.
\item At iteration $k$, run both ADMM primal blocks and the unscaled
      multiplier update using $R^k$.
\item Form $r^{k+1}$, $d^{k+1}$, and
      $\Delta\lambda^{k+1}$ from that completed iteration.
\item Select the observation:
      \begin{itemize}
      \item Scalar OGD: globally aggregate $(r,d)$.
      \item Vector OGD: retain the groupwise $(r_i,d_i)$.
      \item Online SRA: globally aggregate $(\Delta\lambda,d)$.
      \item Online MpSRA: retain $(\Delta\lambda_i,d_i)$.
      \end{itemize}
\item Construct the corresponding $a_{k,i}$, set
      $\eta_k=\eta_0/\sqrt{k+1}$, and evaluate the Huber subgradient
      $g_{k,i}=\operatorname{clip}(u_i^k-a_{k,i};\pm G)$.
\item Set $u_i^{k+1}=\Pi_{\mathcal U_i}(u_i^k-\eta_kg_{k,i})$ and
      $\rho_i^{k+1}=e^{u_i^{k+1}}$.  The new penalty is first used in the next
      ADMM iteration.
\end{enumerate}
This is the implementation-level meaning of ``the loss is an input'' in the
main algorithm.  Huberization is not an extra solver branch: the existing
gradient clip is exactly the Huber subgradient.

\begin{algorithm}[tb]
\caption{Online scalar/grouped penalty update. This routine is called
\emph{after} a completed solver iteration; the solver itself is unchanged.}
\label{alg:supp-penalty-update}
\textbf{Input:} Completed observation
$\boldsymbol{\xi}_k=(r^{k+1},d^{k+1},\Delta\lambda^{k+1})$; an admissible target
rule $\mathcal A:\boldsymbol{\xi}_k\mapsto a_k$ (Table~\ref{tab:supp-penalty-map});
grouping $M\in\{\mathrm{scalar},\mathrm{grouped}\}$; $(\eta_0,G)$; boxes
$\{\mathcal U_i\}$.
\begin{algorithmic}[1]
\IF{$M=\mathrm{grouped}$}
  \STATE Retain $\boldsymbol{\xi}_{k,i}$ for every known group
\ELSE
  \STATE Aggregate $\boldsymbol{\xi}_k$ globally and use one coordinate
\ENDIF
\FOR{each scalar/group coordinate $i$}
  \STATE $a_{k,i}\leftarrow\mathcal A(\boldsymbol{\xi}_{k,i})$
  \COMMENT{target supplied by the loss rule}
  \STATE $g_{k,i}\leftarrow
  \operatorname{clip}(u_i^k-a_{k,i};[-G,G])$
  \STATE $\boxed{u_i^{k+1}\leftarrow\Pi_{\mathcal U_i}
  (u_i^k-\eta_0g_{k,i}/\sqrt{k+1})}$
  \STATE $\rho_i^{k+1}\leftarrow e^{u_i^{k+1}}$
\ENDFOR
\STATE \textbf{return} $R^{k+1}$, used first in solver iteration $k+1$
\end{algorithmic}
\end{algorithm}

\begin{table*}[t]
\centering
\footnotesize
\setlength{\tabcolsep}{4pt}
\renewcommand{\arraystretch}{1.15}
\caption{Penalty adaptation rules used in the experiments. ``Direct'' means the
residual-derived value is installed without the OGD response layer.}
\label{tab:supp-penalty-map}
\setlength{\rightskip}{0pt plus 1fil}
\begin{tabular}{@{}p{.17\textwidth}p{.12\textwidth}p{.55\textwidth}@{}}
\toprule
Method & Granularity & Penalty action\\
\midrule
Fixed & scalar/grouped & No adaptation.\\
SISA prescribed & client/scalar & Base SISA multiplicative penalty schedule,
applied independently of residual observations \cite{zhou2026pisa}.\\
ADMM-Q geometric & layer scalar & $\rho^{k+1}=\gamma\rho^k$, as in the base
quantization method \cite{lucas2026admmq}.\\
Boyd heuristic & scalar & Multiplicative deadband update from primal--dual
residual imbalance.\\
Spectral AADMM & scalar & Barzilai--Borwein curvature estimate with a
correlation safeguard.\\
ACADMM & client/block & Consensus-specific safeguarded spectral estimates with
node-specific penalties.\\
SRA & scalar & Direct multiplier-increment / second-block-movement reset every
$T$ iterations, with zero- and infinite-ratio safeguards.\\
MpSRA & grouped & Coordinatewise direct SRA reset.\\
Normalized OSQP & scalar & Square-root proposal from normalized infinity-norm QP
residuals, accepted only when the proposed penalty factor leaves
$[1/\tau,\tau]$.\\
Absolute OGD & scalar/grouped & Projected Huber-OGD toward $a_k^{\rm abs}$.\\
Online SRA/MpSRA & scalar/grouped & Projected Huber-OGD toward $a_k^{\rm SRA}$.\\
\bottomrule
\end{tabular}
\end{table*}

\section{Application Formulations and Algorithms}
\label{app:protocols}

\paragraph{Theory--application scope.}
The residual-convergence theorem applies to the exact convex splits below.
SISA and ADMM-Q reuse the same projected penalty update but not that theorem:
their stochastic/inexact and discrete updates violate its assumptions.  The
property that transfers mechanically is update-side path control,
\[
|u^{k+1}-u^k|\le\eta_kG,\qquad
\sum_{k<K}|u^{k+1}-u^k|\le2\eta_0G\sqrt K,
\]
which is independent of convexity and limits penalty motion inside the
safeguard interval.  Their experiments consequently test initialization
robustness at a competitive performance level, not nonconvex convergence or
verification of the incremental-ISS assumption.

\subsection{Exact convex splits}
\label{app:convex-formulations}

\paragraph{Static formulations.}
All three static families use the exact split $x=z$:
\[
\min_{x,z}\ \tfrac12x^\top Qx+q^\top x+h(z)
\qquad\mathrm{s.t.}\qquad x=z.
\]
For the smooth quadratic, $h(z)=\tfrac{\nu}{2}\|z\|^2$; for Lasso,
$Q=A^\top A$, $q=-A^\top b$, and $h(z)=\lambda\|z\|_1$; for the box QP,
$h(z)=I_{[\ell,u]}(z)$.  The $x$-update is a linear solve and the $z$-update
is respectively a shrinkage, soft-thresholding, or box-projection step.
Lasso is the standard $\ell_1$-regularized regression model of
\citet{tibshirani1996lasso}; box-constrained QPs are among the canonical
operator-splitting examples in OSQP \cite{stellato2020osqp}.  The smooth
quadratic is a conditioning control constructed for this paper rather than a
claimed reproduction of a published numerical instance.

\paragraph{Dynamic QP formulations.}
The five warm-started application families use the canonical OSQP split
\[
\min_x\ \tfrac12x^\top P_ex+q_e^\top x
\qquad\mathrm{s.t.}\qquad \ell_e\le A_ex\le u_e,
\]
equivalently $A_ex=z$ with $g_e(z)=I_{[\ell_e,u_e]}(z)$.  The episode index
$e$ changes problem data under stationary, gradual, abrupt, or noisy regimes.
The families are MPC, Huber regression, Lasso paths, portfolio allocation,
and soft-margin SVMs, standard control, robust-regression, statistics,
finance, and classification models
\cite{garcia1989mpc,huber1964robust,tibshirani1996lasso,
cortes1995support,stellato2020osqp}.  These experiments use a common dense
implementation of the OSQP-form splitting; they are not runs of the shipped
OSQP software package.

\begin{table*}[t]
\centering
\footnotesize
\setlength{\tabcolsep}{4pt}
\caption{Provenance and purpose of the controlled convex families.  ``Ours''
means the numerical generator is ours; the underlying optimization model is
not new.}
\label{tab:supp-benchmark-provenance}
\setlength{\rightskip}{0pt plus 1fil}
\begin{tabular}{p{.15\textwidth}p{.27\textwidth}p{.25\textwidth}p{.13\textwidth}}
\toprule
Family & Mathematical source & Why included & Instances\\
\midrule
Smooth quadratic & Convex quadratic split \cite{boyd2011distributed} &
Clean conditioning, exact solves & Ours\\
Lasso / Lasso path & $\ell_1$ regression \cite{tibshirani1996lasso}; OSQP
family \cite{stellato2020osqp} & Nonsmooth prox block; warm-start drift & Ours\\
Box QP & Box-constrained QP \cite{stellato2020osqp} &
Projection-dominated; relative loss strong & Ours\\
Huber regression & Robust loss \cite{huber1964robust}; QP benchmark
\cite{stellato2020osqp} & Piecewise-quadratic changes & Ours\\
MPC & Receding-horizon QP \cite{garcia1989mpc,stellato2020osqp} &
Warm-started temporal drift & Ours\\
Portfolio / SVM & OSQP families \cite{stellato2020osqp}; soft margin
\cite{cortes1995support} & Changing constraints and data geometry & Ours\\
Fresh-minibatch consensus & Stochastic \cite{ouyang2013stochastic} and
consensus \cite{boyd2011distributed} ADMM & Noisy penalty observations without
nonconvexity & Ours\\
Scaled multiconstraint QP & MpSRA design \cite{lozenski2026multiparameter} &
Grouped penalties under known scale mismatch & Reproduction\\
\bottomrule
\end{tabular}
\end{table*}

\paragraph{Application pseudocode and penalty-update mapping.}
\begin{algorithm}[tb]
\caption{Exact convex ADMM with a swappable penalty update.}
\label{alg:supp-exact-convex}
\begin{algorithmic}[1]
\STATE \textbf{[BASE ADMM]}
$x^{k+1}\leftarrow\arg\min_x
f_e(x)+\langle\lambda^k,Ax-z^k\rangle+
\tfrac12\|Ax-z^k\|_{R^k}^2$
\STATE \textbf{[BASE ADMM]}
$z^{k+1}\leftarrow\operatorname{prox}_{g_e}^{R^k}
(Ax^{k+1}+(R^k)^{-1}\lambda^k)$
\STATE \textbf{[BASE ADMM]}
$r\leftarrow Ax^{k+1}-z^{k+1}$,\quad
$d\leftarrow z^{k+1}-z^k$
\STATE \textbf{[BASE ADMM]}
$\Delta\lambda\leftarrow R^kr$,\quad
$\lambda^{k+1}\leftarrow\lambda^k+\Delta\lambda$
\STATE \textbf{[PENALTY UPDATE]} Select Scalar/Vector OGD or
Online SRA/MpSRA observations and call
Algorithm~\ref{alg:supp-penalty-update}
\STATE Baseline alternatives use Table~\ref{tab:supp-penalty-map}
\IF{the problem is dynamic}
  \STATE Warm-start $(x,z,\lambda,u)$ into episode $e+1$ without resetting
  the online-update state
\ENDIF
\end{algorithmic}
\end{algorithm}

\paragraph{Evaluation protocol and result location.}
The static held-out split uses seeds $100$--$109$, 200 iterations, and
$\rho_0\in\{10^{-3},1,10^3\}$.  The dynamic split uses seeds $100$--$119$,
six warm-started episodes, and 25 iterations per episode.  Every convex
result we report --- the main table and its per-family expansions in
Tables~\ref{tab:supp-static-complete} and~\ref{tab:supp-dynamic-complete} ---
uses the penalty-free measure at the single jointly calibrated response
$(\eta_0,G)=(.5,16)$.  We do not report the convex suite on a second measure
or a second response setting.

\subsection{Fresh-minibatch convex consensus diagnostic}
\label{app:stochastic-consensus}

\paragraph{Problem formulation.}
For client weights $\alpha_i$, local logistic losses $f_i$, and
regularization $\lambda$, the diagnostic solves
\[
\begin{aligned}
\min_{\{x_i\},z}\ 
\quad&
\sum_{i=1}^N\alpha_i f_i(x_i)+\frac{\lambda}{2}\|z\|^2\\
\mathrm{s.t.}\quad&x_i=z,\qquad i=1,\ldots,N.
\end{aligned}
\]
This is a synthetic convex mechanism test, not canonical SISA.  A positive
\texttt{gradient\_batches} value samples new indices without replacement at
every iteration; no fixed minibatch is reused.  Fresh stochastic gradients
are standard in stochastic ADMM \cite{ouyang2013stochastic}, but this exact
heterogeneous logistic-consensus protocol is ours.

\paragraph{Purpose.}
This diagnostic asks a narrow mechanism question: what happens when the
penalty update observes residuals produced by unbiased but persistently
noisy local updates?  The full-gradient arm is a clean control, the one- and
two-minibatch arms isolate persistent noise, and the increasing-batch arm
tests whether feasibility recovers when the observation noise is removed.
It is not presented as a standard SISA training recipe or as an asymptotic
stochastic-ADMM theorem.

\paragraph{Application pseudocode and penalty-update mapping.}
\begin{enumerate}
\item \textbf{[BASE CONSENSUS]} For every client, sample the requested fresh minibatches and take one
      stable proximal-gradient step on
      $f_i(x_i)+\lambda_i^\top(x_i-z^k)
      +\tfrac{\rho_i^k}{2}\|x_i-z^k\|^2$.
\item \textbf{[BASE CONSENSUS]} Compute the exact weighted consensus update
      \[
      z^{k+1}=
      \frac{\sum_i\alpha_i(\lambda_i^k+\rho_i^kx_i^{k+1})}
           {\lambda+\sum_i\alpha_i\rho_i^k}.
      \]
\item \textbf{[BASE CONSENSUS]} Set $r_i=x_i^{k+1}-z^{k+1}$,
      $d_i=z^{k+1}-z^k$, and
      $\Delta\lambda_i=\rho_i^kr_i$; then update the multipliers.
\item \textbf{[PENALTY UPDATE]} Scalar OGD uses weighted-RMS $\|r\|_\alpha$ and $\|d\|$;
      Vector OGD uses $(\|r_i\|,\|d\|)$; Online SRA uses weighted-RMS
      $\|\Delta\lambda\|_\alpha$ and $\|d\|$; Online MpSRA uses
      $(\|\Delta\lambda_i\|,\|d\|)$.
\end{enumerate}

\paragraph{Evaluation protocol and result location.}
Each configuration uses five seeds,
$\rho_0\in\{.01,1,100\}$, and 500 iterations. The complete table reports the
full-gradient control, one- and two-minibatch stress tests, and the
increasing-batch recovery arm for every evaluated method; see
Table~\ref{tab:supp-stochastic-complete}.

\subsection{Federated SISA}
\label{app:sisa-formulation}

\paragraph{Problem formulation.}
PISA/SISA addresses distributed empirical-risk minimization through the
consensus model
\[
\min_{\{w_i\},z}\ 
\sum_{i=1}^N\alpha_iF_i(w_i)+\frac{\lambda}{2}\|z\|^2
\qquad\mathrm{s.t.}\qquad w_i=z.
\]
SISA is the second-moment-preconditioned specialization of PISA
\cite{zhou2026pisa}.  Its local $w_i$ step is an inexact stochastic
preconditioned step rather than an exact ADMM subproblem solve.  The canonical
experiments here use ten clients and accumulate each client's full local
dataloader within a communication round
(\texttt{sisa\_gradient\_batches=0}).  This is our canonical evaluation
protocol; the fresh-minibatch mechanism test in
Section~\ref{app:stochastic-consensus} changes that protocol explicitly.  We
evaluate MNIST, Fashion-MNIST, and CIFAR-10
\cite{lecun1998mnist,xiao2017fashion,krizhevsky2009cifar}.

Writing $\widehat g_i^k$ for the accumulated local gradient,
$\widehat v_i^k$ for SISA's second-moment state, and $\rho_{\rm ada}$ for its
fixed preconditioner coefficient, the implemented updates are
\[
\begin{aligned}
w_i^{k+1}
 &=z^k-\frac{\widehat g_i^k+\pi_i^k}
 {\sigma_i^k+\rho_{\rm ada}(\sqrt{\widehat v_i^k}+\epsilon_{\rm rms})},\\
z^{k+1}
 &=\frac{\sum_i\alpha_i(\sigma_i^kw_i^{k+1}+\pi_i^k)}
 {\lambda+\sum_i\alpha_i\sigma_i^k},\\
\pi_i^{k+1}
 &=\pi_i^k+\sigma_i^k(w_i^{k+1}-z^{k+1}).
\end{aligned}
\]
All divisions in the first line are elementwise.  The adaptive object in this
paper is the consensus penalty $\sigma_i^k$, not the fixed
$\rho_{\rm ada}$ inside SISA's preconditioner.

\paragraph{Application pseudocode and penalty-update mapping.}
\begin{algorithm}[tb]
\caption{SISA with a swappable consensus-penalty update. Marked
update lines replace only the base penalty schedule.}
\label{alg:supp-sisa}
\textbf{Input:} $K$ communication rounds and an adaptation-rule choice.
\begin{algorithmic}[1]
\FOR{$k=0,\ldots,K-1$}
  \STATE \textbf{[BASE SISA]} Accumulate
  $(\widehat g_i^k,\widehat v_i^k)$ and compute every $w_i^{k+1}$ by the
  preconditioned inexact local update above
  \STATE \textbf{[BASE SISA]} Compute the weighted closed-form $z^{k+1}$
  \STATE \textbf{[BASE SISA]}
  $r_i\leftarrow w_i^{k+1}-z^{k+1}$,\quad
  $d_i\leftarrow z^{k+1}-z^k$
  \STATE \textbf{[BASE SISA]}
  $\Delta\pi_i\leftarrow\sigma_i^kr_i$,\quad
  $\pi_i^{k+1}\leftarrow\pi_i^k+\Delta\pi_i$
  \STATE \textbf{[PENALTY UPDATE]} Select one observation:
  \STATE Scalar OGD:
  $p\leftarrow\sqrt{\sum_i\alpha_i\|r_i\|^2}$,
  $q\leftarrow\|z^{k+1}-z^k\|$; share $\sigma^{k+1}$
  \STATE Vector OGD:
  $(p_i,q_i)\leftarrow(\|r_i\|,\|z^{k+1}-z^k\|)$
  \STATE Online SRA:
  $p\leftarrow\sqrt{\sum_i\alpha_i\|\Delta\pi_i\|^2}$; use the same $q$
  and share $\sigma^{k+1}$
  \STATE Online MpSRA:
  $(p_i,q_i)\leftarrow(\|\Delta\pi_i\|,\|z^{k+1}-z^k\|)$
  \STATE Call Algorithm~\ref{alg:supp-penalty-update}; direct SRA/MpSRA install
  ratios periodically, and other baselines follow
  Table~\ref{tab:supp-penalty-map}
\ENDFOR
\end{algorithmic}
\end{algorithm}

All online modes update every communication round with
$\eta_k=\eta_0/\sqrt{k+1}$.  Direct scalar SRA uses the published
$k\bmod T=1$ phase, whereas direct MpSRA uses the multiparameter paper's
$k\bmod T=0$ phase.  The Lipschitz floor is disabled in the reported online
rows and appears only as an ablation.

\paragraph{Evaluation protocol and result location.}
The canonical grid is
$\{\text{MNIST},\text{F-MNIST},\text{CIFAR-10}\}\times$
three label-skew partitions $\times$
$\sigma_0\in\{100,1000,10000\}\times$ three seeds, using 500 rounds.
The complete dataset--partition grid, including three-seed SD and
initialization swing, is in Table~\ref{tab:supp-sisa-complete}. The dedicated
scalar--vector comparison is in Section~\ref{app:sisa-vector-neutral}, and
the frozen-response neighborhood audit is in
Section~\ref{app:replicated-response-neighborhoods}.

\subsection{LLM post-training quantization (ADMM-Q)}
\label{app:admmq-formulation}

\paragraph{Problem formulation.}
For one linear layer, let $W_0$ be its full-precision weight and $H\succeq0$
the calibration Hessian.  ADMM-Q uses
\[
\begin{aligned}
\min_{W,D}\ 
\quad&
\frac12\operatorname{tr}\!\big((W-W_0)^\top H(W-W_0)\big)
+I_{\mathcal Q}(D)\\
\mathrm{s.t.}\quad&W=D,
\end{aligned}
\]
where $\mathcal Q$ is the discrete quantization grid
\cite{huang2021admmq,lucas2026admmq}.  The layerwise Hessian surrogate follows
the GPTQ reconstruction view \cite{frantar2022gptq}.  After diagonal curvature normalization,
the implementation uses $H_s=Q\operatorname{diag}(\boldsymbol\omega)Q^\top$ with curvature eigenvalues $\boldsymbol\omega$, and solves
each continuous update in that eigenbasis.

\paragraph{Layerwise ADMM-Q pseudocode.}
\begin{algorithm}[tb]
\caption{ADMM-Q with a swappable layer penalty update. The marked line
replaces only the geometric penalty schedule of the base method.}
\label{alg:supp-admmq}
\begin{algorithmic}[1]
\STATE Initialize $D^0\leftarrow W_0$, $V^0\leftarrow0$, and scalar or
channelwise $R^0$
\FOR{$k=0,\ldots,299$}
  \STATE \textbf{[BASE ADMM-Q]}
  $W^{k+1}\leftarrow
  (H_s+R^k)^{-1}(H_sW_0+R^kD^k-V^k)$
  \STATE \textbf{[BASE ADMM-Q]}
  $D^{k+1}\leftarrow\Pi_{\mathcal Q}
  (W^{k+1}+(R^k)^{-1}V^k)$, including curvature scaling
  \STATE \textbf{[BASE ADMM-Q]}
  $r\leftarrow W^{k+1}-D^{k+1}$,\quad
  $d\leftarrow D^{k+1}-D^k$
  \STATE \textbf{[BASE ADMM-Q]}
  $\Delta V\leftarrow R^kr$,\quad
  $V^{k+1}\leftarrow V^k+\Delta V$
  \STATE \textbf{[PENALTY UPDATE]} Select Scalar/Vector OGD or
  Online SRA/MpSRA observations and call
  Algorithm~\ref{alg:supp-penalty-update}
  \STATE Baselines use the geometric, SRA/MpSRA, or normalized-OSQP row of
  Table~\ref{tab:supp-penalty-map}
\ENDFOR
\STATE \textbf{return} quantized layer $D$ and initialize a separate
adaptation state for the next layer
\end{algorithmic}
\end{algorithm}
The Qwen3-1.7B matched grids evaluate Scalar OGD, Online SRA, scalar direct
SRA, normalized OSQP, Boyd residual balancing, spectral AADMM, and the
geometric schedule at both W3 and W4.  Channelwise direct MpSRA additionally
has a complete W4 grid but no matched W3 grid, and is therefore not imputed
at W3.  Vector OGD was evaluated as a negative-control diagnostic.  The
channelwise Online-MpSRA formula above is the faithful coordinatewise
mapping and is implemented in the separate from-scratch MNIST ADMM-Q branch;
it is not presented as an evaluated headline LLM arm.

\paragraph{Evaluation protocol and result location.}
The main result quantizes Qwen3-1.7B-Base to W3 and W4, uses three seeds and
$\rho_0\in\{.01,.1,1,10\}$, and evaluates WikiText-2 and C4-new perplexity.
The evaluation corpora are standard language-model benchmarks
\cite{merity2017pointer,raffel2020c4}.  Scalar OGD uses
$(\eta_0,G)=(.1,10)$. The complete W3 and W4 grids are in
Tables~\ref{tab:supp-admmq-w3-complete} and
\ref{tab:supp-admmq-w4-complete}; the cross-model frozen-response audit is in
Table~\ref{tab:supp-admmq-scale-transfer}. Code paths, commands, data
artifacts, and environment information are consolidated in the
reproducibility record (Section~\ref{app:reproducibility}).

\subsection{Timing benchmark for the adaptation-cost measurement}
\label{app:wallclock-formulations}

The wall-clock measurement in Section~\ref{app:wallclock} is run on three
separate convex splitting problems, not on the eight families above. They are
introduced here because a timing comparison needs problems whose per-iteration
cost differs by orders of magnitude: the point at issue is whether the extra
scalar update per iteration is repaid by the iterations it saves, and that
trade is invisible on problems whose iterations are all equally cheap. All
three are standard ADMM splittings; the generators are ours.

\paragraph{Consensus Lasso.} Six workers hold disjoint blocks
$(\mA_i,\boldsymbol{b}_i)$ with $36$ observations each and $d=30$ features, and solve
\begin{equation*}
\min_{\{\vx_i\},\vz}\ \sum_{i=1}^{6}\tfrac12\|\mA_i\vx_i-\boldsymbol{b}_i\|_2^2
+\lambda\|\vz\|_1
\quad\text{s.t.}\quad \vx_i=\vz .
\end{equation*}
The $\vx_i$-update is a per-worker linear solve and the $\vz$-update a
soft-threshold of the averaged local iterates. A planted $\boldsymbol{\beta}$ has six
nonzeros; each worker's design is drawn with log-normal column scales
($\sigma=.65$) and unit-normalized columns, and $\boldsymbol{b}_i=\mA_i\boldsymbol{\beta}+.15\,\xi$.
Here $\lambda=.06$. The per-iteration cost is dominated by six $30\times30$
solves, so iterations are cheap and nearly uniform.

\paragraph{Graphical Lasso.} For a sample covariance $\mathbf{S}$ over $p=20$
variables from $120$ draws,
\begin{equation*}
\min_{\mathbf{X}\succ0,\;\mathbf{Z}}\ -\log\det\mathbf{X}+\mathrm{tr}(\mathbf{S}\mathbf{X})
+\lambda\!\!\sum_{i\neq j}\!|Z_{ij}|
\quad\text{s.t.}\quad \mathbf{X}=\mathbf{Z} .
\end{equation*}
The $\mathbf{X}$-update is an eigendecomposition with the closed-form spectral map
$x_i=\bigl(\nu_i+\sqrt{\nu_i^2+4\rho}\bigr)/2\rho$ applied to the eigenvalues
$\nu_i$ of $\rho(\mathbf{Z}-\mathbf{U})-\mathbf{S}$; the $\mathbf{Z}$-update soft-thresholds the
off-diagonal only. The ground-truth precision matrix has $8\%$ edge density
with weights in $[.15,.45]$ and a diagonal chosen for positive definiteness;
$\lambda=.08$. Every iteration costs a $20\times20$ eigendecomposition, so
this family is the one where per-iteration overhead is most likely to matter
relative to the iteration count.

\paragraph{Total-variation denoising.} For an observed signal
$\boldsymbol{b}\in\R^{n}$ with $n=160$ and the difference operator $\mD$,
\begin{equation*}
\min_{\vx,\vz}\ \tfrac12\|\vx-\boldsymbol{b}\|_2^2+\lambda\|\vz\|_1
\quad\text{s.t.}\quad \mD\vx=\vz .
\end{equation*}
The $\vx$-update solves a tridiagonal system and the $\vz$-update is a
soft-threshold. The truth is piecewise constant with seven equal-length
levels drawn $\mathcal N(0,.8^2)$, observed under noise $.18$; $\lambda=.35$.
This is the badly conditioned member of the three: the penalty controls how
strongly the difference constraint is enforced, iteration counts run three to
five times those of the other two, and it is the only family on which the
arms separate sharply.

\paragraph{Protocol.} Three seeds per problem, a single CPU thread, a cap of
$150$ iterations, and a common tolerance $10^{-4}$. The oracle column is the
per-instance best of the nine-point fixed grid
$\rho\in\{.01,.03,.1,.3,1,3,10,30,100\}$. The adaptive arms all start from
$\rho^0=1$: residual balancing and spectral AADMM with update period two
(the latter with correlation safeguard $.2$), and absolute-target OGD with
$(\eta_0,G)=(.35,2)$, EMA $.2$, and every-iteration updates. Note that this
OGD setting is the one calibrated for this timing suite and is \emph{not} the
$(\eta_0,G)=(.5,16)$ response used for the exact-convex results; the two
suites are separate measurements and are not pooled.

\section{Complete Benchmark Results}
\label{app:comprehensive-results}

The ordering below follows the application formulations in the preceding
section: exact convex families, the noisy-consensus diagnostic, federated
SISA, and LLM ADMM-Q. Focused vector-penalty and response-sensitivity
experiments follow this primary benchmark block.

\paragraph{Statistical convention.}
Unless a table says otherwise, an entry
$m\pm s\,[\Delta_{\rm init}]$ reports the mean $m$, sample standard deviation
$s$ across all completed seed--initialization runs, and initialization swing
\[
\Delta_{\rm init}
=\max_{\rho_0}\overline M(\rho_0)
 -\min_{\rho_0}\overline M(\rho_0),
\]
where $\overline M(\rho_0)$ first averages over seeds.  Thus the SD includes
both seed and initialization variation, while the bracketed quantity isolates
the shift of the seed-mean performance when only the initial penalty changes.
For accuracy, larger is better; for solution error, log-merit AUC, objective
gap, residual, and perplexity, smaller is better.  The tables use only completed runs.  Ongoing
sensitivity jobs are not mixed into these statistics.

\subsection{Complete Exact-Convex Results}
\label{app:convex-complete}

These are the per-family expansions of Table~\ref{tab:convex-main}: the same
penalty-free measure, the same jointly calibrated response
$(\eta_0,G)=(.5,16)$, the same held-out seeds.  Table~\ref{tab:convex-main}
reports the worst cell over $\rho_0$ and its span; the tables here report the
whole distribution behind those two numbers, so nothing in this section is
scored differently from the main text.  Direct SRA uses the calibrated $T=5$
and OSQP the calibrated $(P,\tau_{OSQP})=(5,5)$
\cite{mccann2024robust,stellato2020osqp}.

Table~\ref{tab:supp-static-complete} covers the three static families, where
the score is the relative solution error $\|\vy^K-\vy^\star\|/\|\vy^\star\|$
after $200$ iterations, in $\log_{10}$, over $n=30$ runs per cell (ten
held-out seeds $\times$ three initial penalties).

\begin{table*}[t]
\centering
\scriptsize
\setlength{\tabcolsep}{4pt}
\caption{Static exact-convex relative solution error ($\log_{10}$),
mean$\pm$SD $[\Delta_{\rm init}]$ over $n=30$ runs per cell; lower is better.
Penalty-free measure at $(\eta_0,G)=(.5,16)$, i.e.\ the measure and
configuration of Table~\ref{tab:convex-main}, but pooled over all runs
rather than reported at the worst initial penalty after a median over
seeds; a worst-case cell there can therefore read better than the pooled
mean here where the seed distribution is left-skewed, as on the box QP.}
\label{tab:supp-static-complete}
\begin{tabular}{lccc}
\toprule
Method & Smooth quadratic & Lasso & Box QP\\
\midrule
Fixed &
$-5.158\pm7.052\,[14.802]$ &
$-4.362\pm5.536\,[11.946]$ &
$-1.438\pm1.676\,[3.513]$\\
SRA &
$-14.954\pm0.128\,[0.009]$ &
$-12.028\pm0.485\,[\mathbf{0.000}]$ &
$\mathbf{-10.484}\pm1.633\,[0.202]$\\
OSQP &
$-14.369\pm0.145\,[0.030]$ &
$-11.983\pm0.446\,[0.021]$ &
$-10.239\pm2.387\,[2.062]$\\
Scalar OGD &
$\mathbf{-14.984}\pm0.145\,[0.026]$ &
$-12.028\pm0.484\,[\mathbf{0.000}]$ &
$-8.150\pm1.505\,[0.086]$\\
Online SRA &
$-14.956\pm0.159\,[0.013]$ &
$\mathbf{-12.033}\pm0.490\,[0.005]$ &
$-10.461\pm1.606\,[0.204]$\\
\bottomrule
\end{tabular}
\end{table*}

Table~\ref{tab:supp-dynamic-complete} gives the corresponding dynamic results.
Each cell aggregates $240$ observations from twenty held-out seeds, four
change regimes, and three initial penalties.  Every method receives the same
$25$ iterations per episode and carries its complete state into the next
episode.

\begin{table*}[t]
\centering
\scriptsize
\setlength{\tabcolsep}{3.2pt}
\caption{Warm-started dynamic penalty-free log-merit AUC,
mean$\pm$SD $[\Delta_{\rm init}]$ over $n=240$ runs per cell; lower is better.
Same measure and configuration as Table~\ref{tab:convex-main}, pooled over
runs rather than reported at the worst initial penalty.}
\label{tab:supp-dynamic-complete}
\resizebox{\textwidth}{!}{%
\begin{tabular}{lccccc}
\toprule
Method & MPC & Huber & Lasso path & Portfolio & SVM\\
\midrule
Fixed &
$-2.378\pm2.341\,[0.459]$ &
$-2.389\pm3.087\,[2.953]$ &
$-1.959\pm2.358\,[3.437]$ &
$-1.824\pm2.383\,[4.271]$ &
$-0.926\pm1.431\,[2.789]$\\
SRA &
$-2.814\pm2.267\,[0.441]$ &
$-5.106\pm3.591\,[0.361]$ &
$-3.834\pm1.977\,[0.838]$ &
$-3.874\pm2.587\,[0.357]$ &
$-2.207\pm0.891\,[0.480]$\\
OSQP &
$\mathbf{-3.074}\pm2.203\,[0.410]$ &
$-4.993\pm3.425\,[0.347]$ &
$-3.300\pm1.970\,[\mathbf{0.059}]$ &
$-3.137\pm2.054\,[0.724]$ &
$-2.311\pm0.890\,[\mathbf{0.284}]$\\
Scalar OGD &
$-2.931\pm2.152\,[\mathbf{0.058}]$ &
$\mathbf{-5.208}\pm3.569\,[0.321]$ &
$\mathbf{-4.758}\pm2.423\,[0.214]$ &
$\mathbf{-4.218}\pm2.653\,[0.414]$ &
$\mathbf{-2.563}\pm1.071\,[0.317]$\\
Online SRA &
$-2.838\pm2.207\,[0.674]$ &
$-4.996\pm3.803\,[\mathbf{0.021}]$ &
$-4.433\pm2.300\,[0.364]$ &
$-4.005\pm2.609\,[0.386]$ &
$-2.330\pm0.816\,[0.549]$\\
\bottomrule
\end{tabular}}
\end{table*}

Read per family rather than as a win count, the loss-family result is
narrower than the aggregate suggests.  Absolute-target
OGD has the best mean on four of the five dynamic families (Huber, Lasso path,
portfolio, SVM); OSQP is best on MPC.  The static
families do not separate the adaptive rules at all: direct SRA, Online SRA, and
absolute-target OGD agree to two decimal places on the smooth and Lasso
families, and on the box QP the two relative rules are within $.03$ of each
other while the anchored target trails both by more than two decades.  What
does transfer across every family is the initialization swing:
$\Delta_{\rm init}$ for fixed ADMM runs $0.46$--$14.8$, whereas every adaptive
rule except normalized OSQP stays below $0.9$ everywhere.  The claim the paper
makes is therefore about robustness to $\rho_0$, not about uniform dominance on
the score itself, and on the static families it is a claim the baselines
satisfy too.

\paragraph{Significance.}
With twenty held-out seeds each dynamic family--comparison rests on $240$
paired cells, so a one-sided Wilcoxon signed-rank test is no longer bounded
away from significance by the seed count (at five seeds the smallest
attainable $p$ is $2^{-5}=.031$, which cannot survive correction across
families).  Table~\ref{tab:supp-dynamic-significance} pairs absolute-target
OGD against each baseline on identical (family, regime, seed, $\rho_0$) cells
and applies Holm correction across all twenty tests.  Eighteen of the twenty
are significant at the $.05$ level.  The two that are not are exactly the
cells the per-family reading above identifies: on MPC, OGD is
indistinguishable from Online SRA and loses to OSQP.

\paragraph{Per-scenario winners.}
The main text also reports a scenario-level count, which is a coarser but
assumption-free reading of the same runs.  A dynamic scenario is one
(family, change regime) pair, giving $5\times4=20$ of them; a method wins a
scenario if it attains the best worst-initialization merit there, so the
count rewards a method that never needs a lucky $\rho_0$ rather than one that
is good on average.  Table~\ref{tab:supp-scenario-winners} gives the tally.
Absolute-target OGD takes 13 of the 20 against 3 for normalized OSQP and 2
each for direct SRA and Online SRA.  The count and the paired tests agree on
the ordering; the two disagree only in what they are sensitive to, since a
scenario win says nothing about the size of the margin.

\begin{table}[!ht]
\centering
\small
\caption{Scenario-level winners on the dynamic suite: number of the 20
(family, regime) scenarios on which each method attains the best
worst-initialization penalty-free merit, over twenty held-out seeds and three
initial penalties.}
\label{tab:supp-scenario-winners}
\begin{tabular}{@{}lr@{}}
\toprule
Method & Scenarios won\\
\midrule
Absolute-target OGD & \bfseries 13\\
Normalized OSQP     & 3\\
Direct SRA          & 2\\
Online SRA          & 2\\
\midrule
Total               & 20\\
\bottomrule
\end{tabular}
\end{table}

\begin{table*}[t]
\centering
\scriptsize
\setlength{\tabcolsep}{5pt}
\caption{Paired one-sided Wilcoxon signed-rank tests, absolute-target OGD
against each baseline on the dynamic suite: median paired difference in
log-merit AUC (negative favours OGD) with the Holm-adjusted $p$ in
parentheses, corrected across all twenty tests.  $n=240$ paired cells per
entry ($20$ seeds $\times$ $4$ regimes $\times$ $3$ initial penalties).}
\label{tab:supp-dynamic-significance}
\begin{tabular}{lcccc}
\toprule
Family & vs.\ Fixed & vs.\ SRA & vs.\ OSQP & vs.\ Online SRA\\
\midrule
MPC & $-0.36\,({<}10^{-10})$ & $-0.04\,(3\times 10^{-5})$ & $+0.19\,(\text{n.s.})$ & $+0.01\,(\text{n.s.})$\\
Huber & $-1.92\,({<}10^{-10})$ & $-0.20\,(2\times 10^{-3})$ & $-0.21\,(6\times 10^{-7})$ & $-0.23\,({<}10^{-10})$\\
Lasso path & $-2.20\,({<}10^{-10})$ & $-0.30\,({<}10^{-10})$ & $-0.91\,({<}10^{-10})$ & $-0.25\,({<}10^{-10})$\\
Portfolio & $-1.72\,({<}10^{-10})$ & $-0.30\,({<}10^{-10})$ & $-0.71\,({<}10^{-10})$ & $-0.19\,({<}10^{-10})$\\
SVM & $-1.58\,({<}10^{-10})$ & $-0.13\,({<}10^{-10})$ & $-0.13\,({<}10^{-10})$ & $-0.07\,({<}10^{-10})$\\
\bottomrule
\end{tabular}
\end{table*}

\subsection{Stochastic Convex Consensus}

\paragraph{Purpose and interpretation.}
This experiment is a controlled stress test of noisy adaptation signals, not
a new federated-learning benchmark.  Every cell contains five seeds and
$\rho_0\in\{.01,1,100\}$ ($n=15$).  Table~\ref{tab:supp-stochastic-complete}
lists every evaluated method: fixed ADMM, direct SRA/MpSRA, ACADMM
\cite{xu2017consensus}, and scalar/vector absolute OGD.  The two quantities
must be read together.  A tiny consensus residual obtained by sending
$\rho$ to its upper safeguard does not imply a small centralized objective
gap.

\begin{table*}[t]
\centering
\scriptsize
\setlength{\tabcolsep}{2.5pt}
\caption{Stochastic convex consensus.  Entries are
objective gap mean$\pm$SD $[\Delta_{\rm init}]$ and consensus residual
mean$\pm$SD after 500 iterations.}
\label{tab:supp-stochastic-complete}
\resizebox{\textwidth}{!}{%
\begin{tabular}{llcc}
\toprule
Gradient information & Method & Objective gap & Consensus residual\\
\midrule
\multirow{6}{*}{Full gradient}
& Fixed & $.0389\pm.0570\,[.117]$ & $.00108\pm.00159$\\
& SRA & $1.67{\times}10^{-8}\pm2.21{\times}10^{-9}\,[4.16{\times}10^{-9}]$
& $1.51{\times}10^{-5}\pm1.10{\times}10^{-5}$\\
& MpSRA & $1.59{\times}10^{-8}\pm1.75{\times}10^{-9}\,[3.08{\times}10^{-9}]$
& $2.45{\times}10^{-5}\pm5.66{\times}10^{-6}$\\
& ACADMM & $8.37{\times}10^{-8}\pm4.64{\times}10^{-8}\,[2.59{\times}10^{-8}]$
& $3.40{\times}10^{-5}\pm7.98{\times}10^{-6}$\\
& Scalar OGD & $2.23{\times}10^{-8}\pm6.09{\times}10^{-9}\,[1.26{\times}10^{-8}]$
& $2.09{\times}10^{-6}\pm2.78{\times}10^{-7}$\\
& Vector OGD & $2.21{\times}10^{-8}\pm6.44{\times}10^{-9}\,[1.34{\times}10^{-8}]$
& $2.07{\times}10^{-6}\pm2.93{\times}10^{-7}$\\
\midrule
\multirow{6}{*}{One minibatch}
& Fixed & $.0392\pm.0568\,[.116]$ & $.120\pm.117$\\
& SRA & $.170\pm.154\,[.337]$ & $3.94{\times}10^{-9}\pm1.13{\times}10^{-9}$\\
& MpSRA & $.165\pm.151\,[.328]$ & $3.98{\times}10^{-9}\pm1.24{\times}10^{-9}$\\
& ACADMM & $.234\pm.135\,[.311]$ & $.00535\pm.00993$\\
& Scalar OGD & $2.53{\times}10^{-4}\pm6.70{\times}10^{-5}\,[1.41{\times}10^{-4}]$
& $.0419\pm.00283$\\
& Vector OGD & $2.47{\times}10^{-4}\pm5.78{\times}10^{-5}\,[1.16{\times}10^{-4}]$
& $.0427\pm.00263$\\
\midrule
\multirow{6}{*}{Two minibatches}
& Fixed & $.0390\pm.0569\,[.117]$ & $.0819\pm.0802$\\
& SRA & $.0939\pm.0713\,[.156]$ & $2.64{\times}10^{-9}\pm1.97{\times}10^{-9}$\\
& MpSRA & $.0802\pm.0551\,[.121]$ & $2.12{\times}10^{-9}\pm2.70{\times}10^{-10}$\\
& ACADMM & $.207\pm.139\,[.304]$ & $8.53{\times}10^{-4}\pm1.88{\times}10^{-3}$\\
& Scalar OGD & $1.37{\times}10^{-4}\pm4.45{\times}10^{-5}\,[9.38{\times}10^{-5}]$
& $.0276\pm.000879$\\
& Vector OGD & $1.31{\times}10^{-4}\pm3.86{\times}10^{-5}\,[7.90{\times}10^{-5}]$
& $.0281\pm.000948$\\
\midrule
\multirow{6}{*}{Increasing to full}
& Fixed & $.0389\pm.0569\,[.117]$ & $.00280\pm.00412$\\
& SRA & $.00115\pm.000478\,[.00112]$ & $.00596\pm.00388$\\
& MpSRA & $.00130\pm.000355\,[.000824]$ & $.00614\pm.00211$\\
& ACADMM & $.234\pm.135\,[.311]$ & $2.88{\times}10^{-8}\pm3.45{\times}10^{-8}$\\
& Scalar OGD & $3.00{\times}10^{-5}\pm2.29{\times}10^{-5}\,[5.22{\times}10^{-5}]$
& $1.41{\times}10^{-5}\pm6.51{\times}10^{-6}$\\
& Vector OGD & $2.58{\times}10^{-5}\pm1.99{\times}10^{-5}\,[4.53{\times}10^{-5}]$
& $1.33{\times}10^{-5}\pm6.12{\times}10^{-6}$\\
\bottomrule
\end{tabular}}
\end{table*}

The clean arm shows that the construction does not intrinsically handicap
SRA, MpSRA, or ACADMM.  Under persistent minibatch noise, their very small
consensus residuals accompany much larger objective gaps; bounded OGD retains
objective progress but accepts finite stochastic mismatch.  Once the gradient
becomes exact in the increasing-batch arm, OGD also reduces consensus error to
approximately $10^{-5}$.  This supports a finite-budget
objective--feasibility mechanism, not an asymptotic stochastic convergence
claim.  In the one-minibatch arm, direct SRA and MpSRA each hit the upper
penalty safeguard in all 15 runs, whereas Scalar and Vector OGD hit it in none
of their 15 runs.  This mechanism statistic complements, rather than replaces,
the objective-gap and feasibility columns.

\subsection{Complete SISA Grid}

The canonical SISA grid uses three datasets, three label-skew partitions,
three seeds, and $\sigma_0\in\{100,1000,10000\}$ ($n=9$ per cell).  L1--L3
denote the number of labels assigned to each client.  The SISA row is the
base prescribed schedule \cite{zhou2026pisa}; Boyd and spectral AADMM are
the residual-balancing and curvature baselines
\cite{boyd2011distributed,xu2017adaptive}; SRA/MpSRA are the direct spectral
ratio baselines \cite{mccann2024robust,lozenski2026multiparameter}.  Scalar
OGD uses the main-text frozen $(\eta_0,G)=(.1,10)$ and Online SRA uses
$(.2,5)$.  All online rows are floor-free.

\begin{table*}[t]
\centering
\scriptsize
\setlength{\tabcolsep}{2.1pt}
\caption{Complete SISA final test accuracy,
mean$\pm$SD $[\Delta_{\rm init}]$ over $n=9$ runs.}
\label{tab:supp-sisa-complete}
\resizebox{\textwidth}{!}{%
\begin{tabular}{llccccccc}
\toprule
Dataset & Part. & SISA & Boyd & Spectral AADMM & Scalar OGD & SRA & MpSRA & Online SRA\\
\midrule
MNIST & L1 &
$.381\pm.412[.831]$&$.098\pm.004[.006]$&$.599\pm.362[.739]$&
$.719\pm.051[.038]$&$.942\pm.003[.003]$&$.944\pm.004[.003]$&$.943\pm.004[.004]$\\
& L2 &
$.403\pm.407[.841]$&$.100\pm.005[.007]$&$.614\pm.338[.691]$&
$.798\pm.042[.048]$&$.948\pm.008[.008]$&$.945\pm.045[.045]$&$.952\pm.004[.003]$\\
& L3 &
$.386\pm.435[.872]$&$.098\pm.006[.008]$&$.583\pm.363[.730]$&
$.860\pm.054[.029]$&$.946\pm.019[.008]$&$.968\pm.003[.001]$&$.942\pm.042[.043]$\\
\midrule
F-MNIST & L1 &
$.316\pm.294[.590]$&$.100\pm.000[.000]$&$.459\pm.245[.492]$&
$.553\pm.046[.096]$&$.689\pm.020[.016]$&$.705\pm.019[.002]$&$.710\pm.015[.010]$\\
& L2 &
$.267\pm.225[.407]$&$.102\pm.007[.007]$&$.434\pm.252[.502]$&
$.621\pm.068[.031]$&$.718\pm.022[.014]$&$.721\pm.013[.012]$&$.717\pm.025[.025]$\\
& L3 &
$.284\pm.269[.507]$&$.108\pm.016[.024]$&$.451\pm.264[.529]$&
$.609\pm.033[.032]$&$.681\pm.058[.044]$&$.736\pm.023[.025]$&$.733\pm.022[.031]$\\
\midrule
CIFAR-10 & L1 &
$.162\pm.092[.181]$&$.100\pm.000[.000]$&$.189\pm.087[.137]$&
$.158\pm.025[.031]$&$.298\pm.021[.002]$&$.302\pm.018[.008]$&$.281\pm.048[.012]$\\
& L2 &
$.161\pm.093[.184]$&$.100\pm.000[.000]$&$.160\pm.041[.075]$&
$.205\pm.031[.030]$&$.289\pm.055[.023]$&$.304\pm.049[.011]$&$.304\pm.019[.005]$\\
& L3 &
$.158\pm.096[.174]$&$.100\pm.000[.000]$&$.158\pm.045[.084]$&
$.258\pm.019[.003]$&$.299\pm.025[.014]$&$.330\pm.024[.041]$&$.334\pm.024[.005]$\\
\bottomrule
\end{tabular}}
\end{table*}

\begin{table}[!ht]
\centering
\small
\setlength{\tabcolsep}{4pt}
\caption{The two non-adaptive SISA arms disaggregated by initial penalty:
final-round accuracy, mean over nine runs per cell (three label partitions
$\times$ three seeds).  Direct SRA is shown on the same grid for comparison.}
\label{tab:supp-sisa-sigma0}
\begin{tabular}{lrrr}
\toprule
& MNIST & F-MNIST & CIFAR-10\\
\midrule
\multicolumn{4}{l}{\emph{Prescribed SISA schedule}}\\
$\sigma_0=10^2$ & $.098$ & $.152$ & $.100$\\
$\sigma_0=10^3$ (recommended) & $\mathbf{.946}$ & $\mathbf{.607}$ & $\mathbf{.280}$\\
$\sigma_0=10^4$ & $.126$ & $.108$ & $.101$\\
pooled (Table~\ref{tab:sisa-main}) & $.390$ & $.289$ & $.160$\\
\midrule
\multicolumn{4}{l}{\emph{Fixed $\sigma$ control}}\\
$\sigma_0=10^2$ & $.098$ & $.119$ & $.100$\\
$\sigma_0=10^3$ (recommended) & $\mathbf{.939}$ & $\mathbf{.643}$ & $\mathbf{.297}$\\
$\sigma_0=10^4$ & $.127$ & $.112$ & $.102$\\
pooled (Table~\ref{tab:sisa-main}) & $.388$ & $.291$ & $.166$\\
\midrule
\multicolumn{4}{l}{\emph{Direct SRA}}\\
$\sigma_0=10^2$ & $.945$ & $.708$ & $.293$\\
$\sigma_0=10^3$ & $.946$ & $.696$ & $.295$\\
$\sigma_0=10^4$ & $.945$ & $.685$ & $.298$\\
pooled (Table~\ref{tab:sisa-main}) & $.945$ & $.696$ & $.295$\\
\bottomrule
\end{tabular}
\end{table}

Table~\ref{tab:supp-sisa-sigma0} disaggregates both non-adaptive arms by
initial penalty.  The prescribed schedule reproduces the published SISA result
at the recommended $\sigma_0=10^3$ and falls to chance at both neighbouring
decades, so its large pooled dispersion is bimodality rather than noise; the
fixed-$\sigma$ control behaves the same way, which is why the two pooled rows
in Table~\ref{tab:sisa-main} are nearly indistinguishable even though they are
separate arms.  At the recommended setting direct SRA matches the prescribed
schedule on MNIST and exceeds it on the other two datasets, so the comparison
does not depend on either baseline being mistuned; unlike either baseline it
attains that accuracy from every initialization on the grid, which is the
property the pooled rows of Table~\ref{tab:sisa-main} summarize.  The prescribed schedule is
\texttt{sigma\_mode} unset in \path{paper-canonical-fl}; the fixed control is
\path{paper-canonical-fl-fixed-baseline}; 81 runs each, and their pooled means
reproduce the corresponding rows of Table~\ref{tab:sisa-main} to three
decimals.

The table supports three bounded claims.  First, the base SISA schedule and
spectral AADMM are sensitive to initialization in this implementation.
Second, direct SRA/MpSRA and Online SRA attain the strongest aggregate
accuracy, so SISA is not evidence that damping universally beats direct
spectral resets. Third, vectorization produces no clear, consistent SISA
advantage. Across the 81 matched cells, MpSRA exceeds SRA by only $1.6$
accuracy points on average, the paired difference ranges from $-12.8$ to
$+22.1$ points, and MpSRA wins 57 cells, loses 23, and ties one. Its
dataset-level mean gains are only $.7$, $2.4$, and $1.7$ points on MNIST,
F-MNIST, and CIFAR-10, respectively. SISA is therefore a loss-choice and
robustness study, not evidence that client-wise vector penalties materially
improve the method.

\subsection{Boyd Residual-Balancing Screen on SISA}
\label{app:sisa-boyd-screen}

Table~\ref{tab:sisa-main} reports Boyd residual balancing at its published
$(\mu,\tau_{RB})=(10,2)$, where final-round accuracy is at chance on all three
datasets.  Because a baseline sitting at chance invites the objection that it
was simply mistuned, we screened eight $(\mu,\tau_{RB})$ settings spanning
$\mu\in\{2,5,10,20\}$ and $\tau_{RB}\in\{1.5,2,5\}$ on a single seed at the
recommended $\sigma_0=10^{3}$, holding every other element of the protocol
fixed.  Table~\ref{tab:supp-sisa-boyd} gives the result.

\begin{table}[!ht]
\centering
\scriptsize
\caption{Boyd residual balancing on SISA: final-round test accuracy over a
seed-$0$ screen of eight $(\mu,\tau_{RB})$ settings at $\sigma_0=10^{3}$,
label-skewed partition; higher is better.  Where a setting was run more than
once the better repeat is shown, which favours the baseline.  The last row
reproduces direct SRA at the same $\sigma_0$ from
Table~\ref{tab:supp-sisa-sigma0}.}
\label{tab:supp-sisa-boyd}
\begin{tabular}{@{}lrrr@{}}
\toprule
$(\mu,\tau_{RB})$ & MNIST & F-MNIST & CIFAR-10\\
\midrule
$(2,1.5)$   & $.104$ & $.161$ & $.101$\\
$(2,2)$     & $.283$ & $.151$ & $.101$\\
$(5,1.5)$   & $.102$ & $.295$ & $.103$\\
$(5,2)$     & $\mathbf{.363}$ & $.227$ & $.101$\\
$(10,1.5)$  & $.098$ & $\mathbf{.358}$ & $\mathbf{.114}$\\
$(10,2)$ published & $.098$ & $.342$ & $.100$\\
$(10,5)$    & $.168$ & $.311$ & $.079$\\
$(20,2)$    & $.101$ & $.240$ & $.101$\\
\midrule
Direct SRA $(5,10)$ & $.946$ & $.696$ & $.295$\\
\bottomrule
\end{tabular}
\end{table}

No setting recovers the method.  The best cell reaches $.363$ on MNIST,
$.358$ on F-MNIST, and $.114$ on CIFAR-10, against $.946$, $.696$, and $.295$
for direct SRA at the same initialization; CIFAR-10 stays at chance
throughout.  The published setting is not an unlucky choice either --- it is
mid-range on F-MNIST and indistinguishable from the rest on MNIST and
CIFAR-10.  We therefore report Boyd at its published values in
Table~\ref{tab:sisa-main} rather than at a screened optimum, since screening
does not change the conclusion.  The screen is a seed-$0$ development sweep,
not replicated evidence, and we do not attach uncertainty to its cells; runs
are in \path{sisa-boyd-mu-tau-screen} ($33$ finished runs; one crashed run at
$(10,5)$ on F-MNIST is excluded).

\subsection{Complete ADMM-Q Grids}

The primary robustness grids quantize Qwen3-1.7B-Base to W3 and W4 and
evaluate WikiText-2 and C4-new perplexity
\cite{merity2017pointer,raffel2020c4}.  Each entry in
Tables~\ref{tab:supp-admmq-w3-complete} and
\ref{tab:supp-admmq-w4-complete} is the mean$\pm$sample SD over three seeds.
The final column is the max--min span of the four reported seed means.
Scalar OGD uses $(.1,10)$; Online SRA uses $(.2,5)$.  Boyd residual
balancing uses $(\mu,\tau_{RB})=(10,2)$, spectral AADMM uses update period two
and correlation threshold $.2$, direct SRA uses $(T,\tau_{SRA})=(5,10)$, and
normalized OSQP uses update period 25 and acceptance tolerance five.

The first row of each table is the constant-penalty control: every other arm
adapts $\rho$, so without it the tables cannot distinguish ``adaptation helps''
from ``absolute-target OGD happens to settle near a good fixed penalty.''  It
is obtained from the schedule path with $\gamma=1$, and every penalty trace
was checked to contain exactly one distinct value before its perplexity was
read.  The control is informative in both directions.  At its own best
initialization $\rho_0=1$ a constant penalty is competitive and on W3 C4-new
it is marginally the best entry in the table ($36.108$ against $36.186$ for
Scalar OGD), which is the expected consequence of comparing an adapted rule
against a well-chosen constant.  Away from that cell it degrades by up to
$139$ perplexity, giving swings of $39.6$ and $103.0$ at W3 against $1.3$ and
$2.3$ for Scalar OGD.  The claim the grids support is therefore that
adaptation removes the dependence on $\rho_0$, not that it beats a correctly
tuned constant at the tuned point.

\begin{table*}[t]
\centering
\scriptsize
\setlength{\tabcolsep}{3.0pt}
\caption{Qwen3-1.7B W3 perplexity across the matched initialization grid.
Each cell is mean$\pm$sample SD over three seeds; lower is better.}
\label{tab:supp-admmq-w3-complete}
\begin{tabular}{llccccc}
\toprule
Method & Corpus & $\rho_0=.01$ & $\rho_0=.1$ & $\rho_0=1$ & $\rho_0=10$ & Swing\\
\midrule
Fixed $\rho$ & WikiText-2 & $56.647\pm3.659$&$39.491\pm2.140$&$17.088\pm.080$&$29.524\pm.292$&$39.559$\\
& C4-new & $139.122\pm5.383$&$92.442\pm7.119$&$36.108\pm.283$&$56.924\pm.555$&$103.013$\\
\midrule
Geometric & WikiText-2 & $16.735\pm.102$&$16.969\pm.113$&$19.836\pm.175$&$42.870\pm.979$&$26.135$\\
& C4-new & $\mathbf{37.963\pm1.038}$&$\mathbf{36.643\pm.056}$&$40.445\pm.563$&$77.681\pm1.971$&$41.038$\\
Boyd & WikiText-2 & $40.194\pm1.122$&$35.396\pm.748$&$17.349\pm.050$&$25.445\pm.412$&$22.845$\\
& C4-new & $103.248\pm6.690$&$79.798\pm1.401$&$36.403\pm.330$&$49.966\pm1.036$&$66.846$\\
Spectral AADMM & WikiText-2 & $67.262\pm4.451$&$59.220\pm4.159$&$20.442\pm.186$&$40.408\pm.825$&$46.819$\\
& C4-new & $173.103\pm23.518$&$146.332\pm6.997$&$42.061\pm1.194$&$74.592\pm.976$&$131.042$\\
SRA & WikiText-2 & $68.889\pm4.402$&$63.976\pm3.007$&$18.912\pm.056$&$45.408\pm.525$&$49.977$\\
& C4-new & $163.476\pm21.407$&$158.404\pm21.805$&$38.658\pm.634$&$81.346\pm1.380$&$124.819$\\
Normalized OSQP & WikiText-2 & $23.095\pm.233$&$19.075\pm.240$&$\mathbf{17.080\pm.067}$&$24.783\pm1.550$&$7.703$\\
& C4-new & $52.472\pm1.065$&$42.929\pm1.097$&$\mathbf{36.009\pm.389}$&$48.706\pm3.028$&$16.463$\\
Online SRA & WikiText-2 & $59.991\pm5.647$&$49.305\pm3.683$&$17.792\pm.048$&$43.316\pm2.239$&$42.198$\\
& C4-new & $142.619\pm17.025$&$127.630\pm8.404$&$37.008\pm.290$&$75.966\pm3.356$&$105.611$\\
Scalar OGD & WikiText-2 & $\mathbf{16.691\pm.114}$&$\mathbf{16.729\pm.022}$&$17.278\pm.064$&$\mathbf{18.025\pm.019}$&$\mathbf{1.334}$\\
& C4-new & $38.528\pm.290$&$36.856\pm.484$&$36.186\pm.369$&$\mathbf{37.767\pm.166}$&$\mathbf{2.343}$\\
\bottomrule
\end{tabular}
\end{table*}

\begin{table*}[t]
\centering
\scriptsize
\setlength{\tabcolsep}{3.0pt}
\caption{Qwen3-1.7B W4 perplexity across the matched initialization grid.
Each cell is mean$\pm$sample SD over three seeds; lower is better.}
\label{tab:supp-admmq-w4-complete}
\begin{tabular}{llccccc}
\toprule
Method & Corpus & $\rho_0=.01$ & $\rho_0=.1$ & $\rho_0=1$ & $\rho_0=10$ & Swing\\
\midrule
Fixed $\rho$ & WikiText-2 & $14.713\pm.134$&$13.321\pm.062$&$11.093\pm.001$&$12.461\pm.072$&$3.620$\\
& C4-new & $24.770\pm.096$&$22.011\pm.174$&$18.888\pm.038$&$20.872\pm.106$&$5.882$\\
\midrule
Geometric & WikiText-2 & $10.971\pm.028$&$11.150\pm.094$&$11.449\pm.024$&$13.093\pm.077$&$2.122$\\
& C4-new & $18.483\pm.052$&$18.942\pm.188$&$19.364\pm.021$&$21.525\pm.130$&$3.042$\\
Boyd & WikiText-2 & $13.194\pm.039$&$12.910\pm.224$&$11.126\pm.011$&$12.117\pm.072$&$2.068$\\
& C4-new & $21.673\pm.037$&$21.190\pm.050$&$18.932\pm.049$&$20.269\pm.153$&$2.741$\\
Spectral AADMM & WikiText-2 & $14.698\pm.465$&$14.418\pm.514$&$11.503\pm.006$&$13.061\pm.066$&$3.195$\\
& C4-new & $24.059\pm.778$&$24.014\pm.811$&$19.433\pm.071$&$21.557\pm.055$&$4.626$\\
SRA & WikiText-2 & $14.381\pm.140$&$14.103\pm.324$&$11.302\pm.022$&$13.105\pm.233$&$3.079$\\
& C4-new & $23.628\pm.444$&$23.506\pm.539$&$19.167\pm.018$&$21.593\pm.394$&$4.461$\\
Online SRA & WikiText-2 & $14.725\pm.188$&$13.890\pm.064$&$11.179\pm.014$&$13.164\pm.145$&$3.546$\\
& C4-new & $24.235\pm.323$&$22.874\pm.169$&$19.030\pm.038$&$21.601\pm.156$&$5.204$\\
Scalar OGD & WikiText-2 & $10.982\pm.044$&$11.002\pm.035$&$11.127\pm.010$&$11.206\pm.014$&$\mathbf{.223}$\\
& C4-new & $18.542\pm.081$&$18.675\pm.043$&$18.909\pm.008$&$19.123\pm.028$&$\mathbf{.581}$\\
Normalized OSQP & WikiText-2 & $12.026\pm.221$&$11.278\pm.129$&$11.128\pm.052$&$12.165\pm.098$&$1.037$\\
& C4-new & $19.897\pm.320$&$19.064\pm.200$&$18.954\pm.146$&$20.292\pm.246$&$1.338$\\
Channel MpSRA & WikiText-2 & $14.861\pm.232$&$14.463\pm.194$&$11.162\pm.025$&$13.023\pm.145$&$3.699$\\
& C4-new & $24.571\pm.347$&$23.859\pm.386$&$19.005\pm.037$&$21.752\pm.217$&$5.566$\\
\bottomrule
\end{tabular}
\end{table*}

Scalar OGD has the smallest initialization swing on both corpora and at both
precisions.  At W4, the geometric schedule has the best oracle-initialized
cell, so the supported claim is robust competitive performance without
selecting a favorable $\rho_0$, not universal perplexity dominance.  W3
separates the adaptation rules more sharply: Scalar OGD has the best WikiText-2
oracle value and the lowest worst-initialization perplexity on both corpora;
normalized OSQP has a slightly better C4-new oracle cell but a much larger
swing.  Direct SRA, spectral AADMM, and Online SRA all deteriorate strongly
at the small initializations, whereas the geometric schedule deteriorates
at the large one.  Online SRA is therefore a negative cross-loss transfer:
its relative-correction loss does not inherit the ADMM-Q robustness of the
absolute loss.  Channelwise MpSRA has a complete W4 grid but no matched W3
grid and is not imputed in Table~\ref{tab:supp-admmq-w3-complete}.

Table~\ref{tab:supp-admmq-scale-transfer} tests model scale and quantization
severity at the deliberately stressful $\rho_0=10$, and
Table~\ref{tab:supp-admmq-scale-spans} then gives the same models over the
full four-point initialization grid so that the span claim is stated at every
scale rather than only at $1.7$B.  Both protocols evaluated the original
geometric schedule, Boyd residual balancing, and Scalar OGD; the other W4
robustness baselines were not run for every model--bit cell and are not
imputed.

\begin{table*}[t]
\centering
\scriptsize
\setlength{\tabcolsep}{3.1pt}
\caption{ADMM-Q scale/bit transfer at $\rho_0=10$; perplexity
mean$\pm$SD over three seeds.}
\label{tab:supp-admmq-scale-transfer}
\begin{tabular}{llrrrrrr}
\toprule
Model & Bits &
\multicolumn{3}{c}{WikiText-2} & \multicolumn{3}{c}{C4-new}\\
\cmidrule(lr){3-5}\cmidrule(lr){6-8}
& & Geometric & Boyd & Scalar OGD & Geometric & Boyd & Scalar OGD\\
\midrule
Qwen3-1.7B & W4 & $13.09\pm.08$&$12.12\pm.07$&$\mathbf{11.21\pm.01}$&
$21.52\pm.13$&$20.27\pm.15$&$\mathbf{19.12\pm.03}$\\
& W3 & $42.87\pm.98$&$25.45\pm.41$&$\mathbf{18.03\pm.02}$&
$77.68\pm1.97$&$49.97\pm1.04$&$\mathbf{37.77\pm.17}$\\
Qwen3-4B & W4 & $9.57\pm.04$&$9.18\pm.06$&$\mathbf{8.67\pm.01}$&
$15.82\pm.05$&$15.41\pm.08$&$\mathbf{14.84\pm.01}$\\
& W3 & $33.44\pm.89$&$15.84\pm.10$&$\mathbf{12.95\pm.03}$&
$54.13\pm1.50$&$26.89\pm.07$&$\mathbf{23.46\pm.17}$\\
Qwen3-8B & W4 & $8.31\pm.01$&$7.94\pm.02$&$\mathbf{7.62\pm.00}$&
$14.07\pm.01$&$13.62\pm.03$&$\mathbf{13.23\pm.00}$\\
& W3 & $18.73\pm.23$&$12.61\pm.15$&$\mathbf{10.17\pm.02}$&
$27.38\pm.43$&$20.72\pm.16$&$\mathbf{18.48\pm.01}$\\
\bottomrule
\end{tabular}
\end{table*}

Table~\ref{tab:supp-admmq-reference} places the whole penalty-rule comparison
against the non-ADMM quantizers.  The published setting adds local search,
per-channel scaling, and diagonal preconditioning, and its C4 column may use a
different validation split from our \texttt{c4-new}, so these are reference
points establishing the scale of the quantizer gap rather than matched
ablations.  At W3, one fixed penalty rule with no per-cell tuning is below GPTQ
and AWQ in all six cells and within a few percent of the tuned ADMM-Q.  At W4
every method sits close to dense and the ordering is not informative; AWQ is the
best non-dense entry at $1.7$B.

\begin{table*}[t]
\centering
\scriptsize
\setlength{\tabcolsep}{3.5pt}
\caption{Non-ADMM reference points for the quantization workload.  The first
four numeric columns are as published by \citet{lucas2026admmq} (their Table~1)
for GPTQ \cite{frantar2022gptq}, AWQ \cite{lin2024awq}, and their own tuned
ADMM-Q; the last column is our absolute-target OGD at the single untuned
initialization $\rho_0=10$, i.e.\ the same cells as
Table~\ref{tab:supp-admmq-scale-transfer}, not a best-of-grid.  }
\label{tab:supp-admmq-reference}
\begin{tabular}{llrrrrr}
\toprule
& & \multicolumn{4}{c}{Published \citep{lucas2026admmq}} & Ours\\
\cmidrule(lr){3-6}\cmidrule(lr){7-7}
Model / corpus & Bits & Dense & GPTQ & AWQ & ADMM-Q & OGD $\rho_0{=}10$\\
\midrule
Qwen3-1.7B WikiText-2 & W3 & $9.40$ & $24.48$ & $34.55$ & $\mathbf{16.39}$ & $18.03$\\
\phantom{Qwen3-1.7B} C4 & W3 & $15.42$ & $50.55$ & $49.96$ & $37.96$ & $\mathbf{37.77}$\\
Qwen3-4B WikiText-2 & W3 & $7.90$ & $13.64$ & $21.30$ & $\mathbf{12.85}$ & $12.95$\\
\phantom{Qwen3-4B} C4 & W3 & $13.31$ & $24.84$ & $28.29$ & $24.49$ & $\mathbf{23.46}$\\
Qwen3-8B WikiText-2 & W3 & $7.00$ & $12.85$ & $17.28$ & $\mathbf{10.06}$ & $10.17$\\
\phantom{Qwen3-8B} C4 & W3 & $11.91$ & $21.27$ & $22.93$ & $\mathbf{18.25}$ & $18.48$\\
\midrule
Qwen3-1.7B WikiText-2 & W4 & $9.40$ & $12.40$ & $\mathbf{11.08}$ & $11.24$ & $11.21$\\
\phantom{Qwen3-1.7B} C4 & W4 & $15.42$ & $20.88$ & $\mathbf{17.53}$ & $18.94$ & $19.12$\\
Qwen3-4B WikiText-2 & W4 & $7.90$ & $8.58$ & $9.20$ & $\mathbf{8.55}$ & $8.67$\\
\phantom{Qwen3-4B} C4 & W4 & $13.31$ & $14.60$ & $14.87$ & $\mathbf{14.57}$ & $14.84$\\
Qwen3-8B WikiText-2 & W4 & $7.00$ & $7.82$ & $8.06$ & $\mathbf{7.56}$ & $7.62$\\
\phantom{Qwen3-8B} C4 & W4 & $11.91$ & $13.39$ & $13.14$ & $\mathbf{13.01}$ & $13.23$\\
\bottomrule
\end{tabular}
\end{table*}

\begin{table*}[t]
\centering
\scriptsize
\setlength{\tabcolsep}{3.5pt}
\caption{Initialization spans at $4$B and $8$B: best seed-averaged perplexity
/ max--min span over the full grid $\rho_0\in\{.01,.1,1,10\}$, three seeds per
cell, lower better on both.  }
\label{tab:supp-admmq-scale-spans}
\begin{tabular}{llrrrr}
\toprule
& & \multicolumn{2}{c}{WikiText-2} & \multicolumn{2}{c}{C4-new}\\
\cmidrule(lr){3-4}\cmidrule(lr){5-6}
Model & Method & W3 & W4 & W3 & W4\\
\midrule
Qwen3-4B & Geometric & $12.61/20.83$ & $8.50/1.07$ & $24.34/29.79$ & $14.53/1.29$\\
& Boyd & $\mathbf{12.35}/14.82$ & $8.54/1.29$ & $\mathbf{22.90}/27.56$ & $14.66/1.64$\\
& Scalar OGD & $12.36/\mathbf{0.59}$ & $\mathbf{8.49}/\mathbf{0.18}$ & $23.03/\mathbf{1.68}$ & $14.58/\mathbf{0.26}$\\
\midrule
Qwen3-8B & Geometric & $9.65/9.08$ & $7.50/0.81$ & $18.12/9.27$ & $\mathbf{12.97}/1.09$\\
& Boyd & $9.75/5.34$ & $7.53/0.71$ & $18.02/8.11$ & $13.08/0.81$\\
& Scalar OGD & $\mathbf{9.53}/\mathbf{0.63}$ & $\mathbf{7.49}/\mathbf{0.13}$ & $\mathbf{17.98}/\mathbf{0.49}$ & $12.98/\mathbf{0.25}$\\
\bottomrule
\end{tabular}
\end{table*}

Table~\ref{tab:supp-admmq-scale-transfer} reports these models at $\rho_0=10$
only; because the span is the paper's headline claim,
Table~\ref{tab:supp-admmq-scale-spans} shows it on the same four-point grid used
at $1.7$B.  The ordering at $1.7$B is reproduced at both larger scales and both
precisions: absolute-target OGD has the smallest span in all eight columns, by
one to two orders of magnitude at W3.  The best-cell entries are close across
methods, and at $4$B W3 Boyd's best cell is marginally ahead --- again a
tuned-point comparison rather than an untuned one.

\subsection{Adaptation Cost}
\label{app:wallclock}

Adapting the penalty costs one scalar update per iteration, but it also
changes how many iterations are needed, so the net effect on wall-clock is not
obvious a priori and we measure it.  The measurement uses the three separate
splitting problems formulated in
Section~\ref{app:wallclock-formulations}---consensus Lasso, graphical Lasso,
and total-variation denoising---chosen because their per-iteration costs
differ by more than an order of magnitude.  These are not the eight families
of Tables~\ref{tab:supp-static-complete} and~\ref{tab:supp-dynamic-complete},
and the two suites are never pooled.

Table~\ref{tab:supp-wallclock} reports both quantities per problem.  The
aggregate favours adaptation---absolute-target OGD reaches tolerance in
$45.7$ iterations and $61.2$\,ms on average against $65.9$ and $100.5$\,ms
for a fixed $\rho=1$---but that mean is not the result, and reporting it
alone would misstate what the experiment shows.  Essentially all of the
wall-clock margin comes from one family: on TV denoising OGD takes $162.9$\,ms
against $281.9$\,ms, while on consensus Lasso the two are level at
$11.6$\,ms and on graphical Lasso OGD is \emph{slower}, $9.0$\,ms against
$8.1$\,ms, because there the eigendecomposition dominates and the saved
iterations do not pay for the per-iteration update.  On iteration count OGD
leads on all three, but only decisively on TV denoising; spectral AADMM is
marginally ahead on the other two ($24.3$ against $24.7$, and $35.3$ against
$36.0$).

The defensible reading is therefore narrower than a mean suggests: penalty
adaptation repays its per-iteration overhead when the problem is badly enough
conditioned that a poor penalty costs many iterations, and it does not repay
it when iterations are already few or individually expensive.  TV denoising is
the first case and graphical Lasso the second.  We do not claim a general
wall-clock advantage.

\paragraph{Stopping rule.}  One caveat governs how these iteration counts
should be read.  The suite stops when
$\max\{\|\vr^{k}\|_2,\ \rho^{k}\|\vd^{k}\|_2\}<10^{-4}$, whose dual term
carries the running penalty.  That is the same dependence that led us to
abandon the log-residual path metric for the convex results
(Section~\ref{app:repro-metrics}), and it means a rule that drives $\rho$
downward can reach the tolerance partly by shrinking the criterion.  We
therefore re-ran the suite under a penalty-free stopping rule, the
proximal-gradient residual, which does not involve $\rho$.  The ordering is
preserved and the conclusion above is unchanged, but the margin narrows: mean
iterations become $50.4$ for OGD against $65.9$ for spectral AADMM, $68.8$ for
residual balancing, and $70.8$ for a fixed penalty, and under this rule
spectral AADMM leads OGD on both of the cheap families ($42.0$ against $45.7$
on graphical Lasso, $25.3$ against $27.0$ on consensus Lasso).  The
penalty-free numbers are the ones we rely on; the $\rho$-dependent column is
retained only because it is what the shipped result file records.

We state all of this for this timing suite only.  ADMM-Q and SISA run a fixed
iteration budget, so there the overhead is not amortized by early termination
and appears directly as the per-layer and per-round cost reported in
Section~\ref{app:repro-metrics}.

\begin{table}[!ht]
\centering
\small
\setlength{\tabcolsep}{4pt}
\caption{Adaptation cost per problem: mean iterations to tolerance and mean
wall-clock over three seeds, single CPU thread.  Lower is better.  ``Oracle''
is the per-instance best of the nine-point fixed grid and is not a runtime a
user can obtain without paying for the sweep.  Formulations and protocol are
in Section~\ref{app:wallclock-formulations}.}
\label{tab:supp-wallclock}
\begin{tabular}{@{}lrrrrr@{}}
\toprule
& Fixed $\rho{=}1$ & Resid.\ bal. & Spectral & Abs.\ OGD & Oracle\\
\midrule
\multicolumn{6}{@{}l}{\emph{iterations}}\\
Consensus Lasso   & 27.0 & 27.0 & \bfseries 24.3 & 24.7 & 27.0\\
Graphical Lasso   & 40.3 & 40.3 & \bfseries 35.3 & 36.0 & 40.3\\
TV denoising      & 130.3 & 125.0 & 131.7 & \bfseries 76.3 & 63.7\\
\addlinespace[3pt]
\multicolumn{6}{@{}l}{\emph{wall-clock (ms)}}\\
Consensus Lasso   & 11.6 & 11.9 & \bfseries 11.4 & 11.6 & 11.6\\
Graphical Lasso   & \bfseries 8.1 & 8.7 & 8.7 & 9.0 & 8.1\\
TV denoising      & 281.9 & 263.5 & 281.9 & \bfseries 162.9 & 135.8\\
\bottomrule
\end{tabular}
\end{table}

\paragraph{Numerical traceability.}
The exact-convex aggregates come from
\path{paper_figures/main_robustness/aggressiveness_rule_heldout_raw.csv}
and the baseline result files listed in
\path{controlled_convex_results.md}.  The SISA rows combine
\path{sisa_conventional_full_grid_raw.csv},
\path{sisa_sra_mpsra_full_grid_raw.csv}, and
\path{sisa_loss_hyperparam_fullgrid_raw.csv} under
\path{paper_figures/main_robustness} and
  \path{paper_figures/tuning_sensitivity}.  The ADMM-Q W4 values come from
\path{paper_figures/main_robustness/admmq_w4_initialization_robustness.csv}.
The W3 geometric and Scalar-OGD rows come from
\path{admmq/runs/w3_rho_robustness/logs}; corrected Boyd, spectral-AADMM,
and SRA rows come from the rerun directories listed in the artifact
manifest; normalized-OSQP and Online-SRA replication logs are listed there
as well.  Only files containing \texttt{\_w3\_} are admitted, and the
legacy heuristic/spectral files in the original W3 directory are excluded.
The stochastic-consensus rows come from the JSON artifacts under
\path{stochastic_convex_consensus_pilot} and
\path{stochastic_convex_consensus_noise_decay}.  These paths are included for
auditability and are not additional experimental claims.

\section{Vector-Penalty Experiments: Use Cases and Limits}
\label{app:vector-penalties}

The main paper separates two questions that are easily conflated:
\emph{whether the problem needs more than one penalty} and \emph{whether an
online rule can learn those penalties}.  The first experiment below isolates
representational capacity with an equal-budget scalar--grouped comparison.
The second evaluates the damped vector update itself on a structurally faithful
multiconstraint benchmark.  These are deliberately separate purposes: a
grouped parameterization can be necessary even when a particular online
adaptation rule fails to find the useful tuple, and a rule's success does not by
itself prove that vectorization was necessary.

\subsection{Known Block Heterogeneity}
\label{app:grouped-quadratic}

We solve the trust-region quadratic
\[
  \min_x \ \tfrac12\lVert Ax-b\rVert_2^2
  \qquad\text{s.t.}\qquad \lVert x\rVert_2\le 1
\]
with the split $x=y$.  Scalar ADMM uses $R=\rho I$; grouped ADMM uses
$R=\operatorname{diag}(\rho_1I,\rho_2I,\rho_3I)$ for three known and
consistently ordered feature groups.  The homogeneous, moderate, and extreme
regimes use group scales $(1,1,1)$, moderately separated scales, and
$(10^{-4},1,10^4)$, respectively.
This numerical family is a constructed representational diagnostic, not a
benchmark copied from a prior paper; the trust-region certificate is used so
that convergence can be scored independently of the ADMM penalty.

\paragraph{Penalty-update pseudocode and evaluation scope.}
For a completed split iteration, form
$r^{k+1}=x^{k+1}-y^{k+1}$,
$d^{k+1}=y^{k+1}-y^k$, and
$\Delta\lambda^{k+1}=R^kr^{k+1}$.  Scalar OGD and Online SRA aggregate their
respective numerators $\|r\|$ and $\|\Delta\lambda\|$ with denominator
$\|d\|$.  Vector OGD and Online MpSRA use the same quantities within the
three known groups and apply the coordinatewise Huber-OGD update of
Section~\ref{app:loss-derivations}.  The experiment below deliberately does
\emph{not} evaluate those adaptive updates: it first isolates whether the
problem has enough structural heterogeneity to justify more than one penalty,
using equally tuned scalar and grouped fixed penalties.  This prevents a
update failure from being mistaken for a failure of vector
parameterization itself.

The comparison uses disjoint calibration seeds $0$--$9$ and held-out seeds
$100$--$119$.  Scalar and grouped methods each receive exactly 17 candidate
configurations, selected by the same lexicographic criterion on the calibration
seeds and then frozen.  Convergence is measured at the feasible $y$ iterate by
the penalty-independent certificate
\[
 \frac{|f(y^k)-f(x^\star)|}{\max\{1,|f(x^\star)|\}}\le 10^{-6},
\]
where $x^\star$ is computed by an independent SVD trust-region solve.  The
iteration cap is 300.

\begin{table*}[t]
\centering
\scriptsize
\setlength{\tabcolsep}{2.6pt}
\caption{All held-out scalar/grouped arms. Each geometry/update pair
receives an equal 17-candidate calibration budget. ``Conv.'' is out of 20;
time is median solve time.  Initialization swing is not applicable because
calibration selects one frozen configuration before this test.}
\label{tab:supp-grouped-heldout}
\begin{tabular}{llrrr}
\toprule
Regime & Arm & Conv. & Mean iter. & Time (ms)\\
\midrule
Homogeneous & Fixed scalar  & $20/20$ & $15.35$ & $7.37$\\
            & Fixed grouped & $20/20$ & $15.35$ & $7.61$\\
            & Online scalar & $20/20$ & $12.35$ & $12.56$\\
            & Online grouped & $20/20$ & $12.30$ & $11.36$\\
\midrule
Moderate    & Fixed scalar  & $20/20$ & $43.75$ & $16.79$\\
            & Fixed grouped & $20/20$ & $36.30$ & $27.84$\\
            & Online scalar & $20/20$ & $58.30$ & $59.74$\\
            & Online grouped & $20/20$ & $33.75$ & $46.04$\\
\midrule
Extreme     & Fixed scalar  & $0/20$  & $300.00$ & $116.44$\\
            & Fixed grouped & $\mathbf{17/20}$ & $\mathbf{107.25}$ &
              $\mathbf{25.18}$\\
            & Online scalar & $0/20$ & $300.00$ & $235.21$\\
            & Online grouped & $0/20$ & $300.00$ & $260.06$\\
\bottomrule
\end{tabular}
\end{table*}

The homogeneous tie is a negative control: the protocol does not manufacture
an advantage when the extra coordinates are unnecessary.  Moderate
heterogeneity yields a 17\% iteration reduction, but the current weighted
projection is slower in wall time.  Under extreme heterogeneity, the frozen
grouped tuple converges on 85\% of unseen instances while the scalar penalty
converges on none, and its median solve time is $4.6\times$ lower.  This
establishes a use case for vector penalties when correct group structure is
known.  The two online arms fail in the extreme regime, making the distinction
explicit: extra representational capacity is useful, but the tested update
does not always discover the calibrated grouped tuple.  Grouped penalties also
do not help without block-scale separation.

\subsection{Damped Multiparameter Adaptation}
\label{app:scaled-mpsra}

We next use the scaled-constraint quadratic from the experimental design of
\citet{lozenski2026multiparameter},
\[
\begin{aligned}
\min_{x,z}\quad
 &\tfrac12x^\top Qx+q^\top x
  +\tfrac12z^\top Rz+r^\top z,\\
\mathrm{s.t.}\quad
 &j^m(a_j^\top x+b_j^\top z-c_j)=0,\qquad j=1,\ldots,J .
\end{aligned}
\]
We use $J=20$, 50 ADMM iterations, seven initial penalties, and ten held-out
seeds per mismatch level $m\in\{0,1,2\}$.  Because the source paper does not
report every dimension and seed, this is a structurally faithful reproduction,
not a claimed numerical replication.  Online MpSRA uses the frozen
$(\eta_0,G)=(.9,5)$ configuration selected before inspecting held-out seeds
$2$--$11$.

\paragraph{Application pseudocode.}
\begin{enumerate}
\item \textbf{[BASE ADMM]} Initialize $x^0,z^0,y^0=0$ and either one
      $u^0=\log\rho_0$ or $J$ values $u_j^0=\log\rho_0$.
\item \textbf{[BASE ADMM]} With $\rho_j^k=e^{u_j^k}$, solve
      \[
      \begin{aligned}
      &\left(Q+A^\top\operatorname{diag}(\rho^k)A\right)x^{k+1}\\
      &\qquad=-q-A^\top\!\left(y^k+
      \rho^k\odot(Bz^k-c)\right).
      \end{aligned}
      \]
\item \textbf{[BASE ADMM]} Solve
      \[
      \begin{aligned}
      &\left(R+B^\top\operatorname{diag}(\rho^k)B\right)z^{k+1}\\
      &\qquad=-r-B^\top\!\left(y^k+
      \rho^k\odot(Ax^{k+1}-c)\right).
      \end{aligned}
      \]
\item \textbf{[BASE ADMM]} Form the completed coordinatewise observations
      $r_j^{k+1}=(Ax^{k+1}+Bz^{k+1}-c)_j$,
      $d_j^{k+1}=(B(z^{k+1}-z^k))_j$, and
      $\Delta y_j^{k+1}=\rho_j^kr_j^{k+1}$; then update
      $y^{k+1}=y^k+\Delta y^{k+1}$.
\item \textbf{[PENALTY UPDATE]} Scalar OGD uses $(\|r\|,\|d\|)$; Vector OGD uses
      $(|r_j|,|d_j|)$; Online SRA uses
      $(\|\Delta y\|,\|d\|)$; Online MpSRA uses
      $(|\Delta y_j|,|d_j|)$.  Apply the corresponding projected Huber-OGD
      update.  Direct SRA/MpSRA use the same SRA numerators and denominators
      but reset every $T=5$ iterations with $\tau_{SRA}=10$ zero safeguards.
\end{enumerate}

Table~\ref{tab:supp-online-mpsra} compares the direct and online grouped rules
under this protocol.

\begin{table*}[t]
\centering
\scriptsize
\setlength{\tabcolsep}{2.5pt}
\caption{Relative solution error for direct MpSRA and Online MpSRA.  Each row
aggregates 70 matched held-out seed--initialization cells; lower is better.
The mean is reported as mean$\pm$SD $[\Delta_{\rm init}]$; ``wins'' counts
pairwise wins within the method pair.}
\label{tab:supp-online-mpsra}
\begin{tabular}{clrrrr}
\toprule
$m$ & Method & Median & Mean$\pm$SD $[\Delta_{\rm init}]$ & Worst & Wins\\
\midrule
0 & MpSRA        & $2.11{\times}10^{-4}$ & $8.10{\times}10^{-4}$
                   $\pm1.40{\times}10^{-3}\,[2.39{\times}10^{-3}]$
                   & $6.88{\times}10^{-3}$ & $4/70$\\
  & Online MpSRA & $\mathbf{6.86{\times}10^{-6}}$ & $\mathbf{2.28{\times}10^{-4}}$
                   $\pm6.66{\times}10^{-4}\,[1.43{\times}10^{-3}]$
                   & $\mathbf{3.67{\times}10^{-3}}$ & $\mathbf{66/70}$\\
\midrule
1 & MpSRA        & $2.63{\times}10^{-4}$ & $1.87{\times}10^{-3}$
                   $\pm3.90{\times}10^{-3}\,[6.50{\times}10^{-3}]$
                   & $1.85{\times}10^{-2}$ & $0/70$\\
  & Online MpSRA & $\mathbf{6.52{\times}10^{-6}}$ & $\mathbf{2.02{\times}10^{-4}}$
                   $\pm6.07{\times}10^{-4}\,[7.69{\times}10^{-4}]$
                   & $\mathbf{3.90{\times}10^{-3}}$ & $\mathbf{70/70}$\\
\midrule
2 & MpSRA        & $1.84{\times}10^{-3}$ & $\mathbf{7.01{\times}10^{-3}}$
                   $\pm1.41{\times}10^{-2}\,[1.94{\times}10^{-2}]$
                   & $\mathbf{1.00{\times}10^{-1}}$ & $11/70$\\
  & Online MpSRA & $\mathbf{1.17{\times}10^{-4}}$ & $1.60{\times}10^{-2}$
                   $\pm7.17{\times}10^{-2}\,[6.99{\times}10^{-2}]$
                   & $5.68{\times}10^{-1}$ & $\mathbf{59/70}$\\
\bottomrule
\end{tabular}
\end{table*}

Online damping improves the median at every mismatch level and wins most
matched cells.  It does not uniformly dominate: at $m=2$, its mean and worst
case are worse than direct MpSRA.  Together with
Table~\ref{tab:supp-grouped-heldout}, the defensible conclusion is therefore:
vector penalties are useful when their granularity matches real constraint
heterogeneity, and damping can improve their finite-budget adaptation, but
neither advantage is universal.  ADMM-Q and homogeneous-consensus experiments
serve as complementary neutral cases in which vectorization provides no clear
gain.

\subsection{SISA: Mixed Evidence for Vectorization}
\label{app:sisa-vector-neutral}

Table~\ref{tab:supp-sisa-sra-mpsra} reports the complete matched SRA--MpSRA
grid: three datasets, three non-IID label partitions, three penalty
initializations, and three seeds.  MpSRA wins 57 of the 81 individual matched
cells, SRA wins 23, and one ties.  Its paired mean improvement is 1.6 accuracy
points, but the cell-level difference ranges from $-12.8$ to $+22.1$ points.
Thus SISA exhibits occasional vector gains, but neither the average
improvement nor the paired outcomes provide clear evidence that MpSRA is
materially better than SRA. Client-wise vectorization is therefore not a
useful empirical contribution of the SISA study.

\begin{table}[!ht]
\centering
\small
\setlength{\tabcolsep}{3.5pt}
\caption{SRA versus MpSRA test accuracy over three seeds and three
initializations per cell ($n=9$; mean$\pm$ sample SD).  L1--L3 denote the
number of labels per client.}
\label{tab:supp-sisa-sra-mpsra}
\begin{tabular}{llrr}
\toprule
Dataset & Partition & SRA & MpSRA\\
\midrule
CIFAR-10 & L1 & $.298\pm.021$ & $.302\pm.018$\\
         & L2 & $.289\pm.055$ & $.304\pm.049$\\
         & L3 & $.299\pm.025$ & $.330\pm.024$\\
F-MNIST  & L1 & $.689\pm.020$ & $.705\pm.019$\\
         & L2 & $.718\pm.022$ & $.721\pm.013$\\
         & L3 & $.681\pm.058$ & $.736\pm.023$\\
MNIST    & L1 & $.942\pm.003$ & $.944\pm.004$\\
         & L2 & $.948\pm.008$ & $.945\pm.045$\\
         & L3 & $.946\pm.019$ & $.968\pm.003$\\
\bottomrule
\end{tabular}
\end{table}

The loss-family comparison is similarly nuanced.  The main anchor comparison
is the three-seed grid in Table~\ref{tab:supp-sisa-complete}.  The completed
sensitivity audit additionally pairs the lower-gain Scalar OGD
$(\eta_0,G)=(.01,10)$ with Online SRA $(.2,5)$ over the same $81$ matched
cells.  Using mean accuracy over the last ten rounds, Online SRA wins
$63/81$ cells, Scalar OGD wins $18/81$, and Online SRA has the higher mean in
all nine dataset--partition groups.  Table~\ref{tab:supp-sisa-abs-wins}
retains the four seed-0, middle-initialization examples that motivated the
larger replication.  The sensitivity response is not substituted for the
independently frozen main anchor; it shows that the stronger aggregate SISA
loss is not pointwise dominant.

\begin{table}[!ht]
\centering
\small
\setlength{\tabcolsep}{4pt}
\caption{The four SISA sensitivity cells in which Scalar OGD $(.01,10)$
exceeds Online SRA $(.2,5)$
($\sigma_0=1000$, seed 0; test accuracy).}
\label{tab:supp-sisa-abs-wins}
\begin{tabular}{llrr}
\toprule
Dataset & Partition & Online SRA & Scalar OGD\\
\midrule
CIFAR-10 & L2 & $.2883$ & $\mathbf{.3293}$\\
CIFAR-10 & L3 & $.3096$ & $\mathbf{.3330}$\\
F-MNIST  & L1 & $.7085$ & $\mathbf{.7174}$\\
MNIST    & L1 & $.9392$ & $\mathbf{.9489}$\\
\bottomrule
\end{tabular}
\end{table}

\section{Sensitivity, Scale Transfer, and Response Selection}
\label{app:aggressiveness}

The online update can be reparameterized by the response amplitude
\[
A_k=\eta_kG,
\qquad
\eta_k=\frac{\eta_0}{\sqrt{k+1}} .
\]
When $|u^k-a_k|\le G$, it is the relaxation
\[
u^{k+1}=(1-\eta_k)u^k+\eta_k a_k.
\]
When clipping is active, $|u^{k+1}-u^k|\le A_k$.  Hence
$A_0=\eta_0G$ is the maximum initial motion in log-penalty space,
$e^{A_0}$ is the maximum initial multiplicative change in $\rho$, and
\[
\sum_{k<K}|u^{k+1}-u^k|
\le
A_0\sum_{k<K}(k+1)^{-1/2}
\le 2A_0\sqrt K .
\]
The two numerical parameters therefore encode a smoothing fraction and a
log-space trust radius, rather than two unrelated degrees of freedom.

\subsection{Matched Clipping Ablation in ADMM-Q}
\label{app:admmq-clipping-ablation}

Clipping is both the bounded-gradient mechanism used by the theory and the
exact subgradient of the Huberized online loss.  We therefore compare it
against the unmodified quadratic-loss gradient rather than treating $G$ only
as an implementation constant.  The matched ablation quantizes
Qwen3-1.7B-Base to W3 at seed 0, uses 300 ADMM-Q iterations, and crosses
$\rho_0\in\{.01,.1,1,10\}$ with $G\in\{1,5,10,\text{unclipped}\}$ at
$\eta_0\in\{.05,.2\}$.  Table~\ref{tab:admmq-clipping-ablation} reports the
mean and max--min swing over the four initial penalties; lower perplexity and
smaller swing are better.

\begin{table}[!ht]
\centering
\scriptsize
\setlength{\tabcolsep}{2.6pt}
\caption{Matched Scalar-OGD clipping ablation for ADMM-Q W3.  ``None'' uses
the raw quadratic-loss gradient.}
\label{tab:admmq-clipping-ablation}
\begin{tabular}{ccrrrr}
\toprule
$\eta_0$ & $G$ &
\multicolumn{2}{c}{WikiText-2} & \multicolumn{2}{c}{C4-new}\\
\cmidrule(lr){3-4}\cmidrule(lr){5-6}
& & Mean & Swing & Mean & Swing\\
\midrule
.05 & 1    & 24.678 & 25.799 & 56.570 & 69.211\\
.05 & 5    & 18.923 &  5.046 & 41.820 & 15.552\\
.05 & 10   & 18.708 &  4.192 & 40.813 & 11.779\\
.05 & None & 18.699 &  4.192 & 40.955 & 11.209\\
\midrule
.20 & 1    & 17.008 & .891 & 37.031 & 1.664\\
.20 & 5    & 17.068 & .901 & 36.900 & 2.147\\
.20 & 10   & 17.060 & .901 & 36.878 & 2.168\\
.20 & None & 17.060 & .901 & 36.878 & 2.168\\
\bottomrule
\end{tabular}
\end{table}

The ablation shows a threshold effect rather than continuous sensitivity to
$G$. At $\eta_0=.05$, $G=1$ over-damps the update and is substantially
worse, while $G=5$, $G=10$, and the unclipped update are close.  At
$\eta_0=.2$, all four choices are nearly indistinguishable.  Thus the tested
$G=10$ default acts as a safety cap once the gradient is large, not as a
finely optimized source of the ADMM-Q gain.  The relevant response budget is
the product $\eta_kG$ when the clip is active; the unclipped coincidence does
not remove the bounded-gradient assumption required by the regret bounds.
The aggregate used in this table is recorded in
\path{paper_figures/tuning_sensitivity/admmq_scalar_ogd_clipping_ablation.csv}.

\subsection{Replicated Application-Level Response Neighborhoods}
\label{app:replicated-response-neighborhoods}

The broad development sweeps contain many seed-0 configurations.  To
distinguish a reproducible response region from a favorable single-seed
cell, we additionally replicate discrete neighborhoods around the
application configurations.  This is a local sensitivity audit, not a
claim that the displayed points form a continuous confidence region or
that either online method is tuning-free.

\paragraph{SISA.}
Each configuration in Table~\ref{tab:sisa-response-neighborhood} contains
all $3$ datasets, $3$ label partitions, $3$ initial penalties, and $3$
seeds, for $81$ runs.  ``Tail mean'' and ``tail max'' first summarize the
last ten communication rounds and then average all runs.  For each of the
$27$ dataset--partition--seed triples, ``worst init.'' is the minimum tail
maximum over the three $\sigma_0$ values and ``init.\ swing'' is the
corresponding max--min difference; the table averages these quantities
over the $27$ triples.

\begin{table*}[t]
\centering
\scriptsize
\setlength{\tabcolsep}{4.2pt}
\caption{Replicated SISA response neighborhood.  Higher accuracy and lower
initialization swing are better.}
\label{tab:sisa-response-neighborhood}
\begin{tabular}{lrrrrrrr}
\toprule
Loss & $\eta_0$ & $G$ & Runs & Tail mean & Tail max &
Mean worst init. & Mean init.\ swing\\
\midrule
Scalar OGD & $.01$ & $5$  & $81$ & $.610$ & $.624$ & $.567$ & $.104$\\
Scalar OGD & $.01$ & $10$ & $81$ & $.631$ & $.645$ & $.619$ & $.051$\\
Scalar OGD & $.10$ & $5$  & $81$ & $.536$ & $.557$ & $.531$ & $.053$\\
Scalar OGD & $.10$ & $10$ & $81$ & $.528$ & $.547$ & $.527$ & $.038$\\
\midrule
Online SRA & $.10$ & $5$ & $81$ & $.653$ & $.661$ & $.647$ & $.025$\\
Online SRA & $.20$ & $5$ & $81$ & $.656$ & $.664$ & $.656$ & $.015$\\
\bottomrule
\end{tabular}
\end{table*}

Scalar OGD does not have a flat response neighborhood in SISA: reducing
$\eta_0$ from $.1$ to $.01$ at $G=10$ improves mean tail accuracy by
$.103$ and wins $75/81$ matched cells.  At fixed $\eta_0$, changing $G$
has a smaller effect.  Online SRA is locally insensitive to its gain:
changing $\eta_0$ from $.1$ to $.2$ changes mean tail accuracy by only
$.003$, while the selected $.2$ setting has the smaller mean
initialization swing.  The separately available Online-SRA
$(.1,10)$ arm contains only $11$ screening cells and is therefore not
presented as a replicated row.

\paragraph{ADMM-Q.}
Table~\ref{tab:admmq-response-neighborhood} reports Qwen3-1.7B-Base W4.
Every row contains the four initial penalties and three seeds ($12$ runs).
The mean is over all runs; the swing is max--min over the four
seed-averaged initial-penalty means, so it does not conflate initialization
sensitivity with seed variation.

\begin{table*}[t]
\centering
\scriptsize
\setlength{\tabcolsep}{4.2pt}
\caption{Replicated ADMM-Q W4 response neighborhood.  Lower perplexity and
lower initialization swing are better.}
\label{tab:admmq-response-neighborhood}
\begin{tabular}{lrrrrrrr}
\toprule
Loss & $\eta_0$ & $G$ & Runs &
\multicolumn{2}{c}{WikiText-2} & \multicolumn{2}{c}{C4-new}\\
\cmidrule(lr){5-6}\cmidrule(lr){7-8}
& & & & Mean & Swing & Mean & Swing\\
\midrule
Scalar OGD & $.10$ & $5$  & $12$ & $11.085$ & $.204$ & $18.816$ & $.565$\\
Scalar OGD & $.10$ & $10$ & $12$ & $11.079$ & $.223$ & $18.812$ & $.581$\\
Scalar OGD & $.20$ & $5$  & $12$ & $11.091$ & $.130$ & $18.851$ & $.339$\\
\midrule
Online SRA & $.05$ & $5$ & $12$ & $13.041$ & $3.480$ & $21.820$ & $5.652$\\
Online SRA & $.10$ & $5$ & $12$ & $13.223$ & $3.757$ & $22.016$ & $5.869$\\
Online SRA & $.20$ & $5$ & $12$ & $13.239$ & $3.546$ & $21.935$ & $5.204$\\
\bottomrule
\end{tabular}
\end{table*}

Scalar OGD has a broad W4 plateau: the three means differ by at most
$.012$ on WikiText-2 and $.038$ on C4-new, and every setting retains a
small initialization swing.  Online SRA is also relatively insensitive
to the displayed gain changes, but all three settings remain much less
accurate and much more initialization-sensitive.  Thus response tuning
does not explain the loss-family reversal between SISA and ADMM-Q.  The
evidence instead supports an application--loss interaction: the relative
correction is effective in SISA, whereas the absolute target is robust in
the discrete quantization trajectory.  The Online-SRA rows vary
$\eta_0$ at fixed $G=5$ and should be interpreted as a replicated
one-dimensional neighborhood, not a full factorial $\eta_0$--$G$ grid.

The exact aggregates are generated by
\path{build_replicated_neighborhood_summary.py} and stored in
\path{paper_figures/tuning_sensitivity/sisa_replicated_neighborhood_summary.csv}
and
\path{paper_figures/tuning_sensitivity/admmq_w4_replicated_neighborhood_summary.csv}.

\subsection{Scale Equivariance Is a Loss Property}

Dimensionless response parameters do not by themselves make every online
loss invariant to problem units.  Consider the equivalent transformation
\[
\begin{aligned}
\min_{\vx,\vy}\quad &\varkappa\bigl(f(\vx)+g(\vy)\bigr)\\
\text{s.t.}\quad &\theta(\mA\vx+\mB\vy-\vc)=0,
\qquad \varkappa,\theta>0 .
\end{aligned}
\]
It preserves the primal ADMM trajectory under
\[
\begin{aligned}
\widetilde{\vlambda}&=\frac{\varkappa}{\theta}\vlambda,&
\widetilde\rho&=\frac{\varkappa}{\theta^2}\rho,\\
\widetilde u&=u+\delta,&
\delta&=\log\varkappa-2\log\theta .
\end{aligned}
\]
A frozen loss is scale equivariant if
\[
\widetilde\ell_k(u+\delta;\widetilde\xi_k)
=\ell_k(u;\xi_k).
\]
With the translated projection interval and initialization, this identity
implies $\widetilde u^k=u^k+\delta$ under exactly the same $\eta_k$ and $G$:
subgradients are unchanged by the translation and
$\Pi_{\mathcal U+\delta}(v+\delta)=\Pi_{\mathcal U}(v)+\delta$.

Ignoring the numerical zero floor,
$\Delta\widetilde{\lambda}=(\varkappa/\theta)\Delta\lambda$ and
$\widetilde d=\theta d$, so the Online-SRA target obeys
\[
\widetilde a_k^{\rm SRA}
=a_k^{\rm SRA}+\delta .
\]
Online SRA is therefore equivariant.  For the absolute target, both $r$ and
$d$ acquire the same factor $\theta$, so
$\widetilde a_k^{\rm abs}=a_k^{\rm abs}$; it remains admissible but is
scale anchored.  If every rescaled problem instead starts from one common
unshifted $u^0$, the response must remove the unknown offset.  A necessary
finite-horizon design check is therefore
\[
2A_0\sqrt K\gtrsim |\delta|,
\]
up to the initial distance from the useful effective-penalty range.

\paragraph{Prospective rescaling audit.}
We tested this distinction on smooth, Lasso, and box-QP instances after
replacing $\vx-\vy=0$ by
$\theta(\vx-\vy)=0$ for
$\theta\in\{10^{-3},10^{-2},\ldots,10^3\}$.  Validation seeds are
$300$--$304$ and held-out seeds are $305$--$309$.  Fixed penalties span
$10^{-6}$ through $10^6$; both online losses use the calibrated
$(\eta_0,G)=(.5,16)$ of Table~\ref{tab:convex-main}.
Table~\ref{tab:scale-audit} reports held-out cells aggregated over test seeds.

A common $\rho_0$ across scales confounds two things, however.  Under
$\theta(\vx-\vy)=\mathbf 0$ the correct penalty moves as $\rho/\theta^2$, so at
$\theta=10^{\pm3}$ it sits twelve decades from a common start, and an anchored rule
would fail merely from having to travel.  We therefore run the audit twice.
The second design gives every method the \emph{equivalent} initialization
$\rho_0=1/\theta^2$, so each rescaled instance begins exactly at the penalty that is
correct for it and no travel is required at all.  Both designs appear in
Table~\ref{tab:scale-audit}; the comparison, not either column alone, is the
evidence.

\begin{table}[!ht]
\centering
\scriptsize
\setlength{\tabcolsep}{3pt}
\caption{Equivalent-rescaling audit under two initializations. ``Conv.'' is the
number of the 21 family--scale cells reaching final merit $10^{-8}$; the factor
is the median path length relative to a separately retuned fixed-penalty
oracle.  The right block starts every instance at the penalty that is already
correct for its scale.}
\label{tab:scale-audit}
\begin{tabular}{lrrrr}
\toprule
& \multicolumn{2}{c}{Common $\rho_0=1$} & \multicolumn{2}{c}{Equivalent $\rho_0=1/\theta^2$}\\
\cmidrule(lr){2-3}\cmidrule(lr){4-5}
Method & Conv. & Factor & Conv. & Factor\\
\midrule
Fixed $\rho$ chosen at $\theta=1$ & $3/21$ & $4.28{\times}10^9$ & $3/21$ & $4.28{\times}10^9$\\
Absolute OGD & $6/21$ & $1.79{\times}10^8$ & $6/21$ & $3.71{\times}10^8$\\
Direct SRA & $\mathbf{21/21}$ & $\mathbf{3.66}$ & $\mathbf{21/21}$ & $4.42$\\
Normalized OSQP & $17/21$ & $52.26$ & $20/21$ & $\mathbf{1.00}$\\
Online SRA & $\mathbf{21/21}$ & $6.37$ & $\mathbf{21/21}$ & $5.16$\\
\bottomrule
\end{tabular}
\end{table}

The fixed-$\rho$ optima move with fitted log--log slopes $-2.000$, $-2.000$,
and $-1.786$ for smooth, Lasso, and box QPs, closely following the predicted
inverse-square law.  The load-bearing observation is the absolute-OGD row:
handed the correct penalty at iteration zero, it still converges on only
$6$ of $21$ cells, and its median path factor is if anything worse than when it
had to travel.  Its target $\log\|\vr\|-\log\|\vd\|$ is scale-\emph{invariant}
--- both residuals acquire the same factor $\theta$ --- so the rule is not slow to
arrive at the right penalty; it is actively pulled away from it.  That is a
property of the loss, not of the initialization, which is what the second
design isolates.  Online SRA is unaffected because its target translates with
the problem.

The result therefore supports zero-shot scale transfer and failure avoidance
for the equivariant losses as a class, and identifies scale anchoring as the
mechanism of the anchored loss's failure here.  It does not favour our
equivariant loss over the published one: direct SRA converges on all $21$
cells under both designs and is closer to the oracle than Online SRA
($3.66$ against $6.37$ with a common start).  Nor does it show oracle speed,
since with a correct start normalized OSQP is essentially oracle ($1.00$).
The distinction this experiment draws is between anchored and relative
targets, not between the direct and online members of the relative family.

\subsection{One Default for Reliable Exact Residuals}
\label{app:one-default}

The response calibration is run on the penalty-free measure, so the default it
recommends is selected by the same score that Table~\ref{tab:convex-main}
reports.  The protocol is unchanged from the original calibration --- the same
$23$ scenarios, the same $30$-point $(\eta_0,A_0)$ grid, the same disjoint
calibration/held-out seed split, and the same gap and selection definitions
--- and only the score differs.  A scenario's gap is its score minus the best
score attainable on that scenario anywhere in the grid, so a gap of zero means
the single frozen response was oracle for that scenario
(Table~\ref{tab:common-reliable}).

\begin{table}[!ht]
\centering
\small
\setlength{\tabcolsep}{3pt}
\caption{Response calibration on the penalty-free measure over the $23$
held-out convex scenarios.  Both losses select $(\eta_0,G)=(.5,16)$, the
configuration used throughout the paper.  The earlier $(.9,5)$ pair, selected
under the log-residual trajectory score, is shown for comparison and is worse
for absolute-target OGD on this measure.}
\label{tab:common-reliable}
\begin{tabular}{llrrr}
\toprule
Response & Loss & gap $\le.10$ & gap $\le.30$ & Median gap\\
\midrule
$(.5,16)$ & Scalar OGD & $16/23$ & $\mathbf{22/23}$ & $\mathbf{.029}$\\
$(.5,16)$ & Online SRA & $\mathbf{16/23}$ & $\mathbf{20/23}$ & $.050$\\
\midrule
$(.9,5)$ & Scalar OGD & $13/23$ & $20/23$ & $.066$\\
$(.9,5)$ & Online SRA & $15/23$ & $19/23$ & $\mathbf{.034}$\\
\bottomrule
\end{tabular}
\end{table}

One frozen response therefore transfers across three static families, five
dynamic families, both losses, all held-out seeds, and all initial penalties,
landing within $.30$ of the per-scenario oracle on $22$ of $23$ scenarios for
absolute-target OGD.  The comparison also shows why the measure matters for
more than bookkeeping: the aggressive $(.9,5)$ pair that the trajectory score
preferred is a materially worse default for absolute-target OGD once runs are
scored by objective suboptimality and constraint violation instead of by
residual decay, and we therefore report and recommend $(.5,16)$ throughout.
This is an exact-convex-suite result, not a proposed default for the inexact
or nonconvex applications, which keep the conservative loss-specific pairs
below.

\subsection{Baselines at Their Published Defaults}
\label{app:published-defaults}

Table~\ref{tab:convex-main} evaluates direct SRA and normalized OSQP at
hyperparameters chosen on the same calibration seeds and selection criterion we
use for our own response, rather than at the values their papers recommend.
This subsection reports what those baselines do at their published defaults, so
that the tuning we granted them is visible.

For direct SRA the two coincide.  Sweeping the reset period
$T\in\{1,2,5,10,25\}$ on the calibration seeds selects $T=5$, which is the
published value \cite{mccann2024robust}; it is also the best of the five on the
held-out split, with mean worst-initialization merit $-4.233$ against $-3.897$
at $T=2$ and $-2.973$ at $T=25$.  Direct SRA therefore gains nothing from our
calibration, and Table~\ref{tab:convex-main} reports it at its published
setting.

Normalized OSQP is the case where the two differ.  Its published update period
is $25$ \cite{stellato2020osqp}; calibration selects $5$.  Across the $23$
held-out scenarios the published period is worse on \emph{all} $23$, by a mean
of $.906$ in log-merit and by as much as $3.081$ on the Lasso family, moving
its mean worst-initialization merit from $-3.729$ at the selected period to
$-2.822$ at the published one.  Reporting OSQP at its published default would
therefore widen every margin in Table~\ref{tab:convex-main} in our favour, and
the numbers in the main text are the conservative choice.  The acceptance
tolerance was swept jointly over $\{2,5,10\}$ and the published value $5$ was
selected, so only the period differs.

\subsection{Loss Semantics and Transferable Conservative Defaults}

The two targets give different response dynamics.  Write
\[
b_k=\log\frac{\|r^{k+1}\|}{\|d^{k+1}\|},
\qquad
\eta_k=\frac{\eta_0}{\sqrt{k+1}}.
\]
Ignoring clipping and projection for this comparison, the absolute target
$a_k^{\rm abs}=b_k$ and the SRA target $a_k^{\rm SRA}=u^k+b_k$ give
\[
\begin{aligned}
u_{\rm abs}^{k+1}
  &=(1-\eta_k)u^k+\eta_k b_k,\\
u_{\rm SRA}^{k+1}
  &=u^k+\eta_k b_k.
\end{aligned}
\]
Thus $\eta_0$ is a relaxation fraction toward an absolute scale in the first
line, but a gain on a relative multiplicative correction in the second.  The
clip restores a common interpretation:
\[
|u^{k+1}-u^k|\le A_k,
\qquad
A_k=\frac{\eta_0G}{\sqrt{k+1}}.
\]

This distinction explains the two loss-specific conservative defaults.
Absolute OGD with $(\eta_0,G)=(.1,10)$ is reused unchanged in the controlled
stochastic convex-consensus experiment and in ADMM-Q.  These settings share a
failure mode: a direct residual-ratio reset can overreact to persistent
inexactness or a discrete projection, whereas the absolute target plus a
bounded relaxation preserves finite-budget objective progress.  Online SRA
with $(.2,5)$ is selected on the SISA MNIST one-label, seed-0 pilot and then
reused across the remaining SISA datasets, partitions, initializations, and
seeds.  In this constraint- and consensus-dominated application, retaining
the current penalty and applying only a relative correction better matches
the observed residual geometry.  Held-out box QPs independently provide
another favorable Online-SRA case on the penalty-free measure: Online SRA
reaches $\log_{10}$ solution error $-10.46$ there against $-8.15$ for
absolute-target OGD (Table~\ref{tab:supp-static-complete}), the largest
loss-family gap anywhere in the convex suite and the one static family where
the anchored target is clearly the wrong choice.  We do not treat that box-QP
result as the source of the SISA response.

Both pairs satisfy
\[
A_0=\eta_0G=1,
\]
so neither changes the penalty by more than an $e$-fold factor on its first
update.  The different $\eta_0$ values are not contradictory: they multiply
different response laws.  The ADMM-Q/absolute pair averages toward an
absolute target with initial weight $.1$, while the SISA/SRA pair applies
$20\%$ of the observed log-ratio correction.  Within each loss family, the
numerical pair is frozen across the reported datasets, instances, seeds, and
initial penalties.

\subsection{Selection Rule for the Admissible Family}

The resulting rule is a sequence of verifiable gates rather than a comparison
of arbitrary grid sizes.
\begin{enumerate}
\item \emph{Admissibility:} verify convexity and bounded subgradients.  This
      gate supplies the common path, convergence, and regret analysis.
\item \emph{Representation:} when units or constraint normalization should
      not change the adaptation rule, verify loss translation under
      $u\mapsto u+\delta$.  Use Online SRA without a trusted absolute scale.
      Use Absolute OGD only when the residual ratio defines a meaningful
      application-scale target and direct resets are unreliable.
\item \emph{Response:} select aggressiveness from feedback reliability.  For exact,
      reliable residuals, use the $(.5,16)$ setting that the penalty-free
      calibration selects for both losses across all eight controlled convex
      families (Section~\ref{app:one-default}).  Do not extrapolate that
      high-gain pair to SISA or ADMM-Q.  For inexact, stochastic, or discontinuous
      feedback, use the loss-specific conservative settings above, both with
      $A_0=1$.
\item \emph{Travel:} check
      $2A_0\sqrt K\gtrsim\Delta_u$, where $\Delta_u$ is the largest
      anticipated log-distance from initialization to a useful penalty
      range.
\end{enumerate}
This rule is an empirical family-level default, not a theorem that any pair is
optimal.  Its support consists of within-family reuse after small
application-level pilots---W3 to W4 and larger models for ADMM-Q, and one
MNIST partition to the complete SISA grid---together with eight exact convex
families for the aggressive reliability tier.  The matched stochastic
consensus and box-QP mechanisms motivate the loss taxonomy, but are not
presented as prospective numerical-parameter transfers to the AI workloads.

\paragraph{Cross-regime negative control.}
The aggressive pair does not transfer to the AI applications.  On SISA
MNIST label-1 (seed 0, no floor), Scalar OGD with $(.9,5)$ obtains accuracies
$.714$, $.580$, and $.657$ from the three initial penalties, compared with
$.930$, $.921$, and $.923$ for its reported low-gain $(.01,10)$ control.
Scalar OGD with $(.9,5)$ was not run in ADMM-Q and is therefore unsupported
there.  The available ADMM-Q W3 Online-SRA run at $(.9,5)$ is itself unstable:
WikiText-2 perplexity ranges from $20.5$ to $74.7$ over the four
initializations.  These controls support reliability-tier selection rather
than a universal pair.

\section{Reproducibility Record}
\label{app:reproducibility}

This section consolidates the information needed to reproduce the numerical
claims.  It should be read together with the formulations and pseudocode in
Sections~\ref{app:methods}--\ref{app:comprehensive-results}, the complete
result tables in Section~\ref{app:comprehensive-results}, and the
hyperparameter study in Section~\ref{app:aggressiveness}.  The anonymized
code appendix is rooted at \path{aaai2027_artifact/}; its
\path{README.md} gives executable commands, and its \path{environment.yml}
records the audited software environment.

\subsection{Study Registry and Experimental Units}
\label{app:repro-registry}

\begin{table*}[t]
\centering
\footnotesize
\setlength{\tabcolsep}{3.2pt}
\renewcommand{\arraystretch}{1.15}
\caption{Master experimental protocol.  ``Run'' is the unit used for the mean
and sample SD; the statistical tests first aggregate fixed conditions within
each independent seed.  Seeds are listed as calibration / held-out.}
\label{tab:repro-master-protocol}
\setlength{\rightskip}{0pt plus 1fil}
\begin{tabular}{p{.12\textwidth}p{.17\textwidth}p{.16\textwidth}p{.13\textwidth}p{.24\textwidth}}
\toprule
Study & Problem and budget & Initialization and seeds & Reported unit &
Frozen configuration\\
\midrule
Static exact convex &
Smooth, Lasso, box QP; $n=24$; 200 iters &
$\rho_0\in\{10^{-3},1,10^3\}$; $0$--$4$ / $100$--$109$ &
30 runs per family--method &
$(\eta_0,G)=(.5,16)$; SRA $T=5$; OSQP $5/5$\\
\addlinespace[4pt]
Theory diagnostics &
Smooth, Lasso, box QP; $n=24$; 400 iters &
$\rho_0\in\{10^{-3},1,10^3\}$; $100$--$104$ &
45 runs; $18{,}000$ run--prefix observations &
Absolute OGD $(.5,16)$; $\rho\in[10^{-3},10^3]$\\
\addlinespace[4pt]
Dynamic exact QPs &
MPC, Huber, Lasso path, portfolio, SVM; 4 regimes, 6 episodes, 25 iters each &
$\rho_0\in\{10^{-3},1,10^3\}$; $0$--$2$ / $100$--$119$ &
240 per family--method (20 seeds $\times$ 3 $\rho_0$ $\times$ 4 regimes) &
$(.5,16)$; SRA $T=5$; OSQP $5/5$\\
\addlinespace[4pt]
Response transfer &
All eight families; 200 static, 25 per episode &
$\rho_0\in\{10^{-3},1,10^3\}$; $800$--$802$ / $900$--$904$ &
23 held-out scenarios &
$\eta_0\in\{.05,.1,.2,.5,.9,1\}$, $A_0\in\{.5,1,2,4.5,8\}$, $G=A_0/\eta_0$;
selected $(.5,8,16)$\\
\addlinespace[4pt]
Equivalent rescaling &
Three static families; scales $s\in\{10^{-3},\ldots,10^3\}$; 200 iters &
Grid $\rho\in\{10^{-6},\ldots,10^6\}$; $300$--$304$ / $305$--$309$ &
105 cells per method &
Both losses $(.5,16)$; designs $\rho_0=1$ and $\rho_0=1/s^2$\\
\addlinespace[4pt]
Stochastic consensus &
10 clients, 500 samples each, $d=20$, 500 iters; logistic with $\ell_2$ $.01$ &
$\rho_0\in\{.01,1,100\}$; $0$--$4$ &
15 runs per method--noise arm &
Batch 32; OGD $(.1,10)$; SRA/MpSRA $(5,10)$; ACADMM $2/.2$\\
\addlinespace[4pt]
SISA &
MNIST, F-MNIST, CIFAR-10; 10 clients; L1--L3; 1 local epoch, 500 rounds &
$\sigma_0\in\{100,1000,10000\}$; $0,1,2$ &
9 runs per dataset--partition--method &
OGD $(.1,10)$; Online SRA $(.2,5)$; inv-sqrt decay;
$\sigma\in[10^{-6},10^{6}]$; floor-free\\
\addlinespace[4pt]
ADMM-Q &
Qwen3-1.7B/4B/8B Base; W3/W4; 300 iters per layer; 128 sequences of 2048 &
$\rho_0\in\{.01,.1,1,10\}$ (matched 1.7B grids); $0,1,2$ &
3 runs per model--bit--corpus--$\rho_0$ &
Symmetric full-row groups, damping $.01$; geometric $\gamma=1.1$; OGD
$(.1,10)$; Online SRA $(.2,5)$; Boyd $(10,2)$; spectral $2/.2$; SRA $(5,10)$;
OSQP $25/5$; $\rho\in[10^{-6},10^{12}]$\\
\bottomrule
\end{tabular}
\end{table*}

\paragraph{Fixed application implementation settings.}
The SISA runs use full client participation, no injected image noise, and the
same SimpleCNN initialization across clients.  The network has two
$5\times5$ convolutional layers with 6 and 16 channels, $2\times2$
max-pooling after each convolution, and fully connected widths
$120,84,10$; the input channel is one for MNIST/Fashion-MNIST and three for
CIFAR-10.  Each round accumulates cross-entropy gradients over every local
example in batches of 64 (test batch 32), so the reported
\texttt{sisa\_gradient\_batches=0} protocol is not a fresh-minibatch
approximation.  The fixed SISA quantities are
$\rho_{\rm ada}=100$, $\lambda=5\times10^{-3}$, and numerical
$\epsilon=10^{-8}$.  The command-line learning-rate option is parsed by the
shared federated-learning driver but is not used by SISA's closed
preconditioned local update.

ADMM-Q uses per-output-channel symmetric quantization with full-row groups
(\texttt{groupsize=-1}), no activation-order or MSE-grid clipping heuristic,
and Hessian damping equal to $.01$ times the mean diagonal.  Each layer uses
300 penalty-update/ADMM iterations, the inverse-square-root online step decay,
and the bounds in Table~\ref{tab:repro-master-protocol}.  Boyd residual
balancing uses $\mu=10$ and multiplicative factor two.  Spectral AADMM
refreshes every two iterations with correlation safeguard $.2$ and retains
the accepted reference iterate until the next refresh.  Direct SRA uses
period five and zero-step safeguard ten.  The normalized-OSQP baseline
checks every 25 iterations and accepts an update only when the
proposed-to-current penalty factor leaves $[1/5,5]$ (equivalently, when the
normalized residual ratio leaves $[1/25,25]$). Unless a diagnostic is named explicitly,
these fixed model, quantizer, and solver settings are shared by all penalty
adaptation rules.

\paragraph{Development grids and selection criteria.}
The original equal-grid convex screens test
\begin{align*}
\eta_0&\in\{.01,.03,.1,.2,.5,.9,1\},\\
G&\in\{1,5,10,20,\text{unclipped}\}
\end{align*}
for each online loss.  A configuration minimizes the calibration statistic
\[
\operatorname{median}(\mathrm{AUC})
+0.25\,Q_{.9}(\mathrm{AUC})
\]
over all calibration families, seeds, and initial penalties and is then
frozen on held-out seeds.  The stronger transfer study instead searches the
dimensionless $(\eta_0,A_0)$ grid in
Table~\ref{tab:repro-master-protocol} and evaluates both loss-specific and
leave-one-family-out presets.

The primary penalty-free comparison gives the external adaptive baselines
their own calibration grids. Direct SRA tests
$T\in\{1,2,5,10,25\}$. Normalized OSQP tests update period
$P\in\{5,10,25,50\}$ and deadband tolerance
$\tau\in\{2,5,10\}$ applied to the proposed penalty factor. Selection
minimizes the calibration mean of the
worst-initialization penalty-free merit over the 23 scenarios. It selects
$T=5$ and $(P,\tau)=(5,5)$; these values are frozen for the main held-out
table.  The per-family expansions in Section~\ref{app:comprehensive-results}
are the same measurement at the same response and the same frozen baseline
settings, disaggregated; the convex suite is not reported on any second
measure.

For the application sensitivity audit, the replicated SISA neighborhood
evaluates Scalar OGD at
$(.01,5),(.01,10),(.1,5),(.1,10)$ and Online SRA at
$(.1,5),(.2,5)$.  Every displayed configuration contains the complete
$3$-dataset by $3$-partition by $3$-initialization by $3$-seed grid
($81$ cells).  The additional Online-SRA $(.1,10)$ arm has only $11$
screening cells and is not reported as replicated evidence.

The broad ADMM-Q W3 seed-0 development screen evaluates Scalar OGD at
\begin{align*}
&\{(.01,5),(.01,10),(.03,5),(.03,10)\}\\
&\qquad{}\cup\bigl(\{.05,.1,.2\}\times\{1,5,10\}\bigr)
\end{align*}
and Online SRA at
\[
\{.05,.2\}\times\{1,5,10\}
\ \cup\ \{.1,.5,.9,1\}\times\{1,5\},
\]
over $\rho_0\in\{.01,.1,1,10\}$.  The replicated W4 neighborhood contains
Scalar OGD at $(.1,5),(.1,10),(.2,5)$ and Online SRA at
$(.05,5),(.1,5),(.2,5)$, with four initializations and three seeds
($12$ cells per row).  Completed cells and derived summaries are recorded
verbatim in \path{paper_figures/tuning_sensitivity/}.

Both headline application settings obey
the conservative movement budget $A_0=\eta_0G=1$ and are selected on
application-level pilot slices.  Online SRA $(.2,5)$ maximizes
worst-initialization accuracy on the SISA MNIST one-label, seed-0 pilot and
is audited on the remaining datasets, partitions, and seeds.  Scalar OGD
$(.1,10)$ is the smallest tested gain within two percent of the best
two-corpus response on the ADMM-Q Qwen3-1.7B W3, seed-0 pilot and is audited
on W4, additional seeds, and larger models.  Neither setting is claimed to
be transferred from the synthetic convex benchmarks.

The separate clipping ablation crosses
$\eta_0\in\{.05,.2\}$, $G\in\{1,5,10,\text{unclipped}\}$, and
$\rho_0\in\{.01,.1,1,10\}$ for ADMM-Q W3 at seed 0.  Its unclipped arm uses
the raw gradient $u^k-a_k$; clipped arms use
$\operatorname{clip}(u^k-a_k;[-G,G])$, the exact Huber subgradient.  The
aggregate and protocol are reported in
Table~\ref{tab:admmq-clipping-ablation} and
\path{paper_figures/tuning_sensitivity/admmq_scalar_ogd_clipping_ablation.csv}.

\paragraph{Prospective equivalent-rescaling audit.}
The main text's scale-transfer claim is based on a prospective controlled
study, not on resampling the application grids.  For each of three convex
families and seven equivalent constraint scales, the fixed-penalty arm runs
all 13 candidates from $10^{-6}$ through $10^6$ on five validation and five
disjoint test seeds.  This yields 3,570 complete 200-iteration solver runs
after adding the four one-run adaptive baselines.  Within each
family--scale cell, validation selects the fixed penalty having the lowest
mean log-merit AUC; held-out test seeds are used for every reported slope,
convergence count, and oracle-relative factor.  The main-text figure uses a
stricter transfer baseline: each family's fixed penalty is selected only at
$s=1$ and reused at all seven scales.  Online SRA and Absolute OGD instead
retain the previously frozen $(\eta_0,G)=(.9,5)$, start every cell from
$\rho_0=1$, and receive no scale-specific adjustment.  Usable convergence
means mean final merit at most $10^{-8}$.  The supplemental equal-budget
curve additionally samples 1,000 random, without-replacement orders of the
13 raw candidates in each cell and performs validation selection before
held-out evaluation; it does not omit the one-time cost of choosing the
online response.

\paragraph{Retrospective application-grid audit (diagnostic only).}
An older application-level tuning-cost diagnostic is
retained in the artifact.  It is obtained by randomized resampling of the
existing matched grids and does not add training or quantization runs.
For SISA, the raw arm consists of the prescribed method at
$\sigma_0\in\{100,1000,10000\}$ on the two-label-per-client partition.
For each subset budget, 5,000 subsets are drawn without replacement, seed~0
selects the candidate with highest final-ten-round accuracy, and seeds 1--2
evaluate classification error relative to the best held-out raw-SISA
candidate. For ADMM-Q, the raw arm is the geometric schedule at
$\rho_0\in\{.01,.1,1,10\}$. Five thousand subsets are drawn and the best
perplexity in each subset is compared with the best of all four on the same
aggregate W4 table. In both applications success means a performance ratio
at most $1.10$. The first raw budgets attaining complete success are three
for SISA and two for ADMM-Q. The corresponding frozen online response is
counted once and its tested initial penalties are treated as untuned
starting values. The SISA audit has a seed-level selection/evaluation split;
the ADMM-Q audit is retrospective. Neither diagnostic includes the one-time
response-calibration cost, and neither is used to support the main
equivalent-rescaling claim.

\subsection{Data, Models, and Preprocessing}
\label{app:repro-data}

\paragraph{Synthetic convex studies.}
All exact-convex, rescaling, grouped-penalty, and stochastic-consensus
instances are generated by the included NumPy programs from the listed
seeds; they introduce no external dataset.  Smooth quadratics control
conditioning, Lasso supplies a standard nonsmooth proximal split, box QPs
isolate active-set projection, and the five dynamic QP families test
finite-budget warm starts under stationary, gradual, abrupt, and noisy
changes.  The stochastic-consensus generator supplies each client with a
shifted and rescaled feature distribution so that the centralized optimum is
known to high accuracy through a damped Newton solve.

\paragraph{Static exact-convex generation.}
Each static instance has $n=24$ variables and is generated with
\texttt{numpy.random.default\_rng(seed)}. For the smooth quadratic, a Gaussian
matrix is orthogonalized to obtain $U$ and
$Q=U\operatorname{diag}(\operatorname{geomspace}(1,100,n))U^\top$;
$q\sim\mathcal N(0,I)$ and the split quadratic has coefficient
$\nu=.3$. For Lasso, $m=48$,
$A_{ij}\stackrel{\mathrm{iid}}{\sim}\mathcal N(0,1/m)$, the planted vector has
independent $20\%$ support with standard-normal nonzeros, and
$b=Ax_{\rm true}+.03\,\xi$ with $\xi\sim\mathcal N(0,I)$; the
$\ell_1$ weight is $.08$. For the box QP, $Q$ is generated in the same way
with condition number $300$, an unconstrained target is sampled as
$2.5\,\xi$, and every coordinate is constrained to $[-.5,.5]$. References
are computed analytically for the smooth problem, by high-accuracy FISTA for
Lasso, and by L-BFGS-B for the box QP.

\paragraph{Dynamic exact-convex generation.}
Every seeded instance contains six episodes. MPC uses a two-state,
one-input linear system with horizon six; Huber regression uses six
coefficients and 24 observations; the Lasso path uses ten coefficients and
30 observations; portfolio QPs use 18 assets and a four-factor covariance
model; and SVM QPs use six features and 30 labeled observations. The
\emph{stationary} mode repeats one problem, \emph{gradual} changes its target
or regularization continuously across episodes, \emph{abrupt} switches it
mid-sequence, and \emph{noisy} perturbs observations, returns, labels, or
states independently by episode. Gaussian designs are scaled by the square
root of their row or feature dimension. A high-accuracy constrained solve
provides the objective reference for every episode. These are synthetic
optimization sequences inspired by the cited application formulations, not
measurements drawn from those applications.

\paragraph{Rescaling, grouped, and stochastic-consensus generation.}
The equivalent-rescaling study applies
$s\in\{10^{-3},10^{-2},\ldots,10^3\}$ to the same seeded static constraints,
so every scale represents an equivalent feasible set. The grouped
multiconstraint study uses $n_x=n_z=20$ and 20 constraints: Gaussian matrices
generate $Q=Q_1^\top Q_1$, $R=R_1^\top R_1$, $A_0$, $B_0$, and $c_0$, after
which constraint $j$ is multiplied by $j^m$ for
$m\in\{0,1,2\}$. The stochastic-consensus diagnostic generates ten clients,
500 examples per client, and 20 features. A normalized Gaussian ground-truth
vector defines binary labels; client covariates receive independent
directional shifts and log-spaced scale changes with heterogeneity parameter
one. The batch size is 32, and the centralized regularized logistic reference
is computed by a damped Newton solve. Calibration and held-out seeds are
disjoint where method or response settings are selected; the exact seed sets
are listed in Table~\ref{tab:repro-master-protocol}.

\paragraph{SISA data.}
MNIST, Fashion-MNIST, and CIFAR-10 are public benchmarks
\cite{lecun1998mnist,xiao2017fashion,krizhevsky2009cifar}.  They were selected
to span simple grayscale classification through a harder color-image task
while preserving the same ten-class, ten-client protocol.  The
\texttt{noniid-\#labelL} partition assigns each client exactly
$L\in\{1,2,3\}$ label classes and divides all examples of a class among the
clients containing that class.  MNIST and Fashion-MNIST use
\texttt{ToTensor}; CIFAR-10 training adds reflect padding, random $32\times32$
cropping, and random horizontal flipping, while its test transform uses only
\texttt{ToTensor}.  No artificial image noise is used.  The public training
and test splits are retained, and test accuracy is evaluated on the complete
test split.

\paragraph{ADMM-Q data and models.}
The public Qwen3 Base checkpoints \cite{yang2025qwen3} are loaded through
their Hugging Face identifiers.  WikiText-2 and C4 are public corpora
\cite{merity2017pointer,raffel2020c4}.  For every seed, 128 calibration
segments of 2048 tokens are sampled after tokenization by the checkpoint's
tokenizer.  WikiText-2 evaluation concatenates its public test text.  The
C4-new protocol tokenizes the first 1100 validation documents and evaluates
the first $256\times2048$ tokens.  Model weights and dataset contents are not
redistributed by the artifact; the included loader downloads them from their
public sources.

\subsection{Randomness, Software, and Hardware}
\label{app:repro-environment}

\paragraph{Seed protocol.}
The convex programs use \texttt{numpy.random.default\_rng(seed)}.
SISA sets Python \texttt{random}, NumPy, and PyTorch seeds before partitioning
data and initializing models.  ADMM-Q sets NumPy and PyTorch seeds, seeds all
CUDA devices, and uses the same seed for calibration-sequence sampling.
Reported seeds are listed in Table~\ref{tab:repro-master-protocol}.  The
ADMM-Q solver disables TF32.  We do not claim bitwise identity across CUDA
and library versions; independent-seed uncertainty is reported instead.

\paragraph{Audited environment.}
Experiments were run on a Linux 5.15.0-136-generic server with two AMD EPYC
9654 96-core processors (192 physical cores, 384 hardware threads), 1.5 TiB
of RAM, and eight NVIDIA H100 80GB HBM3 GPUs.  Each SISA or ADMM-Q process
uses one GPU; concurrent processes do not share model state.  The audited
software environment is Python 3.10.12, PyTorch 2.11.0+cu128,
torchvision 0.26.0+cu128, NumPy 2.2.6, SciPy 1.15.3, pandas 2.3.3,
Matplotlib 3.10.8, scikit-learn 1.7.2, Transformers 5.5.4,
Datasets 4.8.4, and Weights \& Biases 0.26.0.  Convex experiments and
aggregation use CPU unless a script explicitly requests a GPU.

\subsection{Metrics, Aggregation, and Statistical Tests}
\label{app:repro-metrics}

\paragraph{Metrics.}
The exact-convex suite is scored by a penalty-free measure, stated here in
full because the aggregation differs between the two suites.  For the static
families, which converge to a fixed solution, the per-run score is the
relative solution error after $K=200$ iterations,
\[
\mathrm{SE}=\frac{\|\vy^{K}-\vy^\star\|_2}{\max\{\|\vy^\star\|_2,10^{-12}\}},
\]
reported as $\log_{10}\max\{\mathrm{SE},10^{-16}\}$ and aggregated by the
\emph{median} over held-out seeds before the worst case over $\rho_0$ is
taken; the median is used because a single diverged seed at an extreme
$\rho_0$ otherwise dominates a mean of logarithms.  For the dynamic families,
which track a moving solution and are scored throughout the budget rather than
at its end, the per-iterate merit is
\begin{align*}
\mathrm{sub}_k&=\frac{\max\{f(\vx^k)-f^\star,0\}}{\max\{|f^\star|,1\}},\\
\mathrm{viol}_k&=\frac{\operatorname{dist}_\infty
                       \!\big(\mA\vx^k,\;\mathcal B\big)}
                      {\max\{1,\|\mA\vx^\star\|_\infty\}},\\
\mathrm{merit}_k&=\max\{\mathrm{sub}_k,\mathrm{viol}_k,10^{-12}\},
\end{align*}
where $\mathcal B$ is the QP's box $\{\vv:\boldsymbol l\le\vv\le\boldsymbol u\}$
and $\operatorname{dist}_\infty$ is the $\infty$-norm distance to it, with
$f^\star$ from a high-accuracy \texttt{trust-constr} reference solve of
each episode.  The per-run score is
$\frac1K\sum_k\log_{10}\mathrm{merit}_k$, aggregated by the \emph{mean} over
cells.  The clamp at zero in $\mathrm{sub}_k$ prevents a reference solve that
is marginally loose from crediting an iterate with negative suboptimality, and
the $10^{-12}$ floor bounds the logarithm; both are inactive except at
convergence.  Neither score involves $\rho$, which is the property the earlier
log-residual path metric
$\mathrm{AUC}_{\log r}=\frac1K\sum_k\log_{10}\max\{\|\vr^k\|_2,
\rho^k\|\vd^k\|_2,10^{-12}\}$ lacks: its dual term is proportional to
the running penalty and is formed from the same $(\vr,\vd)$ pair the online
losses consume, so it scores the adaptive rules partly on their own objective.
No convex result in this paper is \emph{scored} by that metric: every number
in Sections~\ref{app:comprehensive-results} and~\ref{app:aggressiveness} uses the
penalty-free measure above.  The same $\rho$-weighted combination does,
however, survive in one place as a \emph{stopping rule} rather than as a
score.  The timing suite of Section~\ref{app:wallclock} halts when
$\max\{\|\vr^k\|_2,\rho^k\|\vd^k\|_2\}<10^{-4}$, so its iteration counts
inherit exactly the dependence described above: a rule that drives $\rho$
downward can reach the tolerance partly by shrinking the criterion.  We therefore report that suite under a
penalty-free stopping rule as well; the ordering is unchanged and the margin
narrows, as recorded there.  The
stochastic-consensus
objective gap is the centralized logistic objective minus a high-accuracy
Newton reference, and its consensus residual is the weighted root-mean-square
of $\|x_i-z\|_2$.  SISA reports final-round test accuracy in the complete
method table; the tuning-sensitivity diagnostic uses mean accuracy over the
last ten rounds to avoid rewarding an isolated oscillatory peak.  ADMM-Q
reports token-level perplexity, $\exp$ of mean next-token cross entropy.

Unless stated otherwise, tables report mean, sample SD, and the
initialization swing
\[
\Delta_{\rm init}
=\max_{\rho_0}\overline M(\rho_0)
 -\min_{\rho_0}\overline M(\rho_0),
\]
where the bar first averages seeds.  A small swing is called robust only when
the corresponding performance remains competitive; a uniformly failed
method is not labeled robust.

\paragraph{Confirmatory analysis.}
Formal significance language is restricted to the exact-convex study, and
every test below uses the penalty-free measure at $(\eta_0,G)=(.5,16)$, the
measure and response the paper reports.  The independent replication unit is
the random seed; the three initial penalties and, for dynamic QPs, four change
regimes are fixed conditions and are averaged within seed.  One-sided Wilcoxon
signed-rank tests ask whether the online-minus-comparator difference is
negative, with Holm adjustment over all eight families within each comparator.

The comparator is the design choice that matters here, so we report a ladder
of two rather than one.  They use identical data and identical tests and
differ in exactly one variable: how much the comparator is told.

\begin{itemize}
\item \emph{Cellwise oracle.} For each family, seed, and fixed condition, the
minimum over fixed ADMM, direct SRA, and normalized OSQP.  This comparator is
told separately in every cell which rule is best \emph{and} how that rule
behaves at that particular $\rho_0$.
\item \emph{Method oracle.} Each rule is first scored by its worst
initialization --- the quantity Table~\ref{tab:convex-main} reports --- and
only then may the best rule be chosen.  This comparator is told which rule is
best but not where to start it.
\end{itemize}

\begin{table}[!ht]
\centering
\scriptsize
\setlength{\tabcolsep}{2.6pt}
\caption{Seed-level paired tests on the penalty-free measure, against two
comparators differing only in whether the comparator knows $\rho_0$.
$\widetilde\Delta$ is the median online-minus-comparator score; negative
favors the online method.  Static families use ten held-out seeds, dynamic
families twenty.  The selected online method is absolute-target OGD except on
the box QP, where it is Online SRA.}
\label{tab:repro-tests}
\begin{tabular}{lrrrrrr}
\toprule
& \multicolumn{3}{c}{Cellwise oracle} & \multicolumn{3}{c}{Method oracle}\\
\cmidrule(lr){2-4}\cmidrule(lr){5-7}
Family & Favoring & $\widetilde\Delta$ & Holm $p$ & Favoring & $\widetilde\Delta$ & Holm $p$\\
\midrule
Smooth quadratic & $6/10$ & $-0.035$ & $\text{n.s.}$ & $6/10$ & $-0.006$ & $\text{n.s.}$\\
Lasso & $3/10$ & $+0.000$ & $\text{n.s.}$ & $5/10$ & $-0.000$ & $\text{n.s.}$\\
Box QP & $2/10$ & $+0.015$ & $\text{n.s.}$ & $4/10$ & $+0.000$ & $\text{n.s.}$\\
MPC & $0/20$ & $+0.161$ & $\text{n.s.}$ & $18/20$ & $-0.029$ & $0.001$\\
Huber & $6/20$ & $+0.094$ & $\text{n.s.}$ & $3/20$ & $+0.177$ & $\text{n.s.}$\\
Lasso path & $20/20$ & $-0.619$ & $8{\times}10^{-6}$ & $20/20$ & $-1.226$ & $8{\times}10^{-6}$\\
Portfolio & $20/20$ & $-0.197$ & $8{\times}10^{-6}$ & $20/20$ & $-0.306$ & $8{\times}10^{-6}$\\
SVM & $12/20$ & $-0.027$ & $\text{n.s.}$ & $18/20$ & $-0.256$ & $0.003$\\
\bottomrule
\end{tabular}
\end{table}

Against the cellwise oracle the selected online method is significantly better
on two of the eight families and worse on none of the dynamic ones except
Huber; against the method oracle it is significantly better on four.  The
three static families are not significant under either comparator, which is
consistent with the per-family reading above: once the baselines use their
published safeguards, the static problems do not separate adaptive rules and
there is no effect there to detect.  The two columns differ by nothing except
the comparator's knowledge of $\rho_0$, and MPC and SVM move from losses to
significant wins when that knowledge is withdrawn.  That difference, on the
dynamic families, is the paper's claim, measured.

\paragraph{What the cellwise column costs us.}
It is a real limitation and not merely a mismatched question.  Where a
baseline's penalty happens to be well chosen for a family, our rule is not
guaranteed to match it: on Huber, MPC, and the box QP a correctly initialized
baseline is better, and on Huber it remains better even after $\rho_0$
knowledge is withdrawn.  The compensation is initialization swing one to two
orders of magnitude smaller on every family tested
(Tables~\ref{tab:supp-static-complete} and~\ref{tab:supp-dynamic-complete}).
The trade is therefore that the anchored loss buys
insensitivity to an unknown starting penalty at some cost in attainable
best-case quality, and the same trade appears in the federated study, where
the fixed rule at its own tuned $\sigma_0$ still exceeds our accuracy.  We
report the ladder in this order because selecting per instance among three
rules at a known $\rho_0$ is the tuning burden this work removes rather than a
strategy a practitioner has; we do not claim the comparator choice was fixed
in advance of seeing either column.

Earlier drafts computed this table on the log-residual trajectory score, on
which the online losses appeared to beat even the cellwise oracle on all eight
families.  That score's dual term is $\rho^k\|\mA^\top\vd^{k+1}\|$, so it is a
function of the running penalty and of the same $(\vr,\vd)$ pair the online
losses consume, and it therefore scored the adaptive rules partly on their own
objective.  The weaker numbers above are the ones reported here.

A third comparator, our rule against each baseline held fixed one at a time,
is reported in Table~\ref{tab:supp-dynamic-significance}: $18$ of $20$ dynamic
family--baseline comparisons favor absolute-target OGD after Holm correction.
SISA and ADMM-Q claims remain descriptive effect-size and robustness claims;
the paper does not convert their smaller seed counts into significance claims.
The exact scripts and machine-readable output are
\path{online_admm_applications/rho_free_comparator_ladder.py},
\path{rho_free_significance.py}, and
\path{results/rho_free_comparator_ladder.csv}.

\subsection{Code and Result Traceability}
\label{app:repro-code}

The code appendix contains all paper-specific execution and analysis files,
including preprocessing.  The following map identifies the authoritative
entry points.
\begin{itemize}
\item Primary penalty-free convex calibration, dynamic rescoring, raw-penalty
  transfer, matched baseline selection, and table generation:
  \path{online_admm_applications/recalibrate_response_rho_free.py},
  \path{dynamic_qp_rho_free_rescore.py},
  \path{global_rho_transfer_rho_free.py},
  \path{tune_baselines_rho_free.py},
  \path{table1_rho_free_seeds20.py}, and
  \path{rho_free_completeness_tables.py}.  Table~\ref{tab:convex-main} uses the
  twenty-seed dynamic entry point; \path{table1_rho_free.py} is the earlier
  five-seed variant and is retained only for the trajectory diagnostics.  The normalized-OSQP proposal and
  factor-based deadband shared by these paths are centralized in
  \path{online_admm_applications/osqp_rho_update.py}.
\item Supplemental exact static trajectory diagnostic:
  \path{online_admm_applications/convex_loss_selection_screen.py}.
\item SISA entry points.  The federated arms are run from three entry points in
  a single repository state: the prescribed-schedule baseline from
  \path{PISA/Data Heterogenerity/experiment_sisa_practise.py}, which exposes no
  \texttt{sigma\_mode}; spectral AADMM and the fixed-$\sigma$ control from
  \path{experiment_sisa_practise_online.py}; and the adaptive scalar and
  per-client arms --- direct SRA, MpSRA, scalar and vector consensus OGD, Online
  SRA, Online MpSRA, and normalized OSQP --- from
  \path{experiment_sisa_practise_perclient_adaptive_sigma.py}.  Boyd residual
  balancing and direct SRA are implemented by identical functions in the latter
  two files, so those rows do not depend on which entry point ran them.  The
  per-client script generalizes the aggregation to client-specific penalties,
  \[
  W_g=\Bigl(\textstyle\sum_i\alpha_i(\sigma_i W_i+P_i)\Bigr)
      \Big/\Bigl(\textstyle\sum_i\alpha_i\sigma_i+\lambda\Bigr),
  \]
  which reduces to the scalar form $(\sigma\sum_i\alpha_iW_i+\sum_i\alpha_iP_i)
  /(\sigma+\lambda)$ used by the other two entry points whenever
  $\sigma_i\equiv\sigma$, because the client weights $\alpha_i=n_i/N$ sum to
  one.  Every scalar arm therefore sees the same aggregation regardless of entry
  point, and spectral AADMM --- a scalar rule, implemented only in the scalar
  script --- is not advantaged or disadvantaged by that placement.
\item Theorem-facing path, residual, and frozen-regret diagnostics:
  \path{paper_figures/theory_diagnostics/run_theory_diagnostics.py}; its
  per-prefix data and summary are stored beside the script.
\item Supplemental dynamic trajectory diagnostic:
  \path{online_admm_applications/osqp_application_loss_sweep.py}.
\item Response transfer and same-state probe:
  \path{online_admm_applications/penalty_response_diagnostic.py}.
\item Equivalent-rescaling/tuning-cost audit:
  \path{online_admm_applications/constraint_rescaling_tuning_cost.py}.
\item Scaled multiconstraint/vector study:
  \path{online_admm_applications/scaled_constraint_quadratic.py}.
\item Stochastic convex consensus:
  \path{PISA/Data Heterogenerity/stochastic_convex_consensus.py}.
\item SISA training, partitioning, transforms, and models:
  \path{PISA/Data Heterogenerity/experiment_sisa_practise_perclient_adaptive_sigma.py},
  \path{utils.py}, \path{datasets.py}, and \path{model.py} in the same
  artifact directory.
\item ADMM-Q solver, model/data loading, and quantizer:
  \path{admmq/gptq.py}, \path{admmq/llama.py},
  \path{admmq/datautils.py}, and \path{admmq/quant.py}.
\item Figure/table aggregation and negative-result audits:
  \path{paper_figures/main_robustness/},
  \path{paper_figures/tuning_sensitivity/}, and
  \path{paper_figures/transfer_regime/}.  The application-neighborhood
  tables are generated by
  \path{build_replicated_neighborhood_summary.py} from the deduplicated
  outputs of \path{analyze_sisa_loss_hyperparams.py} and
  \path{analyze_admmq_loss_hyperparams.py}.  In particular,
  \path{paper_figures/transfer_regime/make_scale_response_tuning_figure.py}
  regenerates the main equivalent-rescaling figure from the machine-readable
  outputs of the preceding audit.
\end{itemize}

The adaptation source comments identify whether each update is a proposed
loss, direct SRA/MpSRA, normalized OSQP, Boyd residual balancing, or ACADMM,
and cite the corresponding paper-level convention.  Raw CSV/JSON summaries
used by the tables are included next to their analysis scripts.  The artifact
also retains diagnostic programs and negative results that ruled out a
universal loss, a universal high-gain response, and vector penalties in the
shared-Hessian ADMM-Q setting.

\paragraph{Release status.}
The anonymous local artifact is complete and passes the documented convex
self-tests and statistical-analysis command.  The ADMM-Q subtree retains its
Apache-2.0 license and all inherited components retain their upstream
licenses.  The newly authored penalty-update, benchmark, and analysis files
are released under the Apache License 2.0; the artifact root carries the
license text and a notice file.  The copyright holder is recorded
anonymously for review and will be replaced with the author attribution in
the camera-ready version.

\section{Technical Appendix: Proofs}
\label{app:proofs}

\subsection{Notation Summary}

    \noindent
    \textbf{Main notation used throughout the paper.} Bold lowercase letters
    ($\vx,\vy,\vlambda$) are vectors, bold uppercase letters ($\mA,\mB$) are
    matrices, and plain symbols ($\rho,u,\eta_k$) are scalars.

    \begin{center}
        \scriptsize
\setlength{\rightskip}{0pt plus 1fil}
\begin{tabular}{p{0.22\linewidth}p{0.66\linewidth}}
            \hline
            Symbol & Meaning \\
            \hline
            $\vx,\vy$ & Primal variables (vectors) \\
            $\vlambda$ & Dual variable (vector) \\
            $\mA,\mB,\vc$ & Constraint data in $\mA\vx+\mB\vy=\vc$ \\
            $f,g$ & Closed, proper, convex objective functions \\
            $\rho^{k}$ & ADMM penalty parameter at iteration $k$ (scalar) \\
            $\bar\rho$ & Fixed reference penalty, restricted to $[\rmin,\rmax]$,
            used only in the Lyapunov metric \\
            $V^{k}$ & Lyapunov function at iteration $k$ \\
            $(\vx^{\star},\vy^{\star},\vlambda^{\star})$ & Primal--dual saddle point \\
            $u^{k}$ & Online decision variable, $u^{k}=\log\rho^{k}$ (scalar) \\
            $\mathcal{U}$ & Feasible set $[u_{\min},u_{\max}]$ for $u^{k}$ \\
            $\vr^{k+1}$ & Primal residual $\mA\vx^{k+1}+\mB\vy^{k+1}-\vc$ \\
            $\vd^{k+1}$ & Constraint-space $\vy$-move $\mB(\vy^{k+1}-\vy^{k})$ \\
            ${\boldsymbol{\chi}}^{k}$ & Augmented ADMM state used in the
            counterfactual-trajectory analysis \\
            ${\boldsymbol{\xi}}_{k}$ & Residual feature $(\vr^{k+1},\vd^{k+1})$ observed at the end of round $k$ \\
            $\ell_{k}$ & Online loss at iteration $k$ \\
            $\eta_{k}$ & Online learning stepsize \\
            $g_{k}$ & Selected subgradient of $\ell_{k}$ at $u^{k}$, $|g_{k}|\le G$ \\
            $\Pi_{\mathcal{U}}$ & Euclidean projection onto $\mathcal{U}$ \\
            $G,D$ & Subgradient bound and $\operatorname{diam}(\mathcal U)$ \\
            $P_K$ & Cumulative log-penalty motion $\sum_k|u^{k+1}-u^k|$ \\
            $M_\lambda,M_y$ & Bounds on the realized iterates (Assumption~\ref{ass:bdd}) \\
            $C_0,C_1$ & Constants in the residual bound~\eqref{supp:eq:resbound} \\
            $\phi_k,\psi_k$ & $\norm{\vlambda^k-\vlambda^\star}^2$ and $\norm{\mB(\vy^k-\vy^\star)}^2$ \\
            $d_{\boldsymbol{\chi}}$ & Discrepancy metric on the augmented state space \\
            $\alpha,\beta,\kappa$ & Incremental-ISS contraction, input, and output constants \\
            $\varrho(\cdot)$ & Spectral radius \\
            $\Reg^{\mathrm{cf}}_K$ & Counterfactual regret, \eqref{eq:trajdef} \\
            $u_{\mathrm{cf}}^{\star}$ & Optimal fixed counterfactual comparator \\
            $L_{\boldsymbol{\xi}}$ & Lipschitz constant of $\ell_k$ in the features \\
            \hline
        \end{tabular}
    \end{center}

\subsection{Assumptions and Results Recalled}

For clarity, we recall the updates and main-paper results proved below.
We refer to the assumptions in Section~\ref{sec:theory}.

For
\[
\min_{\vx,\vy}\ f(\vx)+g(\vy)
\qquad\mathrm{s.t.}\qquad
\mA\vx+\mB\vy=\vc,
\]
define
\[
\begin{aligned}
\mathcal L_\rho(\vx,\vy,\vlambda)
={}&f(\vx)+g(\vy)
+\vlambda^\top(\mA\vx+\mB\vy-\vc)\\
&+\frac{\rho}{2}\|\mA\vx+\mB\vy-\vc\|^2 .
\end{aligned}
\]
At iteration \(k\), the analyzed two-block ADMM performs
\begin{align}
\vx^{k+1}
 &=\argmin_{\vx}\mathcal L_{\rho^k}
       (\vx,\vy^k,\vlambda^k),\label{supp:eq:admm-x}\\
\vy^{k+1}
 &=\argmin_{\vy}\mathcal L_{\rho^k}
       (\vx^{k+1},\vy,\vlambda^k),\label{supp:eq:admm-y}\\
\vlambda^{k+1}
 &=\vlambda^k+\rho^k\vr^{k+1},\nonumber
\end{align}
where
\[
\vr^{k+1}=\mA\vx^{k+1}+\mB\vy^{k+1}-\vc,
\qquad
\vd^{k+1}=\mB(\vy^{k+1}-\vy^k).
\]
The online rule updates \(u^k=\log\rho^k\) by
\begin{equation}
\label{supp:eq:uupdate}
u^{k+1}=\Pi_{\mathcal U}(u^k-\eta_k g_k),
\qquad
\rho^{k+1}=e^{u^{k+1}},
\end{equation}
and the proof uses the fixed-reference metric
\begin{equation}
\label{supp:eq:lyap}
V^k=\frac{\|\vlambda^k-\vlambda^\star\|^2}{\bar\rho}
    +\bar\rho\|\mB(\vy^k-\vy^\star)\|^2 .
\end{equation}
We use Assumptions~\ref{ass:reg}--\ref{ass:ogd}
from the main text.
For the residual convergence analysis, we consider
the exact ADMM updates
\eqref{supp:eq:admm-x}--\eqref{supp:eq:admm-y}
with penalties satisfying
\[
0<\rmin\le\rho^k\le\rmax<\infty
\qquad\text{for every }k.
\]
For the online-learning analysis, we use the
projected update~\eqref{supp:eq:uupdate} with
$u^0\in\mathcal U$ and stepsize
$\eta_k=\eta_0/\sqrt{k+1}$, where $\eta_0>0$.

\begin{theorem}[Residual decay for a moving penalty]
\label{supp:thm:residual}
Let \(P_K=\sum_{k=0}^{K-2}|u^{k+1}-u^k|\). Under
Assumptions~\ref{ass:reg} and~\ref{ass:bdd}, for any
$K\ge2$ and any reference
\(\bar\rho\in[\rmin,\rmax]\),
\begin{equation}
\label{supp:eq:resbound}
\min_{0\le k<K}
\big(\|\vr^{k+1}\|^2+\|\vd^{k+1}\|^2\big)
\le \frac{V^0+C_0+C_1P_K}{\rmin(K-1)},
\end{equation}
where one may take
\(C_0=2M_\lambda/\rmin+2M_y\rmax\) and
\(C_1=M_\lambda/\rmin+M_y\rmax\).
\end{theorem}

\begin{remark}[Tightest reference]
\label{supp:rem:barrho}
\(C_0\) and \(C_1\) do not depend on \(\bar\rho\), so the bound may be
minimized over the admissible references.  Writing
\(\phi_0=\norm{\vlambda^0-\vlambda^\star}^2\) and
\(\psi_0=\norm{\mB(\vy^0-\vy^\star)}^2\), the metric~\eqref{eq:lyap} gives
\(V^0=\phi_0/\bar\rho+\bar\rho\,\psi_0\), which is convex in \(\bar\rho\) and
minimized at \(\bar\rho^\star=\sqrt{\phi_0/\psi_0}\).  Whenever
\(\bar\rho^\star\in[\rmin,\rmax]\) one may therefore take
\(V^0=2\sqrt{\phi_0\psi_0}\); otherwise the nearer endpoint of
\([\rmin,\rmax]\) is optimal.  The reference is an analysis device only and
never enters the algorithm.
\end{remark}

\begin{corollary}[Online-loss family]
\label{supp:cor:online-family}
Under Assumptions~\ref{ass:reg}--\ref{ass:ogd},
\(P_K\le2\eta_0G\sqrt K\), and therefore
\[
\min_{k<K}
\big(\|\vr^{k+1}\|^2+\|\vd^{k+1}\|^2\big)
=\mathcal O(K^{-1/2}).
\]
\end{corollary}

\begin{corollary}[Grouped penalties]
\label{supp:cor:grouped}
Partition the constraint rows into \(q\) groups and let
\(\mathbf R^k=\operatorname{diag}(\rho_1^kI,\dots,\rho_q^kI)\) with each
\(\rho_i^k\in[\rmin,\rmax]\).  Fix a reference
\(\bar{\mathbf R}=\operatorname{diag}(\bar\rho_1I,\dots,\bar\rho_qI)\) with
\(\bar\rho_i\in[\rmin,\rmax]\) and replace~\eqref{supp:eq:lyap} by
\[
V^k=\|\vlambda^k-\vlambda^\star\|_{\bar{\mathbf R}^{-1}}^2
   +\|\mB(\vy^k-\vy^\star)\|_{\bar{\mathbf R}}^2 .
\]
Then Theorem~\ref{supp:thm:residual} holds verbatim with \(P_K\) replaced by
\(\sum_{i=1}^{q}P_K^{(i)}\), where
\(P_K^{(i)}=\sum_{k=0}^{K-2}|u_i^{k+1}-u_i^k|\) and \(u_i^k=\log\rho_i^k\),
and with the same constants \(C_0,C_1\).  If each coordinate follows the
projected update~\eqref{supp:eq:uupdate} with
admissible losses satisfying Assumption~\ref{ass:ogd},
then
\(\sum_i P_K^{(i)}\le 2q\eta_0G\sqrt K\) and the best-iterate squared residual
pair is again \(\mathcal O(K^{-1/2})\), with a constant linear in the number of
groups.
\end{corollary}

\begin{proof}
Both the drift identity of Theorem~\ref{thm:drift} and the decomposition
\(A_K+B_K+C_K\le V^0\) are separable across the groups once the scalar
\(\bar\rho\) is replaced by \(\bar{\mathbf R}\): the terms
\(b_k=\rho^k-\bar\rho\) and \(c_k=1/\rho^k-1/\bar\rho\) become the diagonal
matrices \(\mathbf R^k-\bar{\mathbf R}\) and
\((\mathbf R^k)^{-1}-\bar{\mathbf R}^{-1}\), and the quadratic forms split into
a sum over groups.  Lemma~\ref{lem:BC} then applies in each group with the same
constants, because every \(\rho_i^k\) and \(\bar\rho_i\) lies in
\([\rmin,\rmax]\), and summing the \(q\) inequalities gives the stated bound
with \(P_K\to\sum_i P_K^{(i)}\).  The final claim follows by applying
Corollary~\ref{supp:cor:online-family}'s path bound to each coordinate.
\end{proof}

\begin{theorem}[Frozen-loss regret]
\label{supp:thm:ogd}
Let \(D=\operatorname{diam}(\mathcal U)\).  Under
Assumptions~\ref{ass:ogd}, for every
\(\bar u\in\mathcal U\),
\[
\Reg^{\mathrm{OGD}}_K(\bar u)
\le
\left(\frac{D^2}{2\eta_0}+\eta_0G^2\right)\sqrt K .
\]
\end{theorem}

\paragraph{What these statements establish.}
Theorem~\ref{supp:thm:residual} is the convergence result: for exact convex ADMM,
the \emph{squared} best-iterate residual pair is
\(\mathcal O(K^{-1/2})\), so the corresponding residual norms are
\(\mathcal O(K^{-1/4})\).  Theorem~\ref{supp:thm:ogd} is an
\(\mathcal O(\sqrt K)\) regret result for the realized, frozen surrogate
losses.  Theorem~\ref{thm:traj} compares against a penalty that regenerates its
own trajectory, but it is conditional: sublinear counterfactual regret follows
only when the comparator-tracking term is \(o(K)\).  These are three distinct
claims; none is a nonconvex convergence theorem.

\subsection{Proofs for the Lyapunov Convergence Analysis}

\begin{lemma}[Saddle lower bound]
\label{lem:A3}
Under Assumption~\ref{ass:reg}, $p^\star-p^{k+1}\le(\vlambda^\star)\T \vr^{k+1}$.
\end{lemma}

\begin{proof}
By Assumption~\ref{ass:reg} and the right-hand saddle inequality,
$\mathcal{L}_0(\vx^\star,\vy^\star,\vlambda^\star)\le\mathcal{L}_0(\vx^{k+1},\vy^{k+1},\vlambda^\star)$.
Since $(\vx^\star,\vy^\star)$ is feasible, $\mA\vx^\star+\mB\vy^\star-\vc=\mathbf 0$, so the left side
equals $p^\star$, while the right side equals $p^{k+1}+(\vlambda^\star)\T \vr^{k+1}$.
Thus $p^\star\le p^{k+1}+(\vlambda^\star)\T \vr^{k+1}$.
\end{proof}

\begin{lemma}[Variational upper bound]
\label{lem:A2}
Under Assumption~\ref{ass:reg} and $\rho^k>0$,,
\begin{equation*}
\begin{aligned}
p^{k+1}-p^\star
&\le -(\vlambda^{k+1})\T \vr^{k+1}\\
&\quad-\rho^k (\vd^{k+1})\T\!\big(-\vr^{k+1}+\mB(\vy^{k+1}-\vy^\star)\big).
\end{aligned}
\end{equation*}
\end{lemma}

\begin{proof}
The $\vx$-update \eqref{supp:eq:admm-x} gives
$\mathbf 0\in\partial f(\vx^{k+1})+\mA\T\vlambda^k+\rho^k \mA\T(\mA\vx^{k+1}+\mB\vy^k-\vc)$.
Using $\mA\vx^{k+1}+\mB\vy^k-\vc=\vr^{k+1}-\vd^{k+1}$ and $\vlambda^k=\vlambda^{k+1}-\rho^k \vr^{k+1}$,
\[
\mathbf 0\in\partial f(\vx^{k+1})+\mA\T\big(\vlambda^{k+1}-\rho^k \vd^{k+1}\big),
\]
so $\vx^{k+1}$ minimizes $f(\vx)+(\vlambda^{k+1}-\rho^k \vd^{k+1})\T \mA\vx$, giving
\begin{equation}
\label{eq:xconv}
\begin{aligned}
&f(\vx^{k+1})+(\vlambda^{k+1}-\rho^k \vd^{k+1})\T \mA\vx^{k+1}\\
&\quad\le f(\vx^\star)+(\vlambda^{k+1}-\rho^k \vd^{k+1})\T \mA\vx^\star.
\end{aligned}
\end{equation}
The $\vy$-update \eqref{supp:eq:admm-y} gives
$\mathbf 0\in\partial g(\vy^{k+1})+\mB\T(\vlambda^k+\rho^k \vr^{k+1})=\partial g(\vy^{k+1})+\mB\T\vlambda^{k+1}$,
so $\vy^{k+1}$ minimizes $g(\vy)+(\vlambda^{k+1})\T \mB\vy$:
\begin{equation}
\label{eq:yconv}
\begin{aligned}
&g(\vy^{k+1})+(\vlambda^{k+1})\T \mB\vy^{k+1}\\
&\quad\le g(\vy^\star)+(\vlambda^{k+1})\T \mB\vy^\star.
\end{aligned}
\end{equation}
Add \eqref{eq:xconv}, \eqref{eq:yconv}. Using $\mA\vx^\star+\mB\vy^\star=\vc$ gives
$\mA(\vx^{k+1}-\vx^\star)+\mB(\vy^{k+1}-\vy^\star)=\vr^{k+1}$, hence
$\mA(\vx^{k+1}-\vx^\star)=\vr^{k+1}-\mB(\vy^{k+1}-\vy^\star)$. After cancellation,
\begin{align*}
p^{k+1}-p^\star
&\le-(\vlambda^{k+1})\T \vr^{k+1}\\
&\quad-\rho^k(\vd^{k+1})\T\big(-\vr^{k+1}+\mB(\vy^{k+1}-\vy^\star)\big).
\end{align*}
\end{proof}

\begin{theorem}[One-step drift]
\label{thm:drift}
Under Assumption~\ref{ass:reg} and positive penalties,
for every $k\ge0$,
\begin{align}
\label{eq:drift}
&\rho^k\norm{\vr^{k+1}-\vd^{k+1}}^2 \nonumber\\
&\quad+(\rho^k-\bar\rho)\big(\norm{\mB(\vy^{k+1}-\vy^\star)}^2-\norm{\mB(\vy^k-\vy^\star)}^2\big)\nonumber\\
&\quad+\Big(\tfrac{1}{\rho^k}-\tfrac{1}{\bar\rho}\Big)\big(\norm{\vlambda^{k+1}-\vlambda^\star}^2-\norm{\vlambda^k-\vlambda^\star}^2\big)\nonumber\\
&\le V^k-V^{k+1}.
\end{align}
\end{theorem}

\begin{proof}
Add Lemmas~\ref{lem:A2} and~\ref{lem:A3} (the $p^{k+1}-p^\star$ terms cancel) and
multiply by $-2$:
\begin{equation}
\label{eq:start}
\begin{aligned}
&2(\vlambda^{k+1}-\vlambda^\star)\T \vr^{k+1}\\
&\quad-2\rho^k(\vd^{k+1})\T \vr^{k+1}\\
&\quad+2\rho^k(\vd^{k+1})\T \mB(\vy^{k+1}-\vy^\star)\le0.
\end{aligned}
\end{equation}

\paragraph{Dual term.} With $\vr^{k+1}=\tfrac1{\rho^k}(\vlambda^{k+1}-\vlambda^k)$ and
$\boldsymbol a:=\vlambda^{k+1}-\vlambda^\star$, $\boldsymbol b:=\vlambda^k-\vlambda^\star$ (so
$\vlambda^{k+1}-\vlambda^k=\boldsymbol a-\boldsymbol b$),
\begin{align*}
&2(\vlambda^{k+1}-\vlambda^\star)\T \vr^{k+1}\\
&=2(\vlambda^k-\vlambda^\star)\T \vr^{k+1}\\
&\quad+2\rho^k\norm{\vr^{k+1}}^2\\
&=\tfrac2{\rho^k}\,\boldsymbol b\T(\boldsymbol a-\boldsymbol b)\\
&\quad+\tfrac1{\rho^k}\norm{\boldsymbol a-\boldsymbol b}^2\\
&\quad+\rho^k\norm{\vr^{k+1}}^2\\
&=\tfrac1{\rho^k}\big(\norm{\boldsymbol a}^2-\norm{\boldsymbol b}^2\big)\\
&\quad+\rho^k\norm{\vr^{k+1}}^2,
\end{align*}
i.e.\ $\tfrac1{\rho^k}\big(\norm{\vlambda^{k+1}-\vlambda^\star}^2-\norm{\vlambda^k-\vlambda^\star}^2\big)+\rho^k\norm{\vr^{k+1}}^2$.

\paragraph{Primal term.} With the decomposition
$\mB(\vy^{k+1}-\vy^\star)=\vd^{k+1}+\mB(\vy^k-\vy^\star)$,
\begin{align*}
&2\rho^k(\vd^{k+1})\T \mB(\vy^{k+1}-\vy^\star)\\
&=2\rho^k\norm{\vd^{k+1}}^2\\
&\quad+2\rho^k(\vd^{k+1})\T \mB(\vy^k-\vy^\star).
\end{align*}
Combine with $\rho^k\norm{\vr^{k+1}}^2$ from the dual term and the cross term
$-2\rho^k(\vd^{k+1})\T \vr^{k+1}$:
\begin{align*}
&\rho^k\norm{\vr^{k+1}}^2\\
&\quad-2\rho^k(\vd^{k+1})\T \vr^{k+1}\\
&\quad+\rho^k\norm{\vd^{k+1}}^2\\
&=\rho^k\norm{\vr^{k+1}-\vd^{k+1}}^2,
\end{align*}
leaving $\rho^k\norm{\vr^{k+1}-\vd^{k+1}}^2+\rho^k\norm{\vd^{k+1}}^2+2\rho^k(\vd^{k+1})\T \mB(\vy^k-\vy^\star)$.
Writing $\boldsymbol P:=\mB(\vy^{k+1}-\vy^\star)$, $\boldsymbol Q:=\mB(\vy^k-\vy^\star)$ so $\vd^{k+1}=\boldsymbol P-\boldsymbol Q$,
\begin{align*}
&\rho^k\norm{\boldsymbol P-\boldsymbol Q}^2\\
&\quad+2\rho^k(\boldsymbol P-\boldsymbol Q)\T \boldsymbol Q\\
&=\rho^k\big(\norm{\boldsymbol P}^2-\norm{\boldsymbol Q}^2\big).
\end{align*}
Therefore \eqref{eq:start} becomes
\begin{equation}
\label{eq:m5}
\begin{aligned}
&\tfrac1{\rho^k}\big(\norm{\vlambda^{k+1}-\vlambda^\star}^2-\norm{\vlambda^k-\vlambda^\star}^2\big)\\
&\quad+\rho^k\norm{\vr^{k+1}-\vd^{k+1}}^2\\
&\quad+\rho^k\big(\norm{\boldsymbol P}^2-\norm{\boldsymbol Q}^2\big)\le0.
\end{aligned}
\end{equation}

\paragraph{Reweighting to $\bar\rho$.} From \eqref{supp:eq:lyap},
\begin{align*}
V^k-V^{k+1}
&=\tfrac1{\bar\rho}\big(\norm{\vlambda^k-\vlambda^\star}^2-\norm{\vlambda^{k+1}-\vlambda^\star}^2\big)\\
&\quad+\bar\rho\big(\norm{\boldsymbol Q}^2-\norm{\boldsymbol P}^2\big).
\end{align*}
Adding $\big(\tfrac1{\rho^k}-\tfrac1{\bar\rho}\big)(\phi_{k+1}-\phi_k)
+(\rho^k-\bar\rho)(\psi_{k+1}-\psi_k)$ to both sides of the rearranged
\eqref{eq:m5} and simplifying yields exactly \eqref{eq:drift}; every step is an
identity, so no sign condition on $\rho^k-\bar\rho$ is used.
\end{proof}

\begin{lemma}[Cross-term nonnegativity]
\label{lem:cross}
Let $g$ be closed, proper, convex, and let the $\vy$-subproblem be solved exactly,
so that $\vy^{k}$ minimizes $g(\vy)+(\vlambda^{k})\T \mB\vy$ for every $k\ge1$. Then for every $k\ge1$, 
$(\vlambda^{k+1}-\vlambda^k)\T \vd^{k+1}\le0$, and since
$\vlambda^{k+1}-\vlambda^k=\rho^k \vr^{k+1}$ with $\rho^k>0$,
\begin{equation}
\label{eq:cross}
\norm{\vr^{k+1}-\vd^{k+1}}^2\ge\norm{\vr^{k+1}}^2+\norm{\vd^{k+1}}^2.
\end{equation}
\end{lemma}

\begin{proof}
Since $\vy^{k+1}$ minimizes $g(\vy)+(\vlambda^{k+1})\T \mB\vy$ and $\vy^k$ minimizes
$g(\vy)+(\vlambda^k)\T \mB\vy$,
\begin{align*}
&g(\vy^{k+1})+(\vlambda^{k+1})\T \mB\vy^{k+1}\\
&\quad\le g(\vy^k)+(\vlambda^{k+1})\T \mB\vy^k,
\end{align*}
\begin{align*}
&g(\vy^k)+(\vlambda^k)\T \mB\vy^k\\
&\quad\le g(\vy^{k+1})+(\vlambda^k)\T \mB\vy^{k+1}.
\end{align*}
Adding and cancelling $g(\cdot)$ gives
$(\vlambda^{k+1}-\vlambda^k)\T \mB(\vy^{k+1}-\vy^k)\le0$. With
$\vlambda^{k+1}-\vlambda^k=\rho^k \vr^{k+1}$, $\rho^k>0$, we get
$(\vr^{k+1})\T \vd^{k+1}\le0$, so
$\norm{\vr^{k+1}-\vd^{k+1}}^2=\norm{\vr^{k+1}}^2+\norm{\vd^{k+1}}^2-2(\vr^{k+1})\T \vd^{k+1}
\ge\norm{\vr^{k+1}}^2+\norm{\vd^{k+1}}^2$. 
\end{proof}

Summing \eqref{eq:drift} telescopes the right-hand side to $V^0-V^K\le V^0$. Writing
\begin{align*}
A_K&=\sum_{k=0}^{K-1}\rho^k\norm{\vr^{k+1}-\vd^{k+1}}^2,\\
B_K&=\sum_{k=0}^{K-1} b_k(\psi_{k+1}-\psi_k),\\
C_K&=\sum_{k=0}^{K-1} c_k(\phi_{k+1}-\phi_k),
\end{align*}
with $b_k=\rho^k-\bar\rho$, $c_k=\tfrac1{\rho^k}-\tfrac1{\bar\rho}$,
$\psi_k=\norm{\mB(\vy^k-\vy^\star)}^2$, $\phi_k=\norm{\vlambda^k-\vlambda^\star}^2$,
the drift gives $A_K+B_K+C_K\le V^0$.

\begin{lemma}[Bounded variation of $B_K,C_K$]
\label{lem:BC}
Under Assumption~\ref{ass:bdd} and the penalty safeguard
$0<\rmin\le\rho^k\le\rmax<\infty$,
for any reference $\bar\rho\in[\rmin,\rmax]$, there are
constants $\alpha_1,\alpha_2,\beta_1,\beta_2>0$ such that for all $K\ge1$,
\begin{align*}
C_K&\ge-\alpha_1-\beta_1\!\sum_{k=0}^{K-2}|u^{k+1}-u^k|,\\
B_K&\ge-\alpha_2-\beta_2\!\sum_{k=0}^{K-2}|u^{k+1}-u^k|.
\end{align*}
One may take
$\alpha_1=2M_\lambda/\rmin$, $\alpha_2=2M_y\rmax$,
$\beta_1=M_\lambda/\rmin$, and $\beta_2=M_y\rmax$.
\end{lemma}

\begin{proof}
We detail $C_K$; $B_K$ is identical with $b_k,\psi_k,\rmax$ in place of
$c_k,\phi_k,1/\rmin$. Summation by parts gives
\begin{equation}
\label{eq:abel}
\begin{aligned}
C_K&=\sum_{k=0}^{K-1}c_k(\phi_{k+1}-\phi_k)\\
&=c_{K-1}\phi_K-c_0\phi_0\\
&\quad-\sum_{k=0}^{K-2}(c_{k+1}-c_k)\phi_{k+1}.
\end{aligned}
\end{equation}
By Assumption~\ref{ass:bdd}, $0\le\phi_{k}\le M_\lambda$. Because
$\bar\rho$ is restricted to $[\rmin,\rmax]$, the penalty safeguard
places both $1/\rho^k$ and $1/\bar\rho$ in $[1/\rmax,1/\rmin]$, so
$|c_k|=|\tfrac1{\rho^k}-\tfrac1{\bar\rho}|\le\tfrac1{\rmin}-\tfrac1{\rmax}\le\tfrac1{\rmin}$.
(Without that restriction $\bar\rho$ is a free parameter and $|c_k|$ is
unbounded, which is why the theorem quantifies over $\bar\rho\in[\rmin,\rmax]$.)
Hence the boundary terms obey
$c_{K-1}\phi_K-c_0\phi_0\ge-(|c_{K-1}|+|c_0|)M_\lambda
\ge-\tfrac{2M_\lambda}{\rmin}=:-\alpha_1$.
Writing $c(u)=e^{-u}-\tfrac1{\bar\rho}$ we have $|c'(u)|=e^{-u}\le e^{-\Umin}=\tfrac1{\rmin}$,
so $c$ is $\tfrac1{\rmin}$-Lipschitz and
$|c_{k+1}-c_k|\le\tfrac1{\rmin}|u^{k+1}-u^k|$. Therefore
\begin{align*}
&-\sum_{k=0}^{K-2}(c_{k+1}-c_k)\phi_{k+1}\\
&\ge-M_\lambda\sum_{k=0}^{K-2}|c_{k+1}-c_k|\\
&\ge-\frac{M_\lambda}{\rmin}\sum_{k=0}^{K-2}|u^{k+1}-u^k|.
\end{align*}
Combining, $C_K\ge-\alpha_1-\beta_1\sum_{k=0}^{K-2}|u^{k+1}-u^k|$ with
$\beta_1=M_\lambda/\rmin$. The argument for $B_K$ is symmetric: the same
restriction $\bar\rho\in[\rmin,\rmax]$ gives
$|b_k|=|\rho^k-\bar\rho|\le\rmax-\rmin\le\rmax$ and hence
$\alpha_2=2M_y\rmax$, while $\beta_2=M_y\rmax$ follows from
$|b'(u)|=e^{u}\le e^{\Umax}=\rmax$.
\end{proof}

\begin{proof}[Proof of Theorem~\ref{supp:thm:residual}]
Summing \eqref{eq:drift} and telescoping, $A_K+B_K+C_K\le V^0-V^K\le V^0$, so by
Lemma~\ref{lem:BC},
\begin{align*}
A_K&=\sum_{k=0}^{K-1}\rho^k\norm{\vr^{k+1}-\vd^{k+1}}^2\\
&\le V^0+(\alpha_1+\alpha_2)\\
&\quad+(\beta_1+\beta_2)P_K.
\end{align*}
By Lemma~\ref{lem:cross}, for every $k\ge1$,
$\norm{\vr^{k+1}-\vd^{k+1}}^2
\ge\norm{\vr^{k+1}}^2+\norm{\vd^{k+1}}^2$.
Since all summands in $A_K$ are nonnegative, for $K\ge2$,
\begin{align*}
&\sum_{k=1}^{K-1}\rho^k\big(\norm{\vr^{k+1}}^2+\norm{\vd^{k+1}}^2\big)\\
&\le A_K\\
&\le V^0+C_0+C_1P_K.
\end{align*}
Using $\rho^k\ge\rmin$, the left side is at least
$\rmin(K-1)\min_{0\le k<K}(\norm{\vr^{k+1}}^2+\norm{\vd^{k+1}}^2)$, which gives
\eqref{supp:eq:resbound}. Under Assumption~\ref{ass:ogd},
the projected update and the diminishing stepsize give
$P_K\le G\sum_{k=0}^{K-2}\eta_k\le2\eta_0G\sqrt K$, which proves
Corollary~\ref{supp:cor:online-family}.
\end{proof}

\subsection{Proofs for the Regret Analysis}

\begin{proof}[Proof of Theorem~\ref{supp:thm:ogd}]
Fix a comparator $u\in\mathcal{U}$. Nonexpansiveness of $\Proj$ and the update
\eqref{supp:eq:uupdate} give
$|u^{k+1}-u|^2\le|u^k-u|^2-2\eta_k\,g_k(u^k-u)+\eta_k^2|g_k|^2$,
so with $|g_k|\le G$,
\begin{equation}
\label{eq:onestepreg}
\begin{aligned}
g_k(u^k-u)
&\le\frac{|u^k-u|^2-|u^{k+1}-u|^2}{2\eta_k}\\
&\quad+\frac{\eta_k}{2}G^2.
\end{aligned}
\end{equation}
Summing and applying summation by parts to the squared-distance terms,
\begin{align*}
&\sum_{k=0}^{K-1}g_k(u^k-u)\\
&\le\frac{|u^0-u|^2}{2\eta_0}\\
&\quad+\frac12\sum_{k=1}^{K-1}|u^k-u|^2\Big(\frac1{\eta_k}-\frac1{\eta_{k-1}}\Big)\\
&\quad+\frac{G^2}{2}\sum_{k=0}^{K-1}\eta_k.
\end{align*}
Since $|u^k-u|\le D$ and $\eta_k$ is nonincreasing, the first two terms are
bounded by
\begin{align*}
&\frac{D^2}{2\eta_0}+\frac{D^2}{2}\Big(\frac1{\eta_{K-1}}-\frac1{\eta_0}\Big)\\
&=\frac{D^2}{2\eta_{K-1}}=\frac{D^2}{2\eta_0}\sqrt K,
\end{align*}
which is the $\Theta(\sqrt K)$ leading term: the middle
telescoping sum equals $\tfrac{D^2}{2}(\eta_{K-1}^{-1}-\eta_0^{-1})=\Theta(\sqrt K)$,
not a constant (a naive bound that drops this term would understate the regret).
It remains to convert \eqref{eq:onestepreg} into a loss gap. We do this on the
Huber-frozen loss $\tilde\ell^{H}_k(u)=H_G(u-a_k)$ rather than on the quadratic:
the direction $g_k=\mathrm{clip}(u^k-a_k,\pm G)$ is the \emph{exact}
gradient $\nabla\tilde\ell^{H}_k(u^k)$, so convexity of $H_G$ gives
$\tilde\ell^{H}_k(u^k)-\tilde\ell^{H}_k(u)\le g_k(u^k-u)$ with no rescaling.
Attempting the same step on the quadratic would require dividing by the clipping
factor $c_k=\min\{1,G/|u^k-a_k|\}$, which is not bounded away from $0$; the Huber
formulation removes that gap. When the clip is inactive, the Huber and
quadratic losses and their gradients coincide.
\begin{align*}
\Reg^{\mathrm{OGD}}_K(\bar u)
&\le\frac{D^2}{2\eta_0}\sqrt K+\eta_0G^2\sqrt K\\
&=\Big(\frac{D^2}{2\eta_0}+\eta_0G^2\Big)\sqrt K.
\end{align*}
Minimizing the bracket over $\eta_0$ at $\eta_0=D/(G\sqrt2)$ gives
$\sqrt2\,DG\sqrt K$.
\end{proof}

\paragraph{Counterfactual trajectories.}
Let $\boldsymbol{\chi}^k$ denote the ADMM state, including any previous
iterate needed to form the residual observation $\boldsymbol{\xi}_k$.
For each fixed $\bar u\in\mathcal U$, define a separate trajectory from
the same initialization by
\[
(\bar{\boldsymbol{\chi}}_{\bar u}^{k+1},
 \bar{\boldsymbol{\xi}}_{\bar u,k})
=
\mathcal F_{\bar u}
(\bar{\boldsymbol{\chi}}_{\bar u}^{k}).
\]
Thus, the comparator uses the single penalty
$\rho_{\mathrm{ref}}=e^{\bar u}$ at every iteration and generates its own iterates
and residual observations.

\begin{assumption}[Uniform incremental input-to-state stability]
\label{ass:iss}
There exist a state metric $d_{\boldsymbol{\chi}}$  and constants
$\alpha\in[0,1)$ and $\beta,\kappa>0$ such that, for every fixed
$\bar u\in\mathcal U$,
\begin{equation}\label{eq:iss-recursion}
\begin{aligned}
e_{k+1}(\bar u)
&\le
\alpha e_k(\bar u)+\beta|u^k-\bar u|,\\
\|\boldsymbol{\xi}_k-\bar{\boldsymbol{\xi}}_{\bar u,k}\|
&\le
\kappa e_{k+1}(\bar u),
\end{aligned}
\end{equation}
where
\[
e_k(\bar u)
=d_{\boldsymbol{\chi}}
(\boldsymbol{\chi}^k,\bar{\boldsymbol{\chi}}_{\bar u}^{k}).
\]
Moreover, the feature-dependent loss $\ell_k(u;\boldsymbol{\xi})$ is
$L_{\boldsymbol{\xi}}$-Lipschitz in $\boldsymbol{\xi}$ on the realized and comparator trajectories.
\end{assumption}

Assumption~\ref{ass:iss} is a uniform one-step form of incremental input-to-state stability: differences between two trajectories contract
up to a term controlled by the difference between their penalty inputs \cite{angeli2002incremental,tran2016incremental}.

We compare with the best fixed penalty in hindsight, where each candidate penalty is evaluated on the trajectory it generates:
\begin{equation}
\label{eq:trajdef}
\Reg^{\mathrm{cf}}_K
=
\sum_{k=0}^{K-1}
\ell_k(u^k;\boldsymbol{\xi}_k)
-
\min_{\bar u\in\mathcal U}
\sum_{k=0}^{K-1}
\ell_k(\bar u;\bar{\boldsymbol{\xi}}_{\bar u,k}).
\end{equation}

\begin{theorem}[Conditional fixed-penalty trajectory regret]
\label{thm:traj}
Under Assumption~\ref{ass:ogd} and
\ref{ass:iss}, let $u_{\mathrm{cf}}^\star$ minimize the comparator
term in~\eqref{eq:trajdef}. Then
\begin{equation}\label{eq:trajreg}
\begin{aligned}
\Reg^{\mathrm{cf}}_K
\le{}&
\left(
\frac{D^2}{2\eta_0}+\eta_0G^2
\right)\sqrt K\\
&+
\frac{L_{\boldsymbol{\xi}}\kappa}{1-\alpha}
\left(
e_0(u_{\mathrm{cf}}^\star)
+
\beta\sum_{k=0}^{K-1}
|u^k-u_{\mathrm{cf}}^\star|
\right).
\end{aligned}
\end{equation}
\end{theorem}

\begin{proof}[Proof of Theorem~\ref{thm:traj}]
Fix the optimal comparator $u_{\mathrm{cf}}^\star$ and add and subtract its loss on the
realized features:
\begin{align*}
\Reg^{\mathrm{cf}}_K
={}&\sum_{k=0}^{K-1}
\big[\ell_k(u^k;\boldsymbol{\xi}_k)-\ell_k(u_{\mathrm{cf}}^\star;\boldsymbol{\xi}_k)\big]\\
&+\sum_{k=0}^{K-1}
\big[\ell_k(u_{\mathrm{cf}}^\star;\boldsymbol{\xi}_k)
-\ell_k(u_{\mathrm{cf}}^\star;\bar{\boldsymbol{\xi}}_{u_{\mathrm{cf}}^\star,k})\big].
\end{align*}
Theorem~\ref{supp:thm:ogd} bounds the first sum by
$\big(\tfrac{D^2}{2\eta_0}+\eta_0G^2\big)\sqrt K$.  For the second,
Assumption~\ref{ass:iss} gives
\begin{align*}
&\sum_{k=0}^{K-1}
\big[\ell_k(u_{\mathrm{cf}}^\star;\boldsymbol{\xi}_k)
-\ell_k(u_{\mathrm{cf}}^\star;\bar{\boldsymbol{\xi}}_{u_{\mathrm{cf}}^\star,k})\big]\\
&\qquad\le L_{\boldsymbol{\xi}}\kappa\sum_{k=0}^{K-1}e_{k+1}(u_{\mathrm{cf}}^\star).
\end{align*}
Unrolling~\eqref{eq:iss-recursion} yields
\[
e_{k+1}(u_{\mathrm{cf}}^\star)
\le\alpha^{k+1}e_0(u_{\mathrm{cf}}^\star)
+\beta\sum_{t=0}^{k}\alpha^{k-t}|u^t-u_{\mathrm{cf}}^\star|.
\]
Changing the order of summation and using the geometric-series bound gives
\[
\sum_{k=0}^{K-1}e_{k+1}(u_{\mathrm{cf}}^\star)
\le\frac{e_0(u_{\mathrm{cf}}^\star)
+\beta\sum_{t=0}^{K-1}|u^t-u_{\mathrm{cf}}^\star|}{1-\alpha}.
\]
Combining the two parts proves~\eqref{eq:trajreg}.  The stated sublinear and
$\mathcal O(\sqrt K)$ cases follow after dividing by $K$.
\end{proof}

With the same initialization, $e_0=0$. The bound is sublinear when the realized log-penalties track the best fixed comparator sufficiently closely, namely when
\[
\sum_{k=0}^{K-1}|u^k-u_{\mathrm{cf}}^\star|=o(K).
\]

The stability condition is problem-dependent.
For the smooth quadratic family, the ADMM state transition
admits a common quadratic contraction metric over the
entire safeguarded penalty interval, as demonstrated in
Appendix~\ref{app:theory-diagnostics}.
Nevertheless, the spectral radius of the iteration
approaches one at both ends of the penalty range, leading
to potentially large stability constants as the safeguard
interval widens.
Theorem~\ref{thm:traj} remains conditional on the full
incremental-ISS and feature-regularity requirements, which
are not needed for the residual-decay or frozen-loss
regret guarantees.

\subsection{A Checkable Input-to-State Stability Sufficient Condition}

Theorem~\ref{thm:traj} is conditional on incremental Input-to-State Stability (ISS).  The purpose of this
section is to show that the assumption has a concrete sufficient certificate,
not to claim that it holds automatically in the applications.  The following
common-metric condition is directly checkable for an affine transition family.

\begin{proposition}[Common contraction metric]
\label{prop:common-metric}
Suppose that on a forward-invariant bounded set $\mathsf X$ the augmented
transition is affine for each $u\in\mathcal U$,
\[
{\boldsymbol{\chi}}^+=M(u){\boldsymbol{\chi}}+b(u),
\qquad \|{\boldsymbol{\chi}}\|_P\le R,
\]
and the residual feature is a linear function of the augmented next state.
Assume that for some $P\succ0$ and $\alpha<1$,
\[
M(u)^\top P M(u)\preceq\alpha^2P
\quad\text{for every }u\in\mathcal U,
\]
and that $M(\cdot)$ and $b(\cdot)$ are respectively
$L_M$- and $L_b$-Lipschitz in the induced $P$-norm.
Suppose additionally that the feature-dependent loss
satisfies the Lipschitz requirement in
Assumption~\ref{ass:iss}.
Then Assumption~\ref{ass:iss} holds with
$d_{\boldsymbol{\chi}}({\boldsymbol{\chi}},\bar{\boldsymbol{\chi}})=\|{\boldsymbol{\chi}}-\bar{\boldsymbol{\chi}}\|_P$ and
$\beta=L_MR+L_b$.
\end{proposition}

\begin{proof}
For two inputs $u,\bar u$ and states ${\boldsymbol{\chi}},\bar{\boldsymbol{\chi}}$,
\begin{align*}
&\|M(u){\boldsymbol{\chi}}+b(u)-M(\bar u)\bar{\boldsymbol{\chi}}-b(\bar u)\|_P\\
&\quad\le\|M(u)({\boldsymbol{\chi}}-\bar{\boldsymbol{\chi}})\|_P\\
&\qquad+\|(M(u)-M(\bar u))\bar{\boldsymbol{\chi}}+b(u)-b(\bar u)\|_P\\
&\quad\le\alpha\|{\boldsymbol{\chi}}-\bar{\boldsymbol{\chi}}\|_P
+(L_MR+L_b)|u-\bar u|.
\end{align*}
The linear output map supplies a finite $\kappa$ on $\mathsf X$.
\end{proof}

Strongly convex quadratic ADMM has such an affine transition for each fixed
penalty, so Proposition~\ref{prop:common-metric} reduces verification to a
common quadratic contraction certificate over the safeguarded penalty
interval.  Existence of that common metric is an additional condition, not a
generic consequence of quadraticity.

\section{Numerical Diagnostics for the Theory}
\label{app:theory-diagnostics}

Theorems~\ref{thm:residual} and~\ref{thm:ogd} are analytical statements, so
finite experiments cannot establish their universal validity.  We nevertheless
report direct numerical consistency checks for the quantities that appear in
the bounds.  We use the three static exact-convex families from the main
evaluation (smooth quadratic, Lasso, and box QP), for which both ADMM
subproblems are solved exactly.  The diagnostic crosses held-out seeds
$100$--$104$ with
$\rho_0\in\{10^{-3},1,10^3\}$, giving $45$ runs of $400$ iterations.
All runs use the main exact-convex response
$(\eta_0,G)=(.5,16)$, the safeguard
$\rho\in[10^{-3},10^3]$, and the Huberized absolute-target loss.

\begin{figure*}[t]
\centering
\includegraphics[width=\textwidth]
{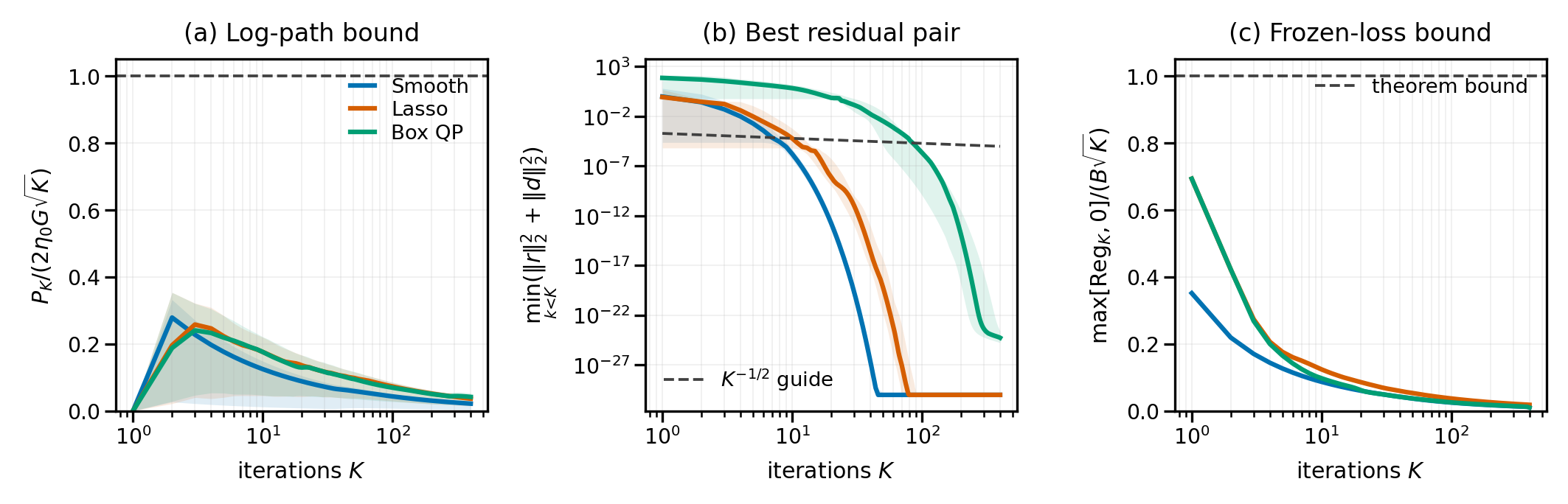}
\caption{Finite-horizon diagnostics in the exact-convex regime.  Both panels
plot a realized quantity divided by the bound the theory places on it, so the
dashed line at one is the claim under test.  In (a), solid curves are family
medians and bands are the 10th--90th percentiles over five seeds and three
initial penalties, normalizing the observed cumulative log-penalty motion by
its deterministic upper bound.  In (b), each family curve is the largest
positive frozen-loss regret ratio among its 15 runs at that horizon.}
\label{fig:supp-theory-diagnostics}
\end{figure*}

\paragraph{Log-penalty motion.}
For every prefix, we compute
\[
P_K=\sum_{k=0}^{K-2}|u^{k+1}-u^k|
\quad\text{and}\quad
\frac{P_K}{2\eta_0G\sqrt K}.
\]
The largest normalized value among all $18{,}000$ run--prefix pairs is
$0.354$, below the deterministic upper bound of one
(Figure~\ref{fig:supp-theory-diagnostics}a).  This check also guards against
an implementation that applies a constant rather than inverse-square-root
stepsize.

\paragraph{Best-iterate residual.}
For the split $\vx=\vy$ the residual pair of Theorem~\ref{thm:residual} is
$\min_{k<K}(\|\vx^{k+1}-\vy^{k+1}\|_2^2+\|\vy^{k+1}-\vy^k\|_2^2)$.  It
collapses far below the guarantee on these problems --- its 90th percentile
over all runs is $5.8\times10^{-25}$ at $K=400$ --- so a $K^{-1/2}$ slope guide
would be satisfied by a margin of twenty-five orders of magnitude and would
not discriminate between a tight bound and a vacuous one.  We therefore do not
plot it, and report the magnitude here instead.  The two panels that are
plotted both normalize by their bounds and are informative at unit scale.

\paragraph{Frozen-loss regret.}
At every horizon, the comparator is recomputed as the exact minimizer over
$\mathcal U$ of the sum of the realized Huber losses.  With
$D=\log(10^3)-\log(10^{-3})$, we normalize the positive part of regret by
\[
B\sqrt K,\qquad
B=\frac{D^2}{2\eta_0}+\eta_0G^2.
\]
The largest ratio over every run and prefix is $0.693$, below one
(Figure~\ref{fig:supp-theory-diagnostics}b).  Negative regret is retained in
the machine-readable output but plotted as zero for this one-sided upper-bound
check; it occurs when the varying decisions outperform every fixed decision
on the realized frozen-loss sequence.

\paragraph{Bounded realized iterates (Assumption~\ref{ass:bdd}).}
Prior variable-penalty analyses derive iterate boundedness from summable
penalty variation; we assume it in order to relax summability, so it is fair to
ask whether it holds on the runs the paper reports.  It is measurable for free.
On the same three static families we cross the ten held-out seeds
$100$--$109$ with $\rho_0\in\{10^{-3},1,10^3\}$ and both online losses, giving
$180$ runs of $200$ iterations at $(\eta_0,G)=(.5,16)$, and record the realized
suprema
$M_\lambda=\max_k\|\vlambda^k-\vlambda^\star\|^2$ and
$M_y=\max_k\|\mB(\vy^k-\vy^\star)\|^2$
together with the iteration $k^\star$ at which each is attained
(Table~\ref{tab:supp-bounded-iterates}).

Both constants are finite in all $180$ runs.  Two features of \emph{where} the
suprema occur matter more than their size.  First, every one is attained at
$k^\star\le4$ of $200$, with median $k^\star=1$; the terminal values are
$\le1.5\times10^{-7}$ and $\le2.9\times10^{-12}$ respectively, so the quantities
peak in the initialization transient and then decay, rather than growing with
$K$ in the way a non-summable penalty path might be expected to permit.
Second, for each family the two losses report the \emph{same} suprema to every
reported digit, because the peak occurs before the two update rules have
separated.  Assumption~\ref{ass:bdd} is therefore governed by the problem and
the initialization, not by the penalty rule --- which is precisely the
independence the assumption needs in order not to be circular.  The large
$M_\lambda$ on the box QP is a scaling artifact of the distance from the zero
initialization to $\vlambda^\star$ on that family, not a symptom of penalty
motion: it is within $2\%$ across all three initializations.  Over the same
runs the realized $P_K/\sqrt K$ never exceeds $2.39$, against the deterministic
ceiling $2\eta_0G=16$.

\begin{table}[!ht]
\centering
\small
\caption{Realized Assumption~\ref{ass:bdd} constants and the iteration at which
they are attained; worst case over $10$ held-out seeds, three initial
penalties, and both online losses ($180$ runs, $K=200$).  $k^\star$ is the
attaining iteration; the deterministic path ceiling is $2\eta_0G=16$.}
\label{tab:supp-bounded-iterates}
\begin{tabular}{lrrrr}
\toprule
Family & $\max M_\lambda$ & $\max M_y$ & $\max k^\star$ & $\max P_K/\sqrt K$\\
\midrule
Smooth quadratic & $0.47$ & $5.25$ & $1$ & $0.73$\\
Lasso            & $0.12$ & $6.57$ & $4$ & $1.32$\\
Box QP           & $7.8\times10^{5}$ & $9.19$ & $3$ & $2.39$\\
\bottomrule
\end{tabular}
\end{table}

\paragraph{Common contraction over the safeguarded penalty interval.}
For the smooth quadratic family, consider
\[
\min_{\vx,\vy}
\frac12\vx^\top Q\vx+\boldsymbol q^\top\vx
+\frac{\nu}{2}\|\vy\|^2
\qquad\mathrm{s.t.}\qquad \vx=\vy,
\]
where $Q\succ0$ and $\nu>0$.
The exact ADMM updates imply
\[
\vlambda^{k+1}=\nu\vy^{k+1}.
\]
Consequently, defining
$\boldsymbol e^k=\vlambda^k-\nu\vy^k$,
the state transition satisfies
$\boldsymbol e^{k+1}=0$ for every positive penalty.

Consider the transition on state differences.
In the eigenbasis of $Q$, each eigenmode
$h\in\operatorname{spec}(Q)$ evolves according to
\[
\begin{pmatrix}
y^+\\ e^+
\end{pmatrix}
=
\begin{pmatrix}
a_h(\rho)&b_h(\rho)\\
0&0
\end{pmatrix}
\begin{pmatrix}
y\\ e
\end{pmatrix},
\]
where
\[
a_h(\rho)=
\frac{\rho^2+\nu h}{(\rho+h)(\rho+\nu)},
\qquad
b_h(\rho)=
\frac{h}{(\rho+h)(\rho+\nu)}.
\]

For $\gamma>0$, consider the common quadratic metric
\[
\|(\vy,\vlambda)\|_P^2
=
\|\vy\|^2+\gamma\|\vlambda-\nu\vy\|^2,
\]
or equivalently
\[
P=
\begin{pmatrix}
(1+\gamma\nu^2)I&-\gamma\nu I\\
-\gamma\nu I&\gamma I
\end{pmatrix}
\succ0.
\]
By the Cauchy--Schwarz inequality, the squared
induced norm of each eigenmode transition is
\[
a_h(\rho)^2+\frac{b_h(\rho)^2}{\gamma}.
\]

Since $0<a_h(\rho)<1$ for every $h,\nu,\rho>0$,
compactness of the safeguarded penalty interval gives
\[
a_{\max}
:=
\max_{\substack{
h\in\operatorname{spec}(Q)\\
\rho\in[\rmin,\rmax]}}
a_h(\rho)<1,
\]
and
\[
b_{\max}
:=
\max_{\substack{
h\in\operatorname{spec}(Q)\\
\rho\in[\rmin,\rmax]}}
|b_h(\rho)|<\infty.
\]
Thus, choosing
\[
\gamma>
\frac{b_{\max}^2}{1-a_{\max}^2}
\]
ensures a uniform contraction factor
\[
\alpha
\le
\sqrt{a_{\max}^2+\frac{b_{\max}^2}{\gamma}}
<1.
\]
Hence the smooth quadratic family admits a common
quadratic contraction metric for its primal--dual
state transition over any compact positive
penalty interval.

For the experimental configuration
$\operatorname{spec}(Q)\subset[1,100]$,
$\nu=.3$, and $\rho\in[10^{-3},10^3]$,
we obtain
$a_{\max}\le .998702$ and $b_{\max}\le3.322226$.
Choosing $\gamma=10^4$ therefore yields
\[
P=
\begin{pmatrix}
901I&-3000I\\
-3000I&10000I
\end{pmatrix}
\]
with a uniform contraction factor
$\alpha<.999255$.

The existence of this metric does not prevent
the contraction factor from approaching one
as the penalty interval widens.
In particular, any common contraction certificate
must satisfy
\[
\alpha\ge
\sup_{\rho\in[\rmin,\rmax]}
\varrho(M(\log\rho)),
\]
so the ISS-based constants can remain large even
when a common contraction metric exists.
This calculation establishes state contraction;
the full incremental-ISS assumption additionally
requires the augmented-state output and
loss-regularity conditions.

\paragraph{Scope.}
These checks exercise the exact-convex residual theorem, the deterministic
path bound, frozen-loss regret, the bounded-iterate constants, and the dependence of the common state-contraction
certificate on the safeguarded penalty interval. The execution script, full per-prefix CSV,
summary JSON, and plotting source are stored under
\path{paper_figures/theory_diagnostics/} in the anonymized artifact; the
bounded-iterate diagnostic and its per-run CSV are at
\path{bounded_iterates_diagnostic.py} and
\path{results/bounded_iterates/summary.csv}.

\end{document}